\documentclass[tbtags,10pt,a4paper]{amsart}

\numberwithin{equation}{section}
\allowdisplaybreaks 

\usepackage{amssymb,eucal,mathrsfs,setspace,bbm}
\usepackage[noadjust,nobreak]{cite}
\usepackage[margin=23mm, head=10mm, foot=10mm]{geometry}

\usepackage{array}
\newcolumntype{C}{>{$}c<{$}} 

\usepackage[largesc,theoremfont,nohelv]{newtxtext} 
\usepackage[libertine,cmbraces,varbb,smallerops]{newtxmath}
\begingroup
  \makeatletter
  \@for\theoremstyle:=definition,remark,plain\do{%
    \expandafter\g@addto@macro\csname th@\theoremstyle\endcsname{%
      \addtolength\thm@preskip{.5\baselineskip plus .2\baselineskip minus .2\baselineskip}
      \addtolength\thm@postskip{.5\baselineskip plus .2\baselineskip minus .2\baselineskip}
    }%
  }
\endgroup

\usepackage{enumitem}
\setlist[itemize]{leftmargin=*}   
\setlist[enumerate,1]{leftmargin=*, align=left, label=\textnormal{(\arabic*)}} 
\setlist[enumerate,2]{align=left, label=\textnormal{(\alph*)}}                 

\usepackage{mathtools} 
\usepackage{graphicx}

\usepackage{tikz}
\usetikzlibrary{math}
\tikzset{%
	>=latex,
	wt/.style={circle, draw=black, fill=black, inner sep=1.5pt, outer sep=0pt}, 
	rwt/.style={circle, draw=red, fill=red, inner sep=1.5pt, outer sep=0pt, minimum size=0pt}, 
	owt/.style={circle, draw=black, fill=white, inner sep=1.5pt, outer sep=0pt, minimum size=0pt}, 
	cross/.style={path picture={\draw[black] (path picture bounding box.south east) -- (path picture bounding box.north west) (path picture bounding box.south west) -- (path picture bounding box.north east);}}
}

\newcommand{\Dots}{\hbox{.}\,\hbox{.}\,\hbox{.}}

\makeatletter
\DeclareRobustCommand{\Vdots}{%
  \vbox{
    \baselineskip4\p@\lineskiplimit\z@
    \kern-\p@
    \hbox{.}\hbox{.}\hbox{.}
  }}
\makeatother

\usepackage[colorlinks=true,citecolor=red,linkcolor=blue,linktoc=all]{hyperref}
\usepackage[all]{hypcap} 

\usepackage{zref-clever}
\zcsetup{cap,nameinlink=false}                         
\newcommand{\lcnamezcref}[1]{\zcref*[noref,nocap]{#1}} 

\theoremstyle{plain}
\newtheorem{theorem}{Theorem}[section]
\newtheorem{corollary}[theorem]{Corollary}
\newtheorem{lemma}[theorem]{Lemma}
\newtheorem{proposition}[theorem]{Proposition}

\AddToHook{env/proposition/begin}{\zcsetup{countertype={theorem=proposition}}}
\AddToHook{env/lemma/begin}{\zcsetup{countertype={theorem=lemma}}}
\AddToHook{env/corollary/begin}{\zcsetup{countertype={theorem=corollary}}}
\AddToHook{env/remark/begin}{\zcsetup{countertype={theorem=remark}}}

\newcommand{\pd}{\partial}
\newcommand{\wun}{\mathbbm{1}}  

\newcommand{\cc}{\mathsf{c}}   
\newcommand{\dd}{\mathrm{d}}   
\newcommand{\ee}{\mathrm{e}}   
\newcommand{\ii}{\mathrm{i}}   
\newcommand{\kk}{\mathsf{k}}   
\newcommand{\qq}{\mathsf{q}}   
\newcommand{\uu}{\mathsf{u}}   
\providecommand{\vv}{}\renewcommand{\vv}{\mathsf{v}} 
\newcommand{\yy}{\mathsf{y}}	
\newcommand{\zz}{\mathsf{z}}	

\DeclareMathOperator{\id}{id}
\DeclareMathOperator{\spn}{span}

\renewcommand{\cong}{\simeq}

\renewcommand{\ge}{\DOTSB\geqslant}
\renewcommand{\le}{\DOTSB\leqslant}
\renewcommand{\geq}{\ge}            

\newcommand{\parity}{\bullet}
\newcommand{\nparity}{-\bullet}

\newcommand{\indic}[2]{\delta_{#1=#2}} 

\DeclarePairedDelimiter{\brac}{\lparen}{\rparen}   
\DeclarePairedDelimiter{\sqbrac}{\lbrack}{\rbrack} 
\DeclarePairedDelimiter{\set}{\lbrace}{\rbrace}
\newcommand{\st}{\mspace{5mu} {:} \mspace{5mu}}    
\DeclarePairedDelimiter{\abs}{\lvert}{\rvert}
\DeclarePairedDelimiter{\norm}{\lVert}{\rVert}
\DeclarePairedDelimiterX{\bilin}[2]{\langle}{\rangle}{#1 \delimsize\vert \mathopen{} #2}
\DeclarePairedDelimiterX{\comm}[2]{\lbrack}{\rbrack}{#1 , #2}  
\DeclarePairedDelimiterX{\acomm}[2]{\lbrack}{\rbrack}{#1 , #2} 
\DeclarePairedDelimiterX{\genby}[1]{\langle}{\rangle}{#1}      
\newcommand{\no}[1]{\mathopen{:} #1 \mathclose{:}} 

\newcommand{\lra}{\longrightarrow}
\newcommand{\ira}{\hookrightarrow}

\newcommand{\lsra}{\ensuremath{\relbar\joinrel\twoheadrightarrow}}        

\makeatletter
	\providecommand*{\twoheadrightarrowfill@}{%
	  \arrowfill@\relbar\relbar\twoheadrightarrow
	}
	\providecommand*{\twoheadleftarrowfill@}{%
	  \arrowfill@\twoheadleftarrow\relbar\relbar
	}
	\providecommand*{\xtwoheadrightarrow}[2][]{%
	  \ext@arrow 0579\twoheadrightarrowfill@{#1}{#2}%
	}
	\providecommand*{\xtwoheadleftarrow}[2][]{%
	  \ext@arrow 5097\twoheadleftarrowfill@{#1}{#2}%
	}
\makeatother

\newcommand{\ses}[3]{0 \lra #1 \lra #2 \lra #3 \lra 0} 

\newcommand{\fld}[1]{\mathbb{#1}}            
\newcommand{\alg}[1]{\mathfrak{#1}}          
\newcommand{\grp}[1]{\mathsf{#1}}            
\newcommand{\VOA}[1]{\mathsf{#1}}            
\newcommand{\Mod}[1]{\mathcal{#1}}           
\newcommand{\aMod}[1]{\affine{\mathcal{#1}}} 

\newcommand{\ZZ}{\fld{Z}}
\newcommand{\NN}{\ZZ_{\ge 0}} 
\newcommand{\QQ}{\fld{Q}}

\newcommand{\CC}{\fld{C}}

\newcommand{\partitions}{\mathcal{P}}	

\newcommand{\affine}[1]{\widehat{#1}}
\newcommand{\SLA}[2]{\alg{#1}_{#2}}                        
\newcommand{\SLSA}[3]{\alg{#1}_{#2 \vert #3}}              
\newcommand{\AKMSA}[3]{\affine{\alg{#1}}_{#2 \vert #3}}    

\newcommand{\glone}{\SLA{gl}{1}}
\newcommand{\sltwo}{\SLA{sl}{2}}
\newcommand{\gltwo}{\SLA{gl}{2}}
\newcommand{\sltwoone}{\SLSA{sl}{2}{1}}
\newcommand{\osponetwo}{\SLSA{osp}{1}{2}}
\newcommand{\gloneone}{\SLSA{gl}{1}{1}}

\newcommand{\asltwoone}{\AKMSA{sl}{2}{1}}

\newcommand{\csub}{\alg{h}}                          
\newcommand{\dcsub}{\csub^*}

\newcommand{\killingsymb}{\kappa}                    
\DeclarePairedDelimiterXPP{\killing}[2]{\killingsymb}{\lparen}{\rparen}{}{#1,#2} 

\newcommand{\co}[1]{#1^{\vee}}
\newcommand{\srt}[1]{\alpha_{#1}}                    
\newcommand{\scrt}[1]{\co{\srt{#1}}}                 
\newcommand{\fwt}[1]{\omega_{#1}}                    

\newcommand{\wlat}{\grp{P}}                          
\newcommand{\cwlat}{\co{\wlat}}                      
\newcommand{\rlat}{\grp{Q}}                          
\newcommand{\crlat}{\co{\rlat}}                      

\DeclarePairedDelimiterXPP{\uealg}[1]{\mathsf{U}}{\lparen}{\rparen}{}{#1}        
\DeclarePairedDelimiterXPP{\extalg}[1]{\mathsf{\Lambda}}{\lparen}{\rparen}{}{#1} 

\newcommand{\Cassltwo}{Q^{\sltwo}}                   
\newcommand{\Cassltwoone}{Q^{\sltwoone}}

\newcommand{\vac}{\wun}                              
\DeclarePairedDelimiter{\ket}{\lvert}{\rangle}

\newcommand{\fghostsymb}{\VOA{bc}}

\newcommand{\hlatsymb}{\VOA{\Pi}}

\newcommand{\ntwosymb}{\VOA{N=2}}

\newcommand{\fboson}{\VOA{H}}           
\newcommand{\fghosts}{\VOA{F}}          
\newcommand{\bghosts}{\VOA{B}}          
\newcommand{\hlat}{\VOA{\Pi}}           

\newcommand{\fb}{b}				
\newcommand{\fc}{c}				
\newcommand{\hlc}{a}			
\newcommand{\hld}{d}			

\newcommand{\fgT}{T^{\fghostsymb}} 
\newcommand{\hlT}{T^{\hlatsymb}} 
\newcommand{\ntT}{L} 
\newcommand{\slT}{T} 

\newcommand{\modM}{\mathcal{M}}

\DeclarePairedDelimiterXPP{\uaffvoa}[2]{\VOA{V}^{#1}}{\lparen}{\rparen}{}{#2}     
\DeclarePairedDelimiterXPP{\saffvoa}[2]{\VOA{L}_{#1}}{\lparen}{\rparen}{}{#2}     
\newcommand{\usltwo}[1][\kk-1]{\uaffvoa{#1}{\sltwo}}                              
\newcommand{\usltwoone}[1][\kk]{\uaffvoa{#1}{\sltwoone}}                          
\newcommand{\ssltwoone}[1][\kk]{\saffvoa{#1}{\sltwoone}}                          

\newcommand{\Imaxsltwoone}[1][\kk]{\VOA{I}^{#1}}                 
\newcommand{\Imaxntwo}[1][\kk]{\VOA{I}_{\ntwosymb}^{#1}}         

\DeclarePairedDelimiterXPP{\uaffw}[2]{\VOA{W}^{#1}}{\lparen}{\rparen}{}{#2}	
\DeclarePairedDelimiterXPP{\saffw}[2]{\VOA{W}_{#1}}{\lparen}{\rparen}{}{#2}	
\newcommand{\untwo}[1][\kk]{\VOA{W}^{#1}(\sltwoone)}        
\newcommand{\sntwo}[1][\kk]{\VOA{W}_{#1}(\sltwoone)}        

\newcommand{\sltwoonemm}[1][\uu,\vv]{\VOA{A}_{1\vert0}(#1)} 
\newcommand{\ntwomm}[1][\uu,\vv]{\VOA{N}(#1)}               

\DeclarePairedDelimiterXPP{\Com}[2]{\operatorname{Com}}{\lparen}{\rparen}{}{#1,#2}    

\newcommand{\LiFilt}{\textnormal{F}_{\textnormal{Li}}} 
\newcommand{\LiGr}{\textnormal{Gr}_{\textnormal{Li}}}  

\newcommand{\wrefsymb}{\mathsf{w}}               
\newcommand{\owrefsymb}{\wrefsymb_{\perp}}       
\newcommand{\sltwooneconjsymb}{\cc}              
\newcommand{\sltwoonesfsymb}[1]{\affine{\sigma}^{#1}}     

\newcommand{\wref}{\wrefsymb \brac}              
\newcommand{\owref}{\owrefsymb \brac}            
\newcommand{\sltwooneconj}{\sltwooneconjsymb \brac}
\newcommand{\sltwoonesf}[1]{\sltwoonesfsymb{#1} \brac}    

\newcommand{\fgsfsymb}[1]{\sigma^{#1 \no{bc}}} 
\newcommand{\fgsf}[1]{\fgsfsymb{#1} \brac}

\newcommand{\hlsfsymb}[1]{\sigma^{#1}}      
\newcommand{\hlsf}[1]{\hlsfsymb{#1} \brac}

\newcommand{\ntwosfsymb}[1]{\sigma^{#1 J}}      

\DeclarePairedDelimiterXPP{\zhu}[1]{\mathsf{Zhu}}{\lbrack}{\rbrack}{}{#1}

\newcommand{\topp}{\mathrm{top}}
\DeclarePairedDelimiterXPP{\topd}[1]{\mathrm{top}}{\lbrack}{\rbrack}{}{#1}

\newcommand{\gltwoirr}[1][h,g]{\Mod{H}^{}_{#1}}                   
\newcommand{\gltwoden}[1][{[h]},g;\bar{q}]{\Mod{H}^{}_{#1}}       
\newcommand{\gltwodenext}[1][{[h]},g;\bar{q}]{\Mod{H}^{(2)}_{#1}} 

\newcommand{\fkac}[2][h,g]{\Mod{K}_{#1}^{#2}}           
\newcommand{\fatyp}[2]{\Mod{A}_{#1}^{#2}}               
\newcommand{\fikac}[2][h,g]{\Mod{L}_{#1}^{#2}}           
\newcommand{\fiatyp}[2]{\Mod{B}_{#1}^{#2}}               
\newcommand{\fdkac}[2][{[h]},g;q]{\Mod{D}_{#1}^{#2}}    
\newcommand{\fdatyp}[2][{[h]},g;0]{\Mod{C}_{#1}^{#2}}   

\newcommand{\aiq}{\mathrm{AI} \brac}                      

\newcommand{\kac}[2][h,g]{\aMod{K}_{#1}^{#2}}                 
\newcommand{\atyp}[2]{\aMod{A}_{#1}^{#2}}                     
\newcommand{\atypu}[2]{\underline{\aMod{A}}{}_{#1}^{#2}}      
\newcommand{\ikac}[2][\lambda;r,s]{\aMod{L}_{#1}^{#2}}        
\newcommand{\iatyp}[2]{\aMod{B}_{#1}^{#2}}                    
\newcommand{\iatypu}[2]{\underline{\aMod{B}}{}_{#1}^{#2}}     
\newcommand{\dkac}[2][{[h]},\lambda;r,s]{\aMod{D}_{#1}^{#2}}	
\newcommand{\datyp}[2][{[h]},n;r,s]{\aMod{C}_{#1}^{#2}}      	

\newcommand{\relhwinv}[2][\nu]{\aMod{R}_{[#1]}(#2)}	

\newcommand{\ntihw}[2][\lambda;r,s]{\Mod{H}_{#1}^{#2}}     
\newcommand{\ntrhw}[2][\lambda;r,s]{\Mod{G}_{#1}^{#2}}     
\newcommand{\ntirr}[2][j;\Delta]{\Mod{N}_{#1}^{#2}}        
\newcommand{\mtirr}[2][\lambda;r,s]{\Mod{M}_{#1}^{#2}}     

\newcommand{\hwvecntwo}[2][j;\Delta]{\ket{#1}^{#2}}

\newcommand{\hlmod}[1]{\hlat_{[#1]}}                       

\DeclareMathOperator{\tr}{tr}
\newcommand{\Gr}[1]{\bigl[#1\bigr]}                                  
\newcommand{\traceover}[1]{\tr_{\raisebox{-2pt}{$\scriptstyle #1$}}} 

\DeclareMathOperator{\chmap}{ch}
\newcommand{\ch}[1]{\chmap \Gr{#1}}                    
\newcommand{\fch}[2]{\ch{#1} \left(#2\right)}          

\newcommand{\strfun}[2][n]{\mathsf{s}_{#1}\Gr{#2}(\qq)}   

\newcommand{\bp}{Bershadsky--Polyakov}

\newcommand{\heis}{Heisenberg}
\newcommand{\km}{Kac--Moody}
\newcommand{\ks}{Kazama--Suzuki}
\newcommand{\kl}{Kazhdan--Lusztig}
\newcommand{\ns}{Neveu--Schwarz}
\newcommand{\pbw}{Poincar\'{e}--Birkhoff--Witt}
\newcommand{\wzw}{Wess--Zumino--Witten}

\newcommand{\sr}{Semikhatov realisation}
\newcommand{\srs}{\sr s}

\newcommand{\fdim}{finite-dimensional}
\newcommand{\infdim}{in\fdim}

\newcommand{\ai}{almost-irreducible}

\newcommand{\hw}{highest-weight}
\newcommand{\hwv}{\hw\ vector}
\newcommand{\hwvs}{\hwv s}
\newcommand{\hwm}{\hw\ module}
\newcommand{\hwms}{\hwm s}
\newcommand{\lw}{lowest-weight}
\newcommand{\lwv}{\lw\ vector}

\newcommand{\rhw}{relaxed highest-weight}
\newcommand{\rhwv}{\rhw\ vector}
\newcommand{\rhwvs}{\rhwv s}
\newcommand{\rhwm}{\rhw\ module}
\newcommand{\rhwms}{\rhwm s}
\newcommand{\fr}{fully relaxed}
\newcommand{\frm}{\fr\ module}
\newcommand{\frms}{\frm s}
\newcommand{\chw}{conjugate highest-weight}

\newcommand{\chwm}{\chw\ module}
\newcommand{\chwms}{\chwm s}
\newcommand{\wthw}{$\wrefsymb$-twisted highest-weight}
\newcommand{\wthwv}{\wthw\ vector}

\newcommand{\wthwm}{\wthw\ module}
\newcommand{\wthwms}{\wthwm s}

\newcommand{\va}{vertex algebra}
\newcommand{\vas}{\va s}
\newcommand{\vsa}{vertex subalgebra}

\newcommand{\sva}{vertex superalgebra}
\newcommand{\svas}{\sva s}
\newcommand{\vo}{vertex-operator}

\newcommand{\voa}{\vo\ algebra}
\newcommand{\voas}{\voa s}

\newcommand{\svoa}{\vo\ superalgebra}
\newcommand{\svoas}{\svoa s}

\newcommand{\emt}{energy-momentum tensor}
\newcommand{\emts}{\emt s}
\newcommand{\ope}{operator-product expansion}
\newcommand{\opes}{\ope s}
\newcommand{\qhr}{quantum hamiltonian reduction} 

\newcommand{\iqhr}{inverse \qhr}
\newcommand{\sce}{simple-current extension}
\newcommand{\sces}{\sce s}
\newcommand{\uea}{universal enveloping algebra}

\makeatletter
\renewcommand\author@andify{%
  \nxandlist {\unskip ,\penalty-1 \space\ignorespaces}%
    {\unskip {} \@@and~}%
    {\unskip \penalty-2 \space \@@and~}%
}
\makeatother

\makeatletter
\renewcommand{\andify}{%
	\nxandlist{\unskip, }{\unskip{} \@@and~}{\unskip \space \@@and~}
}
\makeatother

\DeclareRobustCommand{\SkipTocEntry}[5]{}

\usepackage{xpatch}
\makeatletter
\xpatchcmd{\@tocline}
          {\hfil\hbox to\@pnumwidth{\@tocpagenum{#7}}\par}
          {\ifnum#1<0\hfill\else\dotfill\fi\hbox to\@pnumwidth{\@tocpagenum{#7}}\par}
          {}{}
\makeatother

\begin{document}

\title{$\sltwoone$ minimal models I: classification of irreducible modules}

\author[T~Creutzig]{Thomas Creutzig}
\address[Thomas Creutzig]{
	Department Mathematik\\
	FAU Erlangen–Nürnberg\\
	Cauerstraße 11, 91058, Erlangen, Germany.
}
\email{creutzigt@math.fau.de}

\author[J~Fasquel]{Justine Fasquel}
\address[Justine Fasquel]{
	Université Bourgogne Europe\\
	CNRS, IMB UMR 5584\\
	21000 Dijon, France\\
	\hspace{5cm}
	Department Mathematik\\
	FAU Erlangen–Nürnberg\\
	Cauerstraße 11, 91058, Erlangen, Germany.
}
\email{justine.fasquel@u-bourgogne.fr}

\author[N~Genra]{Naoki Genra}
\address[Naoki Genra]{
	Faculty of Science, Academic Assembly\\
	University of Toyama\\
	3190 Gofuku, Toyama, Japan, 930--8555.
}
\email{genra@sci.u-toyama.ac.jp}

\author[D~Ridout]{David Ridout}
\address[David Ridout]{
	School of Mathematics and Statistics \\
	University of Melbourne \\
	Parkville, Australia, 3010.
}
\email{david.ridout@unimelb.edu.au}

\begin{abstract}
	We explicitly classify the irreducible weight representations of the affine vertex superalgebra $\mathsf{A}_{1|0}(\mathsf{u},\mathsf{v})$ associated with $\mathfrak{sl}_{2|1}$ at all admissible levels $\mathsf{k}=-1+\frac{\mathsf{u}}{\mathsf{v}}$, with $\mathsf{u},\mathsf{v}\geq1$ and $\gcd\set{\mathsf{u},\mathsf{v}}=1$.
	For $\mathsf{v}=1$, this follows easily from Zhu methods using an observation of Gorelik and Serganova.
	Every irreducible weight module is necessarily highest-weight.
	When $\mathsf{v}>1$, we first establish an inverse quantum hamiltonian reduction relating $\mathsf{A}_{1|0}(\mathsf{u},\mathsf{v})$ to the $N=2$ superconformal minimal models (unitary if $\mathsf{u}=1$ and nonunitary otherwise).
	With this, we construct a complete set of irreducible fully relaxed $\mathsf{A}_{1|0}(\mathsf{u},\mathsf{v})$-modules as well as certain reducible ones.
	The latter are then decomposed to obtain a complete set of irreducible highest-weight modules.
	We also explicitly describe the spectral-flow orbits of all these irreducibles, for every $\mathsf{v}\geq1$, thereby removing the lower-bounded restriction from our classification.
\end{abstract}

\maketitle

\markleft{T~CREUTZIG, J~FASQUEL, N~GENRA AND D~RIDOUT} 

\tableofcontents

\onehalfspacing

\section{Introduction}

\subsection{Background}

Two of the central problems in the theory of \voas\ are to classify the strongly rational W-algebras and to understand their representation theories.
Significant progress has been made on the former, see for example \cite{AraAss10,AraRat12b,AraRat19,McRRat21}, but much remains to be done.
The latter problem is however now very well understood.
In particular, the module category in the strongly rational case carries the structure of a modular fusion category \cite{HuaVer04a}.
It is therefore natural to turn our attention toward more elaborate representation theories, for example those in which the relevant module categories are nonfinite, nonsemisimple, or both.
Such categories arise ubiquitously in logarithmic conformal field theory.
More specifically, they describe the representation theory of those W-algebras that are not strongly rational.

For affine \voas, strong rationality is closely related to integrability.
More precisely, if $\alg{g}$ is a simple Lie algebra, then the simple affine \voa\ $\saffvoa{\kk}{\alg{g}}$ is strongly rational if and only if the level $\kk$ is a nonnegative integer \cite{FreVer92}.
This corresponds exactly to $\saffvoa{\kk}{\alg{g}}$ being an integrable \hwm\ of the untwisted affine Kac--Moody algebra $\affine{\alg{g}}$.
These strongly rational structures are tidily connected to the conformal field theories known as the \wzw\ models \cite{WitNon84}.
From both the representation-theoretic and physical perspectives, nonnegative-integer levels therefore constitute the first distinguished family of affine \voas.

The next natural class to consider is the admissible levels.
Introduced by Kac and Wakimoto \cite{KacWak88}, admissibility extends the notion of integrability to levels that are certain rational numbers.
While admissible \hwms\ are in general no longer integrable, they retain several remarkable features including a closed formula for characters that yields a weak version of modular invariance.
Further evidence for their naturality is provided by Arakawa's proof that category $\affine{\mathcal{O}}_{\kk}$ for $\saffvoa{\kk}{\alg{g}}$ is finite and semisimple when $\kk$ is admissible \cite{AraRat12}.
(This is of course not true for the full weight category \cite{GabFus01,RidFus10,KawRel19} when $\kk$ is not a nonnegative integer.)

Simple W-algebras may nevertheless be strongly rational at certain admissible levels, often referred to as exceptional \cite{AraRat19}.
In this language, the exceptional levels for the $\saffvoa{\kk}{\alg{g}}$ are precisely the nonnegative integers.
At the other extreme, the exceptional levels for the principal W-algebras are those for which the denominator of the level exceeds a certain $\alg{g}$-dependent bound.
An important observation is that for given $\alg{g}$ and some admissible level $\kk$, at least one of the W-algebras is strongly rational.

The dream is then to reconstruct the representation theory of an affine \voa, at an admissible level, from that of its exceptional W-algebra.
Happily, this dream is on the way to becoming reality thanks to a formalism known as inverse \qhr\ that has been intensively developed over the last decade.
Recall that W-algebras may be constructed from affine \voas\ using \qhr\ \cite{FeiQua90,KacQua03}.
More precisely, \qhr\ associates to a universal affine \voa\ $\uaffvoa{\kk}{\alg{g}}$ and a choice of nilpotent element $f\in\alg{g}$ a BRST complex whose cohomology defines the W-algebra $\uaffw{\kk}{\alg{g},f}$.

Concretely, a reconstruction by inverse \qhr\ takes the form of a conformal embedding that realises an affine \voa\ as a \vsa\ of the tensor product of one of its W-algebras with a suitable auxiliary free-field \va.
The first example of such embedding appears in the work of Semikhatov \cite{SemInv94} for $\alg{g}=\sltwo$.
It has since been significantly developed by Adamovi\'{c} \cite{AdaRea17} who showed how this tool could be used to explore the representation theory of $\saffvoa{\kk}{\sltwo}$ at non-integer admissible levels $\kk$.
He also extended the formalism to the simple Lie superalgebra $\osponetwo$.

The scope of inverse \qhr\ has expanded significantly in recent years.
Notably, the theory is now sufficiently developed that one can intrinsically classify irreducible weight modules for simple (nonexceptional) W-algebras \cite{AdaRea20,AdaWei23}.
This has been successfully carried out for $\SLA{sl}{3}$ with denominator $2$ \cite{AdaRel21,FasMod24}, with partial extensions to $\SLA{sl}{n}$ with subregular and hook-type W-algebras \cite{FehSub21,FehInv23}.
Inverse reduction also effectively facilitates modularity studies of W-algebra module categories \cite{FehCla20,FasMod24}.
In the case of $\SLA{sl}{2}$ at any admissible level, it was key to proving a logarithmic Verlinde formula \cite{Creutzig:2024ehv}, to proving the existence and rigidity of a vertex tensor category structure \cite{Creutzig:2023rlw, Creutzig:2024trv}, and to proving a \kl\ correspondence with a partially semisimplified quantum supergroup of type $\SLSA{sl}{2}{1}$ \cite{Creutzig:2026bhm}.
On a more algebraic note, inverse reduction is playing a role in better characterising so-called partial \qhr\ \cite{FasOrt23,CreStr24,FasCon24,FasVir24,FasRed26}.
With $\alg{g}=\SLSA{psl}{2}{2}$, it even explains the relationship between symplectic fermions and certain $N=4$ superconformal minimal models \cite{FehPri25}.

The present work applies inverse \qhr\ to prove the classification of irreducible weight modules for the affine \svoa\ $\ssltwoone$ at all admissible levels.
Such a classification was an important goal in the early physics literature, see for example \cite{BowRep96,LudFre00,SalSU206}, inspired by applications to $N=2$ noncritical superstrings and certain statistical models.
Unfortunately, these investigations were hindered by an incomplete understanding of the representation theory (although the proposals for nonnegative-integer $\kk$ are essentially correct).

From a mathematical perspective, $\ssltwoone$ is the natural first example to study in which the Lie superalgebra has isotropic roots.
Aside from the levels $\kk=1$ and $\kk=-\frac12$, which were realised in \cite{CreRel11,CreWAl11} as \sces\ of $\uaffvoa{}{\gloneone}$, rigorous results have only appeared very recently.
In particular, nonnegative-integer levels lead to integrable \hwms\ \cite{GorInt17} and the \hw\ $\ssltwoone[1/2]$-modules were classified in \cite{LiAff25} using Zhu techniques.
Even more recently, Gorelik and Kac proved \cite{GorQua25} a general theorem that allows one to classify, in principle, the irreducible \hwms\ at all admissible levels.
This opens the door to a classification of all irreducible weight modules using the coherent family technology of \cite{MatCla00,DimStr00}, as explained in \cite{KawRel19}.

As this door opened while we were writing up this paper, we report only the inverse-reduction proof.
In any case, we believe that inverse reduction is a preferable path to classification because it automatically gives access to character formulae, modular transformations and (conjecturally) Grothendieck fusion coefficients.

\subsection{Outline and results}

We start, in \zcref{sec:sl21}, by fixing our conventions for the simple basic Lie superalgebra $\sltwoone$.
After recalling the familiar classification of \fdim\ irreducible $\sltwoone$-modules in terms of (typical and atypical) Kac modules and their simple quotients (\zcref{prop:fdimirrclass}), we extend the classification to all irreducible weight $\sltwoone$-modules (\zcref{cor:infdimirrclass}).
Of particular importance for what follows are the $\sltwoone$-modules $\fdkac{\parity}$ obtained by inducing dense $\gltwo$-modules.
We refer to any $\sltwoone$-module as dense if it decomposes into dense $\gltwo$-modules.
Given this, we show that there are two distinct mechanisms by which $\fdkac{\parity}$ may be reducible (atypical).
If it was induced from a reducible dense $\gltwo$-module, then its composition factors are ($\wrefsymb$-twisted) \hw\ $\sltwoone$-modules.
However, if it is induced from an irreducible $\gltwo$-module, then its composition factors are dense.
Moreover, the second case can only arise when the $\sltwoone$ Casimir acts trivially.

\zcref{sec:ingredients} collects the vertex-algebraic ingredients that we will need to set up the machinery for our inverse \qhr.
First, we review the universal affine \svoa\ $\usltwoone$ and its simple quotient $\ssltwoone$.
As we are mostly interested in the admissible levels $\kk=-1+\frac{\uu}{\vv}\in\QQ_{>0}$, for which $\usltwoone$ and $\ssltwoone$ are not isomorphic \cite{GorSim06}, we will frequently denote the simple quotient by $\sltwoonemm$.
These are the \svoas\ of the $\sltwoone$ minimal models.
We then introduce the three auxiliary \svas\ that appear in the \iqhr: the fermionic ghost system $\fghosts$, the half-lattice vertex algebra $\hlatsymb$ and the $\ntwosymb$ superconformal algebras $\untwo$ (universal) and $\sntwo = \ntwomm$ (simple), the latter requiring that $\uu\ge1$ and $\vv\ge2$.
For later use, we also recall the classification \cite{AdaRep98} of irreducible weight $\ntwomm$-modules (with the parameterisation used in \cite{CreUni19}).
These $\ntwosymb$ \svoas\ are strongly rational when $\uu=1$.

Inverse \qhr\ for $\sltwoone$ is developed in \zcref{sec:iqhr}.
Our first main results generalise the realisations of Semikhatov \cite{SemInv94} and Adamovi\'c \cite{AdaRea17} for $\alg{g}=\sltwo$.
More precisely, \zcref{thm:IQHR} gives an explicit conformal embedding $\usltwoone\hookrightarrow\untwo\otimes\fghostsymb\otimes\hlatsymb$, whenever $\kk\neq-1$, while \zcref{thm:simple_embedding} shows that this descends to an embedding of minimal models $\sltwoonemm\hookrightarrow\ntwomm\otimes\fghostsymb\otimes\hlatsymb$, when $\vv\geq2$.
As usual, the difficulty lies in establishing the injectivity of these maps.
In the universal case, this is proved by passing to the associated graded algebra using Li's filtration and identifying a triangular structure in the leading terms of the \pbw\ monomials.
The analogous result for the simple quotients now follows by proving that the restriction functor induced by the universal embedding results in a correspondence between \ai\ $\untwo$-modules and $\usltwoone$-modules (\zcref{thm:almost_irred}).
We note that the universal embedding does not descend when $\vv=1$, indicating that the representation theory of the $\sltwoonemm[\uu,1]$ will need to be determined separately.

\zcref{sec:wtmod} is devoted to the classification of irreducible weight $\sltwoonemm$-modules.
This classification only addresses the \ns\ sector, but the Ramond classification follows easily because this sector may be obtained from the \ns\ one by applying a spectral-flow functor.
We first show that every irreducible weight $\sltwoonemm$-module is a spectral-flow twist of a \rhwm\ (\zcref{prop:irr->lb,cor:irr->lb}).
The classification of irreducible weight modules thereby reduces to that of irreducible \rhwms, together with a description of their spectral-flow orbits.

The case $\vv=1$ is treated directly using the Zhu algebra of $\sltwoonemm[\uu,1]$, which is readily computed from a remark of Gorelik and Serganova \cite{GorInt17}.
In this case, every irreducible weight module is \hw\ with a \fdim\ top space.
They are listed in \zcref{thm:classv=1} and their spectral-flow orbits are pictured in \zcref{fig:sf-orbits-v=1}.
As spectral flow does not preserve the typicality of top spaces, we modify the notions of typicality and atypicality so that it applies to entire spectral-flow orbits.

We shall refer to \emph{continuously} parameterised sets of modules as families to emphasise whether the modules are generic (typical) or not (atypical).
With this, the classification of irreducible lower-bounded weight $\sltwoonemm[\uu,1]$-modules is as follows:
\begin{itemize}
	\item The $1$-parameter family of \hw\ typicals $\kac{}$, with $h=0,1,\dots,\uu-2$ and $g \ne -h,h+2 \bmod 2\uu$.
	\item The \hw\ atypicals $\atyp{h,g}{}$, with $h=0,1,\dots,\uu-2$ and $g = -h \bmod 2\uu$.
	\item The \hw\ atypicals $\atyp{h,g}{}$, with $h=0,1,\dots,\uu-2$ and $g = h+2 \bmod 2\uu$.
	\item The \hw\ atypical $\atyp{\uu-1,1-\uu}{}$.
\end{itemize}
Here, the pair $(h,g)$ represents the highest weight, with $h$ and $g$ being the respective eigenvalues of the Cartan elements $H_0$ and $G_0$ of $\asltwoone$ (see \zcref{sec:sl21alg,sec:sl21mm}).
In the horizontal subalgebra, these elements correspond to the $\sltwo$- and the orthogonal $\glone$-subalgebra.
(There is also a global parity label that we are suppressing here for simplicity.)

When $\vv>1$, we instead use \iqhr\ to construct the irreducibles directly from those of the $\ntwosymb$ minimal model $\ntwomm$ following the methodology developed in \cite{AdaWei23} for the \bp\ algebra.
We start by showing that every irreducible \fr\ $\sltwoonemm$-module is isomorphic to one of those constructed using inverse \qhr\ (\zcref{prop:completeness_relaxed_mod_simple}).
Moreover, the latter come in families whose members are irreducible for all but exactly two values of a certain parameter (\zcref{cor:relaxed-mm}).
Every irreducible \hw\ $\sltwoonemm$-module with an \infdim\ top space is then a quotient of one of the reducible fully relaxed modules (\zcref{thm:completeness_hw_infdim}).
Finally, every irreducible \hwm\ with a \fdim\ top space is the spectral flow of an irreducible \wthwm\ with an \infdim\ top space (\zcref{thm:completeness_hw_finitedim}).
\zcref{cor:identifying_relaxed_mod_simple,thm:class-hw-irreps} then give the complete list of irreducible lower-bounded weight $\sltwoonemm$-modules.
Their spectral-flow orbits are depicted in \zcref{fig:sf-orbits-fr,fig:sf-orbits-hw-typ,fig:sf-orbits-hw-atyp1,fig:sf-orbits-hw-atyp2,fig:sf-orbits-hw-atyp3,fig:sf-orbits-u=1}.

To describe the classification for $\vv>1$, it is convenient to introduce several parameterisations:
\begin{equation}
	\begin{aligned}
		\lambda_{r,s} &= r-1 - \frac\vv\uu s, \\
		h_{s,r} &= s-1 - \frac\uu\vv r, \\
		g_{\lambda} &= 1 - \frac\uu\vv (\lambda-1)
	\end{aligned}
	\qquad
	\begin{aligned}
		\Delta_{\lambda;r,s} &= \frac{(\uu r-\vv s)^2 - \uu^2 (\lambda-1)^2}{4\uu\vv}, \\
		\nabla_{n;r,s} &= \frac{(\uu r-\vv s)^2 - (\uu(r+n)-\vv s)^2}{4\uu\vv}.
	\end{aligned}
\end{equation}
Here, $n$, $r$ and $s$ are integers while $\lambda$ is a complex number.

It is perhaps useful to first summarise our classification results in the special case when $\uu=1$.
This corresponds to $\kk$ being \emph{boundary-admissible}; it also means that the $\ntwosymb$ minimal model $\ntwomm$ is strongly rational.
In any case, a complete set of irreducible lower-bounded weight $\sltwoonemm[1,\vv]$-modules is as follows:
\begin{itemize}
	\item The $1$-parameter family of \frms\ $\datyp[{[h]},n;r,0]{}$, where $r=1,2,\dots,\vv-1$, $n=-2,-4,\dots,-2r$ and $[h] \in \CC/2\ZZ$ satisfies $[h] \ne [h_{0,r}+\delta_{n,-2r}], [h_{\uu,\vv-r}+\delta_{n,-2r}]$.
	The top space of each member has conformal weight $\nabla_{n;r,0}$ and maximal $G_0$-eigenvalue $g=h_{0,r+n}+2 - \delta_{n,-2r}$.
	The $H_0$-eigenvalues of the top space vectors of maximal $\gltwo$-module comprise the coset $[h]$.
	\item The irreducible \hwms\ $\iatyp{n;r,0}{}$, with \infdim\ top spaces, where $r=1,\dots,\vv-1$ and $n=-2,-4,\dots,-2r$.
	The top space has conformal weight $\nabla_{n;r,0}$ and the highest weight $(h,g)$ is given by $h=h_{0,r} + \delta_{n,-2r}$ and $g=h_{0,r+n}+2 - \delta_{n,-2r}$.
	\item The irreducible \hwms\ $\iatypu{n;r,0}{}$, with \infdim\ top spaces, where $r=1,\dots,\vv-1$ and $n=-2,-4,\dots,-2r$.
	The top space has conformal weight $\nabla_{n;r,0}$ and the highest weight has $h=h_{\uu,\vv-r} - \delta_{n,-2r}$ and $g=-h_{\uu,\vv-r-n} - \delta_{n,-2r}$.
	\item The $\wrefsymb$-twists of the \hwms\ with \infdim\ top spaces.
	Here, $\wrefsymb$ denotes the nontrivial Weyl reflection of $\sltwoone$.
	\item The irreducible \hwms\ $\atypu{n;0}{}$, with \fdim\ top spaces, where $n=-1,-3,\dots,-2\vv+3$.
	The top space has conformal weight $\nabla_{n-1;\vv,0}$ and the highest weight has $h=\uu-1$ and $g=-(\uu-1)-(n-1)\uu/\vv$.
	\item The vacuum module $\atyp{0;0}{}$.
\end{itemize}
In this case, we should regard the \frms\ as being typical and the \hwms\ as atypical.

The general classification of irreducible lower-bounded weight $\sltwoonemm$-modules (with $\uu,\vv>1$) is a little more complicated.
For brevity, note that (if present) $r$ always runs over the set $1,2,\dots,\vv-1$ and that $s$ runs over $1,2,\dots,\uu-1$.
A complete set is then the following:
\begin{itemize}
	\item The $2$-parameter family of \frms\ $\dkac{}$, where $\lambda \in \CC$ satisfies $\lambda \notin [\lambda_{r,s}], [\lambda_{\vv-r,\uu-s}]$ and $[h] \in \CC/2\ZZ$ satisfies $[h] \ne [h_{s,r}], [h_{\uu-s,\vv-r}]$.
	The top space has conformal weight $\Delta_{\lambda;r,s}$, maximal $G_0$-eigenvalue $g_{\lambda}$ and $H_0$-eigenvalues $[h]$.
	Moreover, we have $\dkac[{[h]},\lambda;r,s]{} \cong \dkac[{[h]},\lambda;\vv-r,\uu-s]{}$.
	\item The $1$-parameter family of \frms\ $\datyp{}$, where $n \in 2\ZZ$ and $[h] \ne [h_{s,r} + \delta_{n,0}]$, $[h_{\uu-s,\vv-r} + \delta_{n,0}]$.
	The top space has conformal weight $\nabla_{n;r,s}$, maximal $G_0$-eigenvalue $h_{s,r+n}+2 - \delta_{n,0}$ and $H_0$-eigenvalues $[h]$.
	\item The $1$-parameter family of \frms\ $\datyp[{[h]},n;r,0]{}$, where $n=-2,-4,\dots,-2r$ and $[h] \ne [h_{0,r} + \delta_{n,-2r}]$, $[h_{\uu,\vv-r} + \delta_{n,-2r}]$.
	The top space has conformal weight $\nabla_{n;r,0}$, maximal $G_0$-eigenvalue $h_{0,r+n}+2 - \delta_{n,-2r}$ and $H_0$-eigenvalues $[h]$.
	\item The $1$-parameter family of \hwms\ $\ikac{}$, with \infdim\ top spaces, where $\lambda \notin [\lambda_{r,s}]$, $[\lambda_{\vv-r,\uu-s}]$.
	The top space has conformal weight $\Delta_{\lambda;r,s}$ and the highest weight has $h=h_{s,r}$ and $g=g_\lambda$.
	\item The \hwms\ $\iatyp{n;r,s}{}$, with \infdim\ top spaces, where $n\in 2\ZZ$.
	The top space has conformal weight $\nabla_{n;r,s}$ and the highest weight has $h=h_{s,r}-\delta_{n,0}$ and $g=h_{s,r+n}+2-\delta_{n,0}$.
	\item The \hwms\ $\iatypu{n;r,s}{}$, with \infdim\ top spaces, where $n\in 2\ZZ$.
	The top space has conformal weight $\nabla_{n;\vv-r,\uu-s}$ and the highest weight has $h=h_{s,r}+\delta_{n,0}$ and $g=-h_{s,r-n}-\delta_{n,0}$.
	\item The \hwms\ $\iatyp{n;r,0}{}$, with \infdim\ top spaces, where $n=-2,-4,\dots,-2r$.
	The top space has conformal weight $\nabla_{n;r,0}$ and the highest weight has $h=h_{0,r}+\delta_{n,-2r}$ and $g=h_{0,r+n}+2-\delta_{n,-2r}$.
	\item The \hwms\ $\iatypu{n;r,0}{}$, with \infdim\ top spaces, where $n=-2,-4,\dots,-2r$.
	The top space has conformal weight $\nabla_{n;r,0}$ and the highest weight has $h=h_{\uu,\vv-r}-\delta_{n,-2r}$ and $g=-h_{\uu,\vv-r-n}-\delta_{n,-2r}$.
	\item The $\wrefsymb$-twists of the \hwms\ with \infdim\ top spaces.
	\item The $1$-parameter family of \hwms\ $\kac[\lambda;s]{}$, with \fdim\ top spaces, where $\lambda \notin [\lambda_{0,s}]$, $[\lambda_{\vv,\uu-s}]$.
	The top space has conformal weight $\Delta_{\lambda;0,s}$ and the highest weight has $h=s-1$ and $g=g_\lambda$.
	\item The \hwms\ $\atyp{n;s}{}$, with \fdim\ top spaces, where $n\in2\ZZ+1$.
	The top space has conformal weight $\nabla_{n+1;0,s}$ and the highest weight has $h=s-1$ and $g=s+1-(n+1)\uu/\vv$.
	\item The \hwms\ $\atypu{n;s}{}$, with \fdim\ top spaces, where $n\in2\ZZ+1$.
	The top space has conformal weight $\nabla_{n-1;v,\uu-s}$ and the highest weight has $h=s-1+\delta_{n,1}$ and $g=-(s-1)-(n-1)\uu/\vv-\delta_{n,1}$.
	\item The \hwms\ $\atypu{n;0}{}$, with \fdim\ top spaces, where $n=-1,-3,\dots,-2\vv+3$.
	The top space has conformal weight $\nabla_{n-1;\vv,0}$ and the highest weight has $h=\uu-1$ and $g=-(\uu-1)-(n-1)\uu/\vv$.
	\item The vacuum module $\atyp{0;0}{}$.
\end{itemize}
In this case, the typicals are the $2$-parameter \frms.

We conclude \zcref{sec:wtmod} with a selection of simple examples that illustrate our classification.
In particular, we check our results against the recent \hw\ classification results of Li and Wang \cite{LiAff25} for $\sltwoonemm[1,2]$ ($\kk=-\frac12$) and $\sltwoonemm[3,2]$ ($\kk=\frac12$).
We also note the appearance of finite-order simple currents when $\uu=1$ (the boundary-admissible case) and explain how the corresponding extension for $\sltwoonemm[1,4]$ results in a minimal model with $\SLSA{spo}{2}{3}$-symmetry.

\subsection*{Acknowledgements}
\addtocontents{toc}{\SkipTocEntry}

We thank Dra\v{z}en Adamovi\'{c}, Shigenori Nakatsuka and Qing Wang for discussions related to the research reported here.
TC is supported by DFG project Projektnummer 551865932.
JF’s research has received support from a University of Melbourne Establishment Grant and an Andrew Sisson Support Package (2025). She is currently supported by the Alexander von Humboldt Foundation and by a PEPS JCJC Grant (2026).
The work of NG is supported by JSPS KAKENHI Grant Number JP24K16888
and JP26H01997.
DR's research is supported by the Australian Research Council Discovery Project DP260105146.

\subsection*{AI disclosure}
\addtocontents{toc}{\SkipTocEntry}

No generative or agentive AI models have been used to carry out the research presented in this paper.

\section{Representation theory of $\sltwoone$} \label{sec:sl21}

Here, we briefly outline our conventions for the simple complex Lie superalgebra $\sltwoone$ and review the well known classification of its \fdim\ irreducible modules.
This is then extended to a classification of its irreducible weight modules.

\subsection{The simple Lie superalgebra $\sltwoone$} \label{sec:sl21alg}

Recall that $\sltwoone$ is the vector superspace of endomorphisms of $\CC^{2\vert1}$ with zero supertrace, equipped with the usual graded commutator.
Let $E_{ij}$ denote the $3 \times 3$ matrix whose $(i,j)$-th entry is $1$ and whose other entries are all $0$.
A convenient basis of $\sltwoone$, with indicated parity, is then the following:
\begin{equation} \label{eq:basissl21}
	\begin{gathered}
		E = E_{12}, \quad H = E_{11}-E_{22}, \quad F = E_{21}, \quad G = E_{11}+E_{22}+2E_{33} \\
		e^+ = E_{32}, \quad f^+ = -E_{31}, \quad e^- = E_{13}, \quad f^- = E_{23}
	\end{gathered}
	\qquad
	\begin{gathered}
		\text{(even),} \\
		\text{(odd).}
	\end{gathered}
\end{equation}
We record the following facts about this basis:
\begin{itemize}
	\item The even subalgebra is isomorphic to $\gltwo \cong \sltwo \oplus \glone$,
	where $\sltwo = \spn\set{E,H,F}$ and $\glone = \spn\set{G}$.
	\item We fix the Cartan subalgebra to be $\csub = \spn\set{G,H}$.
	\item The odd elements span a direct sum of two $\gltwo$-modules, both of which restrict to the fundamental module of $\sltwo$.
	These elements are normalised so that $\comm{E}{f^{\pm}} = e^{\pm}$ and $\comm{F}{e^{\pm}} = f^{\pm}$.
	\item For the odd elements, the symbol $e$ or $f$ indicates that the $H$-eigenvalue is $1$ or $-1$, respectively, while the index $\pm$ indicates that the $G$-eigenvalue is $\pm1$.
	\item The nonzero anticommutators are given by
	\begin{equation} \label{eq:acommsl21}
		\acomm{e^+}{e^-} = E, \quad \acomm{e^+}{f^-} = -\tfrac{1}{2} (H-G), \quad \acomm{e^-}{f^+} = -\tfrac{1}{2} (H+G), \quad \acomm{f^+}{f^-} = -F.
	\end{equation}
	We thus have two subalgebras isomorphic to $\gloneone$: $\csub \oplus \spn\set{e^{\pm},f^{\mp}}$.
\end{itemize}

The supertrace form $\killingsymb$ in the defining representation \eqref{eq:basissl21} is invariant and nondegenerate.
Explicitly, we have
\begin{equation} \label{eq:killingsl21}
	\begin{aligned}
		\killing{H}{H} &= -\killing{G}{G} = 2, \\
		-\killing{e^+}{f^-} &= \killing{f^-}{e^+} = 1,
	\end{aligned}
	\quad
	\begin{aligned}
		\killing{E}{F} &= \killing{F}{E} = 1, \\
		-\killing{e^-}{f^+} &= \killing{f^+}{e^-} = 1,
	\end{aligned}
\end{equation}
with all other combinations of basis elements giving zero.
The supertrace form in the adjoint representation (the Killing form) is $2\killingsymb$ and so the dual Coxeter number of $\sltwoone$ is $1$.
The Casimir element is fixed by $\killingsymb$ as usual:
\begin{equation} \label{eq:casimirsl21}
	\Cassltwoone = \tfrac{1}{2} H^2 - \tfrac{1}{2} G^2 + EF + FE + e^+f^- - f^-e^+ + e^-f^+ - f^+e^-.
\end{equation}

Let $\srt{}$ denote the even root with root vector $E$ and $\srt{\pm}$ the odd root corresponding to $e^{\pm}$, so that \eqref{eq:acommsl21} gives $\srt{} = \srt{+} + \srt{-}$.
The nondegenerate form $\killingsymb$ lifts to $\dcsub$, giving $\norm{\srt{}}^2 = 2$ and $\norm{\srt{\pm}}^2 = 0$, hence $\bilin{\srt{+}}{\srt{-}} = 1$.
The coweight lattice $\cwlat$ may therefore be naturally identified with the root lattice $\rlat$.
As coroots are only defined for roots with nonzero norm, the coroot lattice $\crlat$ is the $\ZZ$-span of $\scrt{} = H$ in $\csub$.
The weight ``lattice'' $\wlat$ is thus the sum of the $\ZZ$-span of $\fwt{} = \frac{1}{2} \srt{}$ and the subspace of $\dcsub$ orthogonal to $\srt{}$.
We picture these lattices in \zcref{fig:sl21roots}.

\begin{figure}
	\begin{tikzpicture}[scale=0.6]
		\draw[gray,<->] (-5,0) -- node[pos=0.99,right,black] {$h$} (5,0);
		\draw[gray,<->] (0,-3) -- node[pos=0.99,above,black] {$g$} (0,3);
		\foreach \i in {-4,-2,0,2,4} \node[wt] at (\i,2) {};
		\foreach \i in {-3,-1,1,3} \foreach \j in {-3,-1,1,3} \node[wt] at (\i,\j) {};
		\node[wt] at (4,0) {};
		\node[wt,label={above:$H$}] at (2,0) {};
		\node[wt] at (0,0) {};
		\node[wt] at (-2,0) {};
		\node[wt] at (-4,0) {};
		\node[wt] at (4,-2) {};
		\node[wt] at (2,-2) {};
		\node[wt,label={left:$G$}] at (0,-2) {};
		\node[wt] at (-2,-2) {};
		\node[wt] at (-4,-2) {};
		\node at (-4.5,3.5) {$\cwlat$};
		\begin{scope}[shift={(11.5,0)}]
			\draw[gray,<->] (-5,0) -- node[pos=0.99,right,black] {$h$} (5,0);
			\draw[gray,<->] (0,-3) -- node[pos=0.99,above,black] {$g$} (0,3);
			\foreach \i in {-4,-2,...,4} \node[wt] at (\i,-2) {};
			\foreach \i in {-3,-1,...,3} \foreach \j in {-3,3} \node[wt] at (\i,\j) {};
			\node[wt] at (3,-1) {};
			\node[wt,label={below:$\srt{-}$}] (e-) at (1,-1) {};
			\node[wt] (f-) at (-1,-1) {};
			\node[wt] at (-3,-1) {};
			\node[wt] at (4,0) {};
			\node[wt,label={below right:$\srt{}$}] (E) at (2,0) {};
			\node[wt] at (0,0) {};
			\node[wt] (F) at (-2,0) {};
			\node[wt] at (-4,0) {};
			\node[wt] at (3,1) {};
			\node[wt,label={above:$\srt{+}$}] (e+) at (1,1) {};
			\node[wt] (f+) at (-1,1) {};
			\node[wt] at (-3,1) {};
			\node[wt] at (4,2) {};
			\node[wt] at (2,2) {};
			\node[wt,label={left:$\srt{\perp}$}] at (0,2) {};
			\node[wt] at (-2,2) {};
			\node[wt] at (-4,2) {};
			\draw[red] (E) -- (e+) -- (f+) -- (F) -- (f-) -- (e-) -- (E);
			\node at (-4.5,3.5) {$\rlat$};
		\end{scope}
		\begin{scope}[shift={(0,-8)}]
			\draw[gray,<->] (-5,0) -- node[pos=0.99,right,black] {$h$} (5,0);
			\draw[gray,<->] (0,-3) -- node[pos=0.99,above,black] {$g$} (0,3);
			\node[wt] at (4,0) {};
			\node[wt,label={above:$H$}] at (2,0) {};
			\node[wt] at (0,0) {};
			\node[wt] at (-2,0) {};
			\node[wt] at (-4,0) {};
			\node at (-4.5,3.5) {$\crlat$};
		\end{scope}
		\begin{scope}[shift={(11.5,-8)}]
			\draw[gray,<->] (-5,0) -- node[pos=0.99,right,black] {$h$} (5,0);
			\draw[gray,<->] (0,-3) -- node[pos=0.99,above,black] {$g$} (0,3);
			\foreach \i in {-4,...,4} \draw[ultra thick] (\i,-2.5) -- (\i,2.5);
			\node[wt,label={below right:$\srt{-}$}] (e-) at (1,-1) {};
			\node[wt] (f-) at (-1,-1) {};
			\node[wt,label={below right:$\srt{}$}] (E) at (2,0) {};
			\node[wt] (F) at (-2,0) {};
			\node[wt,label={above right:$\srt{+}$}] (e+) at (1,1) {};
			\node[wt] (f+) at (-1,1) {};
			\draw[red] (E) -- (e+) -- (f+) -- (F) -- (f-) -- (e-) -- (E);
			\node at (-4.5,3.5) {$\wlat$};
		\end{scope}
	\end{tikzpicture}
\caption{%
	The coweight lattice $\cwlat \subset \csub$, the root lattice $\rlat \subset \dcsub$, the coroot lattice $\crlat \subset \csub$ and the weight ``lattice'' $\wlat \subset \dcsub$ of $\sltwoone$.
	The axes correspond to the scalars $g$ and $h$ obtained by pairing with $G$ and $H$, respectively.
	The red hexagon connects the roots of $\sltwoone$.
	We also indicate the nonroot $\srt{\perp} = \srt{+}-\srt{-} \in \rlat$.
} \label{fig:sl21roots}
\end{figure}

The symmetry group of the root system of $\sltwoone$ is isomorphic to $\ZZ_2 \times \ZZ_2$.
The nontrivial automorphisms $\wrefsymb$, $\owrefsymb$ and $\sltwooneconjsymb = \wrefsymb \owrefsymb = \owrefsymb \wrefsymb$ of this group are isometries, acting on the basis $\set{\srt{+}, \srt{-}}$ of $\dcsub$ as follows:
\begin{equation}
	\wref{\srt{\pm}} = -\srt{\mp}, \quad \owref{\srt{\pm}} = \srt{\mp}, \quad \sltwooneconj{\srt{\pm}} = -\srt{\pm}.
\end{equation}
All extend to automorphisms of $\sltwoone$ and their actions on the basis \eqref{eq:basissl21} are given by
\begin{equation} \label{eq:autssl21}
	\begin{aligned}
		\wref{E} &= F, & \wref{F} &= E, & \wref{G} &= G, & \wref{H} &= -H, & \wref{e^{\pm}} &= \pm f^{\pm}, & \wref{f^{\pm}} &= \pm e^{\pm}, \\
		\owref{E} &= E, & \owref{F} &= F, & \owref{G} &= -G, & \owref{H} &= H, & \owref{e^{\pm}} &= e^{\mp}, & \owref{f^{\pm}} &= f^{\mp}, \\
		\sltwooneconj{E} &= F, & \sltwooneconj{F} &= E, & \sltwooneconj{G} &= -G, & \sltwooneconj{H} &= -H, & \sltwooneconj{e^{\pm}} &= \pm f^{\mp}, & \sltwooneconj{f^{\pm}} &= \pm e^{\mp}.
	\end{aligned}
\end{equation}
$\wrefsymb$ is thus the Weyl reflection (or conjugation) associated to the $\sltwo$-subalgebra spanned by $E$, $F$ and $H$.
Similarly, $\owrefsymb$ is conjugation for the $\glone$-subalgebra spanned by $G$.
It is the reflection about the line perpendicular to the element $\srt{\perp} = \srt{+}-\srt{-} \in \rlat$ (which is not a root).
The conjugation automorphism of $\sltwoone$ is $\sltwooneconjsymb$.

Up to the action of this automorphism group, there are two distinct choices for the set of positive roots, hence also for the simple roots, highest root, Cartan matrix and Dynkin diagram.
We give this data for two inequivalent choices for completeness.
\begin{center}
	\begin{tabular}{ccccc}
		positive roots & simple roots & highest root & Cartan matrix & Dynkin diagram \\
		\hline \noalign{\smallskip}
		$\set{\srt{+},\srt{-},\srt{}}$ & $\set{\srt{+},\srt{-}}$ & $\srt{}$ & $\begin{pmatrix} 0&-1\\-1&0 \end{pmatrix}$ & 
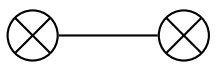
\begin{tikzpicture}[scale=0.5] \node[draw,circle,cross] (1) at (-1,0) {}; \node[draw,circle,cross] (2) at (1,0) {}; \draw (1) -- (2); \end{tikzpicture} \\ \noalign{\smallskip}
		$\set{\srt{+},-\srt{-},\srt{}}$ & $\set{-\srt{-},\srt{}}$ & $\srt{+}$ & $\begin{pmatrix} 0&-1\\-1&2 \end{pmatrix}$ & \begin{tikzpicture}[scale=0.5] \node[draw,circle,cross] (1) at (-1,0) {}; \node[draw,circle,fill] (2) at (1,0) {}; \draw (1) -- (2); \end{tikzpicture}
	\end{tabular}
\end{center}
In other words, there are two equivalence classes of Borel subalgebras of $\sltwoone$.
As always, the definition, and thus the parameterisation, of a highest $\sltwoone$-weight depends on which Borel we choose.

\subsection{Finite-dimensional $\sltwoone$-modules} \label{sec:sl21fdmods}

Being a simple type-I basic Lie superalgebra \cite{KacLie77}, $\sltwoone$ admits a subalgebra decomposition $\sltwoone = \alg{g}_{-1} \oplus \alg{g}_0 \oplus \alg{g}_1$, where
\begin{equation}
		\alg{g}_1 = \spn \set{e^+,f^+}, \quad
		\alg{g}_0 = \spn \set{E,F,G,H} \cong \gltwo, \quad
		\alg{g}_{-1} = \spn \set{e^-,f^-}
\end{equation}
satisfy $\comm{\alg{g}_i}{\alg{g}_j} \subseteq \alg{g}_{i+j}$ (with $\alg{g}_{\pm2} = 0$).
As $\alg{g}_1$ is a $\alg{g}_0$-module, an arbitrary $\alg{g}_0$-module may be extended to a $(\alg{g}_0 \oplus \alg{g}_1)$-module by letting $\alg{g}_1$ act as zero.
Inducing, we obtain an $\sltwoone$-module called the Kac induction of our original $\alg{g}_0$-module.
When the $\alg{g}_0$-module is irreducible and \fdim, this induction is called a \emph{Kac module}.
Every \fdim\ irreducible $\sltwoone$-module is isomorphic to a quotient of a Kac module \cite{KacRep78}.

It is easy to be more specific.
A \fdim\ irreducible $\alg{g}_0$-module $\gltwoirr$ is the tensor product of a \fdim\ irreducible $\sltwo$-module and an irreducible $\glone$-module.
It is therefore determined by the largest eigenvalue $h \in \NN$ of $H$ and the unique eigenvalue $g \in \CC$ of $G$.
The corresponding Kac module $\fkac{}$ is then isomorphic, as a vector space, to $\gltwoirr \otimes \extalg{\alg{g}_{-1}}$, where $\extalg{V}$ denotes the exterior algebra of $V$.
Since $\extalg{\alg{g}_{-1}} = \spn \set{\wun,e^-,f^-,e^- \wedge f^-}$, we have the following decomposition of $\fkac{}$ as a $\gltwo$-module:
\begin{equation} \label{eq:kacgl2}
	\fkac{} \cong \gltwoirr \oplus \gltwoirr[h+1,g-1] \oplus \gltwoirr[h-1,g-1] \oplus \gltwoirr[h,g-2].
\end{equation}
When $h=0$, this decomposition involves $\gltwoirr[-1,g-1]$ which we must take to be $0$.

Note that any nonzero vector $v \in \fkac{}$ of weight $(h,g)$ is annihilated by $E$ (because $v$ is the \hwv\ of the $\gltwo$-submodule $\gltwoirr$) and by $e^+$ and $f^+$ (because they belong to $\alg{g}_1$).
It follows that $v$ is a \hwv\ for $\sltwoone$ with respect to the Borel subalgebra corresponding to the second row of the table in \zcref{sec:sl21alg}.
We will therefore assume this choice of Borel in what follows, unless the contrary is explicitly noted.

The maximal submodule of $\fkac{}$ is the direct sum of up to three irreducible $\gltwo$-modules, by \eqref{eq:kacgl2}.
Let $v \in \fkac{}$ be a \hwv\ (for $\sltwoone$) of weight $(h,g)$.
Straightforward computations determine when the $\gltwo$-\hwvs\ of $\gltwoirr[h+1,g-1]$, $\gltwoirr[h-1,g-1]$ and $\gltwoirr[h,g-2]$ are in the maximal submodule:
\begin{itemize}
	\item For $\gltwoirr[h+1,g-1]$, the \hwv\ $e^-v$ is in the maximal submodule if and only if $0=f^+e^-v=-\frac{1}{2}(h+g)v$, hence $g=-h$.
	\item For $\gltwoirr[h-1,g-1]$, which requires $h\ne0$, the \hwv\ is $\brac[\big]{Fe^- - (h+1)f^-}v$.
	It is in the maximal submodule if and only if $0=e^+\brac[\big]{Fe^- - (h+1)f^-}v = \frac{1}{2}h(h+2-g)v$, hence $g=h+2$.
	\item For $\gltwoirr[h,g-2]$, the condition on the \hwv\ $f^-e^-v$ is $0=f^+e^+f^-e^-v=\frac{1}{4}(h+g)(h+2-g)v$, hence $g=-h$ or $h+2$.
\end{itemize}
We therefore arrive at the (well known) result that $\fkac{}$ is irreducible unless $g=-h$ or $h+2$.
An irreducible Kac module is said \cite{KacRep78} to be \emph{typical}; otherwise it, and its subquotients, are \emph{atypical}.

We shall refine the notion of a weight $\sltwoone$-module by consistently assigning a parity, even or odd, to weight vectors.
In doing so, we require that morphisms between such $\sltwoone$-modules must respect the chosen parities.
For the Kac module $\fkac{}$, this assignment may be accomplished by choosing the parity of the \hwv.
We shall indicate this choice by affixing a superscript ``$+$'' or ``$-$'', according to whether the parity is chosen to be even or odd, respectively.
This choice, and so this notation, is clearly inherited by the Kac module's subquotients.

This notation for parity has the disadvantage that it might lead to confusion with other $\pm$ signs appearing in formulae.
Because of this, we shall frequently denote an arbitrary parity by $\parity$ instead of $\pm$.
Similarly, the ``opposite'' arbitrary parity will be denoted by $\nparity$ instead of $\mp$.

Let then $\fatyp{h,-h}{\parity}$ denote the irreducible quotient of the atypical Kac module $\fkac[h,-h]{\parity}$ and $\fatyp{h,h+2}{\parity}$ the irreducible quotient of $\fkac[h,h+2]{\parity}$.
The above maximal submodule analysis now implies the following structural result.
\begin{proposition} \label{prop:fdimses}
	For $h \in \NN$, the structures of the atypical Kac modules of $\sltwoone$ are characterised by the following nonsplit short exact sequences:
	\begin{equation}
		\ses{\fatyp{h+1,-h-1}{\nparity}}{\fkac[h,-h]{\parity}}{\fatyp{h,-h}{\parity}}, \qquad
		\ses{\fatyp{h-1,h+1}{\nparity}}{\fkac[h,h+2]{\parity}}{\fatyp{h,h+2}{\parity}}.
	\end{equation}
	For the second sequence, we extend our notation when $h=0$ by identifying $\fatyp{-1,1}{\nparity}$ with the trivial module $\fatyp{0,0}{\parity}$.
\end{proposition}
\noindent We illustrate the structures of these Kac modules in \zcref{fig:kac}.
As every \fdim\ irreducible is a quotient of a Kac module, we have the following classification \cite{KacRep78}:
\begin{proposition} \label{prop:fdimirrclass}
	Every \fdim\ irreducible $\sltwoone$-module is isomorphic to one of the following:
	\begin{itemize}
		\item A typical Kac module $\fkac{\parity}$, for some $h \in \NN$ and $g \ne -h,h+2$.
		Its dimension is $4(h+1)$.
		\item An atypical module $\fatyp{h,-h}{\parity}$, for some $h \in \NN$.
		Its dimension is $2h+1$.
		\item An atypical module $\fatyp{h,h+2}{\parity}$, for some $h \in \NN$.
		Its dimension is $2h+3$.
	\end{itemize}
\end{proposition}
\noindent For example, the adjoint module of $\sltwoone$ is isomorphic to $\fkac[1,1]{-}$.

\begin{figure}
	\begin{tikzpicture}[xscale=0.6,yscale=0.8]
		\tikzmath{\offset=0.1;}
		\node[wt] (tl) at (-2,2) {};
		\node[wt,label=above right:{$\scriptstyle (h,g)$}] (tr) at (2,2) {};
		\node[wt] (ml) at (-3,1) {};
		\node[wt] (mr) at (3,1) {};
		\node[wt] (ml') at (-1,1) {};
		\node[wt] (mr') at (1,1) {};
		\node[wt] (bl) at (-2,0) {};
		\node[wt] (br) at (2,0) {};
		\draw (tl) -- (tr) -- (mr) -- (br) -- (bl) -- (ml) -- (tl);
		\draw (ml) -- (mr);
		\draw[very thick] (ml') -- (mr');
		\draw (tl) -- (ml') -- (bl);
		\draw (tr) -- (mr') -- (br);
		\node[align=center] at (0,-1) {$\fkac{\parity}$ \\ ($\scriptstyle g \ne -h,h+2$)};
		\begin{scope}[shift={(8,0)}]
			\node[wt] (tl) at (-2,2+\offset) {};
			\node[wt,label=above right:{$\scriptstyle (h,-h)$}] (tr) at (2,2+\offset) {};
			\node[wt] (ml) at (-3,1-\offset) {};
			\node[wt,label=right:{$\scriptstyle (h+1,-h-1)$}] (mr) at (3,1-\offset) {};
			\node[wt] (ml') at (-1,1+\offset) {};
			\node[wt] (mr') at (1,1+\offset) {};
			\node[wt] (bl) at (-2,0-\offset) {};
			\node[wt] (br) at (2,0-\offset) {};
			\draw[thick] (tl) -- (tr) -- (mr') -- (ml') -- (tl);
			\draw[thick] (ml) -- (mr) -- (br) -- (bl) -- (ml);
			\draw[red,->] (tl) -- (ml);
			\draw[red,->] (ml') -- (bl);
			\draw[red,->] (mr') -- (br);
			\draw[red,->] (tr) -- (mr);
			\node[blue] at (0,0.2) {$\fatyp{h+1,-h-1}{\nparity}$};
			\node[blue] at (0,1.7) {$\fatyp{h,-h}{\parity}$};
			\node[align=center] at (0,-1) {$\fkac[h,-h]{\parity}$};
		\end{scope}
		\begin{scope}[shift={(18,0)}]
			\node[wt] (tl) at (-2,2+\offset) {};
			\node[wt,label=above right:{$\scriptstyle (h,h+2)$}] (tr) at (2,2+\offset) {};
			\node[wt] (ml) at (-3,1+\offset) {};
			\node[wt] (mr) at (3,1+\offset) {};
			\node[wt] (ml') at (-1,1-\offset) {};
			\node[wt,label=-3:{$\scriptstyle (h-1,h+1)$}] (mr') at (1+\offset,1-\offset) {};
			\node[wt] (bl) at (-2,0-\offset) {};
			\node[wt] (br) at (2,0-\offset) {};
			\draw[thick] (tl) -- (tr) -- (mr) -- (ml) -- (tl);
			\draw[thick] (ml') -- (mr') -- (br) -- (bl) -- (ml');
			\draw[red,->] (tl) -- (ml');
			\draw[red,->] (ml) -- (bl);
			\draw[red,->] (mr) -- (br);
			\draw[red,->] (tr) -- (mr');
			\node[blue] at (0,0.2) {$\fatyp{h-1,h+1}{\nparity}$};
			\node[blue] at (0,1.7) {$\fatyp{h,h+2}{\parity}$};
			\node[align=center] at (0,-1) {$\fkac[h,h+2]{\parity}$};
		\end{scope}
	\end{tikzpicture}
\caption{%
	Schematic depictions of the structures of the Kac modules $\fkac{\parity}$ of $\sltwoone$ with $h\in\NN$.
	Vertices indicate the highest and lowest weights of the $\gltwo$-submodules and black edges represent the $\sltwoone$-action within each irreducible composition factor.
	The red arrows indicate the action between composition factors, reflecting the indecomposable structure of the Kac module.
} \label{fig:kac}
\end{figure}

Finally, we study twists of irreducible \hw\ $\sltwoone$-modules by the automorphisms of \eqref{eq:autssl21}.
As usual, we will distinguish the vectors in the twisted module from those of the original one by assigning a formal action of the automorphism: given an automorphism $\Omega$ and an $\sltwoone$-module $\Mod{M}$, set $\Omega(\Mod{M}) = \set{\Omega(v) \st v \in \Mod{M}}$.
We equip $\Omega(\Mod{M})$ with the obvious vector space structure and the $\sltwoone$-action
\begin{equation} \label{eq:twistedaction}
	J \Omega(v) = \Omega \brac[\big]{\Omega^{-1}(J) v}, \quad J \in \sltwoone,\ v \in \Mod{M}.
\end{equation}
This action makes $\Omega(\Mod{M})$ into an $\sltwoone$-module, lifting the automorphism $\Omega$ to an invertible endofunctor on the category of $\sltwoone$-modules.
We shall also denote this functor by $\Omega$, trusting that this will not lead to confusion.
Observe that the functor $\Omega$ restricts to such full subcategories as the weight category and the \fdim\ category, because the automorphism $\Omega$ preserves the Cartan subalgebra $\csub$.

With this definition, and the classification of \zcref{prop:fdimirrclass}, it is easy to identify the action of these invertible endofunctors on the irreducible \fdim\ $\sltwoone$-modules.
\begin{proposition} \label{prop:fdimtwists}
	\leavevmode
	\begin{itemize}
		\item The functor $\wrefsymb$ satisfies $\wref{\Mod{M}} \cong \Mod{M}$, for every \fdim\ irreducible $\sltwoone$-module $\Mod{M}$.
		\item The functors $\owrefsymb$ and $\sltwooneconjsymb$ satisfy $\owref{\Mod{M}} \cong \sltwooneconj{\Mod{M}}$, for every \fdim\ irreducible $\sltwoone$-module $\Mod{M}$.
		\item For $h \in \NN$, the conjugates of the irreducible \fdim\ $\sltwoone$-modules are given by
		\begin{equation} \label{eq:fdimconj}
			\sltwooneconj{\fkac{\parity}} \cong \fkac[h,-g+2]{\parity} \quad (g \ne -h,h+2), \qquad
			\sltwooneconj{\fatyp{h,-h}{\parity}} \cong \fatyp{h-1,h+1}{\nparity}, \qquad
			\sltwooneconj{\fatyp{h,h+2}{\parity}} \cong \fatyp{h+1,-h-1}{\nparity}.
		\end{equation}
	\end{itemize}
\end{proposition}
\noindent It follows that only the trivial atypicals $\fatyp{0,0}{\parity} = \fatyp{-1,1}{\nparity}$ and the typicals $\fkac[h,1]{\parity}$, $h \in \NN$, are self-conjugate.

\subsection{Infinite-dimensional weight $\sltwoone$-modules} \label{sec:sl21infdmods}

An irreducible module of $\alg{g}_0 \cong \gltwo$ is the tensor product of an irreducible $\sltwo$-module and an irreducible $\glone$-module.
As the \uea\ of $\gltwo$ has countable dimension, so do its \infdim\ irreducibles.
Dixmier's lemma \cite{DixRep63} thus implies that the irreducible weight $\alg{g}_0$-modules have one-dimensional weight spaces.
Because of this, we shall assume throughout that ``weight'' means ``weight, with \fdim\ weight spaces''.

The irreducible $\alg{g}_0$-modules are easily classified, see \cite{MazLec10}, with the result being that one has \hwms\ $\gltwoirr$ and their conjugates $\wref{\gltwoirr}$, for $h,g \in \CC$, and the dense modules $\gltwoden$, for almost all $[h] \in \CC/2\ZZ$ and all $g,\bar{q} \in \CC$.
Here, $[h] = h+2\ZZ$ is the set of eigenvalues of $H$, $g$ is the eigenvalue of $G$ and $\bar{q}$ is the eigenvalue of the quadratic Casimir
\begin{equation} \label{eq:casimirsl2}
	\Cassltwo = EF+FE + \tfrac{1}{2} H^2
\end{equation}
of the $\sltwo$-subalgebra.

To elaborate, the dense $\gltwo$-module $\gltwoden$ is irreducible unless it possesses a \hw\ or \lwv.
If the $H$-eigenvalue of this vector is $h'$, then we must have
\begin{equation}
	\bar{q} = \tfrac{1}{2}h'(h'+2) \quad \text{or} \quad \bar{q} = \tfrac{1}{2}h'(h'-2), \quad \text{for some}\ h' \in [h],
\end{equation}
respectively.
In fact, if one of these conditions is satisfied, then so is the other.
An equivalent characterisation is thus that $\gltwoden$ is irreducible if and only if
\begin{equation} \label{eq:gl2irredcrit}
	\sqrt{1+2\bar{q}},\ -\sqrt{1+2\bar{q}} \notin [h+1].
\end{equation}

A generalisation \cite[Thm.~4.1]{CheSim18} of Kac's \fdim\ induction result says that the Kac induction of an irreducible $\gltwo$-module has a unique irreducible quotient and that all irreducible $\sltwoone$-modules are obtained in this way (up to isomorphism).
To analyse the induction of an \infdim\ \hw\ $\gltwo$-module $\gltwoirr$, $h \notin \NN$, one proceeds as in \zcref{sec:sl21fdmods} --- the result is a ``Kac module'' that we shall denote by $\fikac{\parity}$ with the same conditions $g=-h,h+2$ for atypicality.
In the atypical case, the irreducible quotient will be denoted by $\fiatyp{h,g}{\parity}$.
The structures for $h \notin \NN$ are identical to those reported in \zcref{prop:fdimses,fig:kac} for $h \in \NN$, with the exception that $\fiatyp{-1,1}{\nparity}$ is not identified with $\fatyp{0,0}{\parity}$ (as $\fatyp{-1,1}{\nparity}$ is).
Instead, $\fiatyp{-1,1}{\nparity}$ is an \infdim\ irreducible and the corresponding Kac module has the structure depicted in \zcref{fig:kac'}.
\begin{figure}
	\begin{tikzpicture}[xscale=0.7,yscale=0.8]
		\tikzmath{\offset=0.1;}
		\node (tl) at (-2,2) {$\cdots$};
		\node[wt,label=above right:{$\scriptstyle (-1,1)$}] (tr) at (2,2) {};
		\node (ml) at (-3,1+\offset) {$\cdots$};
		\node (ml') at (-3,1-\offset) {$\cdots$};
		\node[wt] (mr) at (1,1+\offset) {};
		\node[wt,label=above right:{$\scriptstyle (0,0)$}] (r) at (3,1) {};
		\node[wt,label=below left:{$\scriptstyle (-2,0)$}] (mr') at (1,1-\offset) {};
		\node (bl) at (-2,0) {$\cdots$};
		\node[wt] (br) at (2,0) {};
		\draw[thick] (tl) -- (tr) -- (mr) -- (ml);
		\draw[thick] (ml') -- (mr') -- (br) -- (bl);
		\draw[red,->] (tr) -- (r);
		\draw[red,->] (mr) -- (r);
		\draw[red,->] (r) -- (br);
		\draw[red,->] (r) -- (mr');
		\node[blue] at (1,-0.35) {$\fiatyp{-2,0}{\nparity}$};
		\node[blue] at (3.7,0.7) {$\fatyp{0,0}{\nparity}$};
		\node[blue] at (1,2.3) {$\fiatyp{-1,1}{\parity}$};
		\node at (0,-1.5) {$\fikac[-1,1]{\parity}$};
	\end{tikzpicture}
\caption{%
	A schematic depiction of the structure of the \infdim\ Kac module $\fikac[-1,1]{\parity}$ of $\sltwoone$, following the conventions of \zcref{fig:kac}.
	The structures of the other Kac modules $\fikac{\parity}$, with $h \notin \NN$, are as in \zcref{fig:kac} but with the black lines extending infinitely far to the left.
} \label{fig:kac'}
\end{figure}

We record this conclusion using annotated Loewy diagrams, referring to \cite[App.~A.4]{CreLog13} and \cite[\S2.3]{CreKaz21} for further background on these annotations, as well as our conventions.
\begin{proposition} \label{prop:infdimloewy}
	For $h \notin \NN$, the structures of the atypical \hw\ Kac modules $\fikac{\parity}$ of $\sltwoone$ are characterised by the following Loewy diagrams:
	\begin{equation}
		\begin{tikzpicture}[->,scale=0.6,baseline=(current  bounding  box.center)]
			\node at (-2,0) {$\fikac[h,-h]{\parity}$:};
			\node (q) at (0,1) {$\fiatyp{h,-h}{\parity}$};
			\node (s) at (0,-1) {$\fiatyp{h+1,-h-1}{\nparity}$};
			\draw (q) -- (s);
			\node at (0,-1.75) {($\scriptstyle h\ne-1$)};
			\begin{scope}[shift={(6,0)}]
				\node at (-2,0) {$\fikac[h,h+2]{\parity}$:};
				\node (q) at (0,1) {$\fiatyp{h,h+2}{\parity}$};
				\node (s) at (0,-1) {$\fiatyp{h-1,h+1}{\nparity}$};
				\draw (q) -- (s);
				\node at (0,-1.75) {($\scriptstyle h\ne-1$)};
			\end{scope}
			\begin{scope}[shift={(12,0)}]
				\node at (-2,0) {$\fikac[-1,1]{\parity}$:};
				\node (q) at (0,2) {$\fiatyp{-1,1}{\parity}$};
				\node (m) at (0,0) {$\fatyp{0,0}{\nparity}$};
				\node (s) at (0,-2) {$\fiatyp{-2,0}{\nparity}$};
				\draw (q) -- (m);
				\draw (m) -- (s);
			\end{scope}
		\end{tikzpicture}
	\end{equation}
\end{proposition}
\noindent The first diagram just says that, for $h\ne-1$, $\fikac[h,-h]{\parity}$ is indecomposable, has a submodule isomorphic to $\fiatyp{h+1,-h-1}{\nparity}$, and its quotient by this submodule is isomorphic to $\fiatyp{h,-h}{\parity}$.
This is thus the same information as contained in the first short exact sequence of \zcref{prop:fdimses}.
The interpretation of the second diagram is similar.
The third, however, gives more information than a single short exact sequence.
It says that there is a filtration $0 \subset \Mod{M} \subset \Mod{L} \subset \fikac[-1,1]{\parity}$ with $\Mod{M} = \Mod{M}/0 \cong \fiatyp{-2,0}{\nparity}$, $\Mod{L}/\Mod{M} \cong \fatyp{0,0}{\nparity}$ and $\fikac[-1,1]{\parity}/\Mod{L} \cong \fiatyp{-1,1}{\parity}$.
Moreover, $\Mod{M}$ and $\Mod{L}/\Mod{M}$ are the maximal completely reducible submodules of $\fikac[-1,1]{\parity}$ and $\fikac[-1,1]{\parity}/\Mod{M}$, respectively.

We have identified the structure of any Kac module induced from an irreducible \hw\ $\alg{g}_0$-module $\gltwoirr$.
The next case to consider is the induction of the conjugate modules $\wref{\gltwoirr}$ (with $h \notin \NN$).
However, the subalgebras $\alg{g}_i$, $i=-1,0,1$, are $\wrefsymb$-invariant, so the result is just isomorphic to $\wref{\fikac{\parity}}$.
As $\wrefsymb$ is an invertible functor, the Loewy diagram of this $\sltwoone$-module is obtained from that of $\fikac{\parity}$ by applying $\wrefsymb$ to each irreducible.

We therefore turn to the Kac induction of the irreducible dense $\gltwo$-module $\gltwoden$.
Let us say that an $\sltwoone$-module is \emph{dense} if it decomposes into a direct sum of dense $\gltwo$-modules.
Then, the induction of $\gltwoden$ is a dense $\sltwoone$-module.
We shall denote it by $\fdkac{+}$ or $\fdkac{-}$ according to whether the vectors of $\gltwoden$ are assigned an even or odd parity, respectively.
Here, $q$ denotes the eigenvalue of the $\sltwoone$-Casimir $\Cassltwoone$.
The relation between this Casimir and that of $\sltwo$, see \eqref{eq:casimirsl21} and \eqref{eq:casimirsl2}, leads to
\begin{equation} \label{eq:q'(q)}
	\Cassltwoone = \Cassltwo - \tfrac{1}{2} G^2 + G - 2f^-e^+ + 2e^-f^+ \implies
	q = \bar{q} - \tfrac{1}{2}g(g-2).
\end{equation}

\begin{proposition} \label{prop:infdimgl2decomp}
	Choose $[h] \in \CC/2\ZZ$ and $g,\bar{q} \in \CC$ so that $\pm\sqrt{1+2\bar{q}} \notin [h+1]$.
	Then, the $\gltwo$-module $\gltwoden$ is irreducible and we have the following decomposition of its dense Kac induction $\fdkac{\parity}$ as a $\gltwo$-module:
	\begin{itemize}
		\item If $\bar{q} \ne -\frac{1}{2}$, hence $q \ne -\frac{1}{2}(g-1)^2$, then
		\begin{equation}\label{eq:infdimgl2decomp}
			\fdkac{\parity} \cong \gltwoden \oplus \gltwoden[{[h+1]},g-1;\bar{q}_+] \oplus \gltwoden[{[h+1]},g-1;\bar{q}_-] \oplus \gltwoden[{[h]},g-2;\bar{q}],
		\end{equation}
		where $\bar{q}_{\pm} = \frac{1}{2}(1+2\bar{q}) \pm \sqrt{1+2\bar{q}}$.
		\item If $\bar{q}=-\frac{1}{2}$, hence $q = -\frac{1}{2}(g-1)^2$, then
		\begin{equation}
			\fdkac{\parity} \cong \gltwoden[{[h],g;-1/2}] \oplus \gltwodenext[{[h+1]},g-1;0] \oplus \gltwoden[{h},g-2;-1/2],
		\end{equation}
		where $\gltwodenext[{[h+1]},g-1;0]$ is a self-extension of $\gltwoden[{[h+1]},g-1;0]$ on which $\Cassltwo$ acts with a rank-$2$ Jordan block.
	\end{itemize}
\end{proposition}
\noindent We remark that $\Cassltwoone$ always acts semisimply on $\fdkac{\parity}$, even when $q=-\frac{1}{2}(g-1)^2$.
\begin{proof}
	As in the previous \lcnamezcref{sec:sl21fdmods}, the $H$- and $G$-eigenvalues of $\extalg{\alg{g}_{-1}}$ show that there is a direct sum decomposition of the form $\fdkac{\parity} \cong \gltwoden \oplus (e^-\gltwoden + f^-\gltwoden) \oplus f^-e^-\gltwoden$.

	Consider first the dense $\gltwo$-module $f^-e^-\gltwoden$.
	Its $H$-eigenvalues coincide with $[h]$, while its $G$-eigenvalue is $g-2$.
	Since $\comm{\Cassltwo}{f^-e^-} = 2\comm{FE}{f^-e^-} = 0$, $\Cassltwo$ acts as multiplication by $\bar{q}$.
	As the reducibility criterion for $\gltwo$-modules is $g$-independent, $f^-e^-\gltwoden$ is irreducible and hence is isomorphic to $\gltwoden[{[h],g-2;\bar{q}}]$.

	The $H$-eigenvalues of $(e^-\gltwoden + f^-\gltwoden)$ lie in $[h+1]$ and the $G$-eigenvalue is $g-1$.
	Let $v \in \gltwoden$ have weight $(h,g)$.
	Then, $\Cassltwo$ acts on the weight-$(h+1,g-1)$ space of $\fdkac{\parity}$ as follows:
	\begin{equation} \label{eq:cassl2action}
		\Cassltwo e^-v = (\bar{q}+h+\tfrac{3}{2}) e^-v + 2f^-Ev, \quad
		\Cassltwo f^-Ev = (\bar{q}-h-\tfrac{1}{2}h^2) e^-v + (\bar{q}-h-\tfrac{1}{2}) f^-Ev.
	\end{equation}
	The corresponding matrix has eigenvalues $\bar{q}_{\pm} = \frac{1}{2}(1+2\bar{q}) \pm \sqrt{1+2\bar{q}}$.

	If $\bar{q} \ne -\frac{1}{2}$, these eigenvalues are distinct and so $(e^-\gltwoden + f^-\gltwoden)$ decomposes as a direct sum of two dense submodules.
	The irreducibility criterion \eqref{eq:gl2irredcrit} for the submodule on which $\Cassltwo$ has eigenvalue $\bar{q}_{\pm}$ is
	\begin{equation}
		[h] \notni \pm \sqrt{1+2\bar{q}_{\pm}} = \pm\sqrt{1\pm2\sqrt{1+2\bar{q}}+1+2\bar{q}} = \pm\brac*{1\pm\sqrt{1+2\bar{q}}} \iff \pm\sqrt{1+2\bar{q}} \notin [h+1].
	\end{equation}
	These submodules are thus irreducible because $\gltwoden$ is, identifying them as $\gltwoden[{[h+1]},g-1;\bar{q}_+]$ and $\gltwoden[{[h+1]},g-1;\bar{q}_-]$.

	Finally, suppose that $\bar{q}=-\frac{1}{2}$.
	Then, the matrix that represents $\Cassltwo$ on the weight-$(h+1,g-1)$ subspace of $(e^-\gltwoden + f^-\gltwoden)$ is nilpotent but nonzero, hence it has a rank-$2$ Jordan block.
	The eigenspace therefore gives us a single submodule and, as above, it is isomorphic to $\gltwoden[{[h+1]},g-1;0]$.
	Quotienting $(e^-\gltwoden + f^-\gltwoden)$ by this submodule then yields another module isomorphic to $\gltwoden[{[h+1]},g-1;0]$.
\end{proof}

The irreducibility criterion for $\sltwoone$-modules that are induced from dense $\gltwo$-modules now follows.
\begin{theorem} \label{thm:denseirrclass}
	Choose $[h] \in \CC/2\ZZ$ and $g,q \in \CC$ so that $\pm\sqrt{(g-1)^2+2q} \notin [h+1]$.
	Then, the $\gltwo$-module $\gltwoden$ with $\bar{q}=q+\frac{1}{2}g(g-2)$ is irreducible and:
	\begin{itemize}
		\item For $q\ne0$, its Kac induction $\fdkac{\parity}$ is irreducible.
		\item For $q=0$, the irreducible quotient of $\fdkac[{[h],g;0}]{\parity}$ is isomorphic to
		\begin{equation}
			\gltwoden[{[h],g;g(g-2)/2}] \oplus \gltwoden[{[h+1],g-1;(g-1)(g+1)/2}]
		\end{equation}
		as a $\gltwo$-module.
	\end{itemize}
\end{theorem}
\begin{proof}
	First note that $1+2\bar{q} = (g-1)^2 + 2q$.
	The given reducibility criterion for $\gltwoden$ is thus just \eqref{eq:gl2irredcrit} expressed in terms of $q$.
	If $v \in \gltwoden$ has weight $(h,g)$, then the eigenvalues of $\Cassltwo$ on the weight-$(h+1,g-1)$ space of $\fdkac{\parity}$ are $\bar{q}_{\pm}$ with (generalised) eigenvectors
	\begin{equation}
		v_{\pm} = a_{\pm}e^-v + 2f^-Ev, \quad \text{where}\ a_{\pm} = h+1 \pm \sqrt{1+2\bar{q}},
	\end{equation}
	by \eqref{eq:cassl2action}.
	If either of these vectors is annihilated by $e^+$, then it belongs to the maximal submodule of $\fdkac{\parity}$.

	Assume first that $\bar{q} \ne -\frac{1}{2}$, so that $q \ne -\frac{1}{2} (g-1)^2$.
	Then, the $v_{\pm}$ are linearly independent eigenvectors and computation gives
	\begin{equation}
		e^+v_{\pm} = (a_{\pm}-h-2+g) Ev = 0 \iff
		g-1 = \mp \sqrt{1+2\bar{q}} \implies
		\bar{q} = \tfrac{1}{2} g(g-2) \iff
		q = 0.
	\end{equation}
	We conclude that if $q \ne 0$, then neither of these eigenvectors lie in the maximal submodule of $\fdkac{\parity}$.
	If $q=0$ however, then $g-1 = \mp \sqrt{1+2\bar{q}}$ holds for just one choice of sign $\mp$ and so exactly one of the eigenvectors lies in the maximal submodule: $v_+$ if the sign is $-$ and $v_-$ if the sign is $+$.
	Note that $v_+$ generates a $\gltwo$-submodule with $\Cassltwo$-eigenvalue
	\begin{equation}
		\bar{q}_+ = \tfrac{1}{2} (1+2\bar{q}) + \sqrt{1+2\bar{q}} = \tfrac{1}{2} (g-1)^2 - (g-1) = \tfrac{1}{2} (g-1)(g-3),
	\end{equation}
	because the sign is $-$.
	A similar calculation shows that $v_-$ also gives $\Cassltwo$-eigenvalue $\frac{1}{2} (g-1)(g-3)$.
	On the other hand, the image of $v_+$ ($v_-$) is nonzero in the irreducible quotient if the sign is $+$ ($-$), leading in both cases to $\bar{q}_+ = \tfrac{1}{2} (g-1)(g+1)$.

	We next turn to the case in which $\bar{q} = -\frac{1}{2}$, hence $q = -\frac{1}{2} (g-1)^2$.
	Then, $v_+ = v_- = (h+1)e^-v+2f^-Ev$ and the other (nonproportional) linear combinations of $e^-v$ and $f^-Ev$ are generalised eigenvectors of $\Cassltwo$.
	The kernel of $e^+$ on this space is easily checked to be spanned by $w = (h+2-g)e^-v + 2f^-Ev$.
	If $q=0$, then $g=1$ and $w = v_+ = v_-$ belongs to the maximal submodule while none of the (nonproportional) generalised eigenvectors do.
	In this case, we have $\bar{q}_+ = \bar{q}_- = 0$.
	However, $q\ne0$ gives $w \ne v_+ = v_-$, so $w$ is a generalised eigenvector, hence the submodule it generates contains $v_+ = v_-$, which is not annihilated by $e^+$.
	In this case, neither $w$ nor $v_+ = v_-$ belongs to the maximal submodule.

	To finish the proof, we test when $f^-e^-v$ belongs to the maximal submodule by computing
	\begin{equation}
		e^+f^+f^-e^-v = -\tfrac{1}{2} \brac[\big]{\bar{q}-\tfrac{1}{2}g(g-2)}v = -\tfrac{1}{2} qv.
	\end{equation}
	It follows that it belongs if and only if $q=0$.
\end{proof}

Again, we shall refer to the irreducible Kac inductions as typical and the reducible ones, along with their subquotients, as atypical.
The (generically) irreducible quotient of the atypical dense Kac module $\fdkac[{[h],g;0}]{\parity}$ will be denoted by $\fdatyp{\parity}$.
\begin{corollary} \label{cor:denseses}
	The structures of the atypical dense Kac modules of $\sltwoone$ are characterised by the following nonsplit short exact sequences:
	\begin{equation}
		\ses{\fdatyp[{[h+1],g-1;0}]{\nparity}}{\fdkac[{[h],g;0}]{\parity}}{\fdatyp{\parity}}, \quad \pm g \notin [h].
	\end{equation}
\end{corollary}

We remark that one can also apply Kac induction to reducible $\gltwo$-modules.
In particular, if $\bar{q}=\frac{1}{2}h(h+2)$, hence $q=\frac{1}{2}(h+g)(h+2-g)$, then there is a reducible dense $\gltwo$-module $\gltwoden$ with nonsplit exact sequence \cite{MazLec10}:
\begin{equation}
	\ses{\wref{\gltwoirr[-h-2,g]}}{\gltwoden}{\gltwoirr}.
\end{equation}
Taking Kac inductions now similarly characterises the reducible atypical dense Kac module:
\begin{equation}\label{ses:reducible_atypical_dense}
	\ses{\wref{\fikac[-h-2,g]{\parity}}}{\fdkac{\parity}}{\fikac{\parity}}.
\end{equation}
Studying the irreducibility of these modules thus boils down to checking the typicality of the Kac modules $\fikac[h,g]{\parity}$ and their conjugates (see \zcref{prop:infdimloewy}).

There are therefore two distinct mechanisms by which a dense Kac module becomes reducible.
First, it may be induced from a reducible dense $\gltwo$-module, in which case its composition factors are \hw\ and \chw\ $\sltwoone$-modules.
Second, it may be reducible despite being induced from an irreducible dense $\gltwo$-module, in which case its composition factors are dense $\sltwoone$-modules.
The former corresponds to the atypicality discussed in \zcref{sec:sl21fdmods}, while the latter is the atypicality being discussed here.

It will be useful to briefly explain what happens when both atypicality mechanisms apply.
We therefore describe the structures of the $\fdatyp{\parity}$, when $[h] \ne [0], [1]$ and $\pm g \in [h]$.
The analogues of \eqref{ses:reducible_atypical_dense} are then
\begin{equation} \label{ses:reducible_doubly_atypical_dense}
  \begin{gathered}
    \ses{\wref{\fiatyp{-h-2,-h}{\parity}}}{\fdatyp[{[h],-h;0}]{\parity}}{\fiatyp{h,-h}{\parity}}, \\
    \ses{\wref{\fiatyp{-h-2,h+2}{\parity}}}{\fdatyp[{[h],h+2;0}]{\parity}}{\fiatyp{h,h+2}{\parity}}.
  \end{gathered}
\end{equation}
There are actually other possible structures in each case --- for later convenience, we have chosen the unique ones for which $E$ acts injectively.
We moreover note that if $[h] = [0]$ or $[1]$, then the structures are more complicated (and involve \fdim\ $\sltwoone$-modules, see for example \zcref{prop:infdimloewy}).

We shall not explore the combinatorics of these atypicalities any further here.
Instead, we summarise the irreducible classification proven in this \lcnamezcref{sec:sl21infdmods}.
\begin{theorem} \label{cor:infdimirrclass}
	Every \infdim\ irreducible weight $\sltwoone$-module is isomorphic to one of the following:
	\begin{itemize}
		\item A typical \hw\ Kac module $\fikac{\parity}$, with $h \notin \NN$ and $g \ne -h,h+2$.
		\item An atypical irreducible \hwm\ $\fiatyp{h,-h}{\parity}$ or $\fiatyp{h,h+2}{\parity}$, with $h \notin \NN$.
		\item A $\wrefsymb$-twist of one of the above.
		\item A typical dense Kac module $\fdkac{\parity}$, with $[h] \in \CC/2\ZZ$, $g \in \CC$ and $q \in \CC\setminus\set{0}$ satisfying $\pm\sqrt{(g-1)^2+2q} \notin [h+1]$.
		\item An atypical dense irreducible module $\fdatyp{\parity}$, with $[h] \in \CC/2\ZZ$ and $g \in \CC$ satisfying $\pm g \notin [h]$.
	\end{itemize}
\end{theorem}

We conclude by summarising the action of the invertible functors $\wrefsymb$, $\owrefsymb$ and $\sltwooneconjsymb$ on these irreducibles.
For this, note that each of the corresponding automorphisms preserves $\Cassltwoone$.
\begin{proposition} \label{prop:infdimtwists}
	We have the following isomorphisms describing the action of $\wrefsymb$, $\owrefsymb$ and $\sltwooneconjsymb$ on the \infdim\ irreducible weight $\sltwoone$-modules of \zcref{cor:infdimirrclass}.
	\begin{center}
		\begin{tabular}{C|CCCCC}
			& \begin{matrix} \fikac{\parity} \\ \scriptstyle(h \,\notin\, \NN,\ g \,\ne\, -h,h+2) \end{matrix}
			& \begin{matrix} \fiatyp{h,-h}{\parity} \\ \scriptstyle(h \,\notin\, \NN) \end{matrix}
			& \begin{matrix} \fiatyp{h,h+2}{\parity} \\ \scriptstyle(h \,\notin\, \ZZ_{\ge-1}) \end{matrix}
			& \begin{matrix} \fdkac{\parity} \\ \scriptstyle(q \,\ne\, 0,\ \pm\sqrt{(g-1)^2+2q} \,\notin\, [h+1]) \end{matrix}
			& \begin{matrix} \fdatyp{\parity} \\ \scriptstyle(\pm g \,\notin\, [h]) \end{matrix} \\
			\hline
			\wrefsymb & \wref{\fikac{\parity}} & \wref{\fiatyp{h,-h}{\parity}} & \wref{\fiatyp{h,h+2}{\parity}} & \fdkac[{[-h],g;q}]{\parity} & \fdatyp[{[-h],g;0}]{\parity} \\
			\owrefsymb & \fikac[h,-g+2]{\parity} & \fiatyp{h-1,h+1}{\nparity} & \fiatyp{h+1,-h-1}{\nparity} & \fdkac[{[h],-g+2;q}]{\parity} & \fdatyp[{[h+1],-g+1;0}]{\nparity} \\
			\sltwooneconjsymb & \wref{\fikac[h,-g+2]{\parity}} & \wref{\fiatyp{h-1,h+1}{\nparity}} & \wref{\fiatyp{h+1,-h-1}{\nparity}} & \fdkac[{[-h],-g+2;q}]{\parity} & \fdatyp[{[-h-1],-g+1;0}]{\nparity}
		\end{tabular}
	\end{center}
	This table is supplemented by $\owref{\fiatyp{-1,1}{\parity}} \cong \fiatyp{-2,0}{\nparity}$ (from which the actions of $\wrefsymb$ and $\sltwooneconjsymb$ are easily deduced).
\end{proposition}

\section{Ingredients for inverse \qhr} \label{sec:ingredients}

Our next aim is to describe in detail the formalism of inverse \qhr\ for the affine \svoas\ associated to $\sltwoone$.
For this, we first need to introduce these affine superalgebras along with several auxiliary \svoas\ that will be needed below.

\subsection{$\sltwoone$ minimal models} \label{sec:sl21mm}

The untwisted affine Kac-Moody superalgebra $\asltwoone$ is constructed in the usual fashion as a central extension of the loop algebra:
\begin{equation}
	\ses{\CC K}{\asltwoone}{\sltwoone \otimes \CC[t,t^{-1}]}.
\end{equation}
For each $J \in \sltwoone$ and $n \in \ZZ$, we choose $J_n \in \asltwoone$ in the preimage of $J \otimes t^n \in \sltwoone \otimes \CC[t,t^{-1}]$.
We also identify $K$ with its image in $\asltwoone$.
The Lie superbracket of $\asltwoone$ is then given by
\begin{equation}
	\comm{J_m}{J'_n} = \comm{J}{J'}_{m+n} + m \killing{J}{J'} \indic{m+n}{0} K, \quad \comm{J_m}{K} = 0, \qquad J,J' \in \sltwoone,\ m,n \in \ZZ.
\end{equation}

The automorphisms \eqref{eq:autssl21} of $\sltwoone$ lift to automorphisms of $\asltwoone$ by letting them preserve $t$ and $K$.
$\asltwoone$ also admits spectral-flow automorphisms $\sltwoonesfsymb{\xi}$, $\xi \in \cwlat$, defined to fix $K$ and otherwise act on the basis elements by
\begin{equation} \label{eq:defslsf}
	\begin{aligned}
		\sltwoonesf{\xi}{E_n} &= E_{n-\srt{}(\xi)}, & \sltwoonesf{\xi}{G_n} &= G_n - \killing{G}{\xi} \indic{n}{0} K, &
		\sltwoonesf{\xi}{e^+_n} &= e^+_{n-\srt{+}(\xi)}, & \sltwoonesf{\xi}{e^-_n} &= e^-_{n-\srt{-}(\xi)}, \\
		\sltwoonesf{\xi}{F_n} &= F_{n+\srt{}(\xi)}, & \sltwoonesf{\xi}{H_n} &= H_n - \killing{H}{\xi} \indic{n}{0} K, &
		\sltwoonesf{\xi}{f^-_n} &= f^-_{n+\srt{+}(\xi)}, & \sltwoonesf{\xi}{f^+_n} &= f^+_{n+\srt{-}(\xi)}.
	\end{aligned}
\end{equation}
The automorphisms of $\asltwoone$ satisfy $\sltwoonesfsymb{\xi} \sltwoonesfsymb{\xi'} = \sltwoonesfsymb{\xi+\xi'}$, $\xi,\xi' \in \cwlat$, as well as
\begin{equation}
	\Omega \sltwoonesfsymb{\xi} = \sltwoonesfsymb{\Omega(\xi)} \Omega,
	\quad \Omega \in \set{\wrefsymb, \owrefsymb, \sltwooneconjsymb},\ \xi \in \cwlat.
\end{equation}
These automorphisms therefore generate a group isomorphic to the direct product of two infinite dihedral groups.

For every $\kk \in \CC$, one may construct a universal vacuum module of $\asltwoone$ as follows.
First, one takes the generalised triangular decomposition
\begin{equation} \label{eq:tridecomp}
	\asltwoone = {\asltwoone}^< \oplus {\asltwoone}^0 \oplus {\asltwoone}^>, \quad \text{where} \quad
	\left\{\:
		\begin{aligned}
			{\asltwoone}^< &= \spn \set{J_n \st J \in \sltwoone,\ n<0}, \\
			{\asltwoone}^0 &= \spn \set{J_0, K \st J \in \sltwoone}, \\
			{\asltwoone}^> &= \spn \set{J_n \st J \in \sltwoone,\ n>0}, \\
		\end{aligned}
	\right.
\end{equation}
and notes the inclusion $\sltwoone \ira \asltwoone$ of Lie algebras given by $J \mapsto J_0$.
The trivial even $\sltwoone$-module $\fatyp{0,0}{+}$ then extends to a representation of $\asltwoone$ by letting $K$ act as multiplication by $\kk$, ${\asltwoone}^>$ act as zero, and then inducing (so that ${\asltwoone}^<$ acts freely).
The result is called the universal vacuum module of level $\kk$.

This module carries the structure of a vertex superalgebra whose generating fields have the form
\begin{equation} \label{eq:NSdecomp}
	J(z) = \sum_{n \in \ZZ} J_n z^{-n-1}, \quad J \in \sltwoone.
\end{equation}
Its relations are generated by the following \opes:
\begin{equation} \label{eq:opes}
	J(z) J'(w) \sim \frac{\killing{J}{J'} \, \kk \vac}{(z-w)^2} + \frac{\comm{J}{J'}(w)}{z-w}, \quad J,J' \in \sltwoone.
\end{equation}
For $\kk \ne -1$, this vertex superalgebra is equipped with an \emt\ by the Sugawara construction:
\begin{equation} \label{eq:sugawara}
	\slT = \frac{1}{2(\kk+1)} \sqbrac*{\no{EF} + \no{FE} - \frac{1}{2} \no{GG} + \frac{1}{2} \no{HH} + \no{e^+ f^-} - \no{f^- e^+} + \no{e^- f^+} - \no{f^+ e^-}}.
\end{equation}
The result is the universal level-$\kk$ affine \svoa\ $\usltwoone$, $\kk \ne -1$.
Expanding $\slT(z)$ in the form $\sum_{n \in \ZZ} \slT_n z^{-n-2}$ gives Virasoro modes $\slT_n$ of central charge $0$ (because the superdimension of $\sltwoone$ vanishes).
Moreover, each of the generating fields $J(z)$, $J \in \sltwoone$, is then Virasoro primary with conformal weight $1$.

It turns out that $\usltwoone$ is simple unless $\kk+1$ is positive and rational \cite{GorSim06}.
We shall refer to these levels as being admissible and parameterise them as follows:
\begin{equation} \label{eq:kuv}
	\kk+1 = \frac{\uu}{\vv}, \quad \uu,\vv \in \ZZ_{\ge1},\ \gcd \set{\uu,\vv} = 1.
\end{equation}
The unique simple quotient of $\usltwoone$ is denoted by $\ssltwoone$.
When $\kk+1 \in \QQ_{>0}$, we shall generally use the alternative notation $\sltwoonemm$ in order to emphasise that we regard these simple \svoas\ as the chiral algebras of the minimal models of $\sltwoone$.
Note that $\ssltwoone[0] = \sltwoonemm[1,1] \cong \CC$ is trivial.

The automorphisms \eqref{eq:autssl21} of $\asltwoone$ lift to automorphisms of $\usltwoone$ and $\ssltwoone$ (in particular, they preserve the \emt).
We may therefore use them to twist the action on a $\usltwoone$- or $\ssltwoone$-module, as in \eqref{eq:twistedaction}, to obtain a (potentially) new module.
However, the spectral-flow automorphisms \eqref{eq:defslsf} act on the Virasoro modes as follows:
\begin{equation}
	\sltwoonesf{\xi}{\slT_n} = \slT_n - \xi_n + \tfrac{1}{2} \killing{\xi}{\xi} \indic{n}{0} K, \quad \xi \in \cwlat,\ n \in \ZZ.
\end{equation}
They are therefore not automorphisms of $\usltwoone$ and $\ssltwoone$ in the usual sense.
Nevertheless, twisting by spectral flow still preserves the property of being a $\usltwoone$- or $\ssltwoone$-module \cite{LiPhy97}.

As with all \svoas, the representation theories of $\usltwoone$ and $\ssltwoone$ split into sectors according to the monodromy properties of the odd fields.
Here, the term ``sector'' refers to a category of possibly twisted modules.
We shall assume that even fields are invariant under a $2\pi$-rotation of their coordinates around the origin and that odd fields are invariant under $4\pi$-rotations.
Each odd generator is thus either single- or double-valued in a given sector.
However, we cannot choose these monodromies independently because they must be respected by the defining \opes\ \eqref{eq:opes}.

As the four fields $e^+(z)$, $e^-(z)$, $f^+(z)$ and $f^-(z)$ form a basis for the space of odd fields of conformal weight $1$, a $2\pi$-rotation $z \mapsto \ee^{2\pi\ii} z$ sends each to a linear combination of these four.
The effect of this rotation is thus described by a $4 \times 4$ monodromy matrix $M$.
As odd fields are invariant under $4\pi$-rotations, $M$ squares to the identity.
However, $2\pi$-rotating both $z$ and $w$ in the \opes\ of $G(z)$ or $H(z)$ with each of the four fermionic fields forces $M$ to be diagonal, because the odd fields all have different weights.
Repeating for $E(z)$ shows that the diagonal entries corresponding to $e^{\pm}$ and $f^{\pm}$ are equal.
Finally, the expansion of $e^+(z) e^-(w)$ shows that the diagonal entry for $e^+$ is the inverse of that for $e^-$.
We conclude that $M$ is plus or minus the identity matrix.

There are therefore only two sectors: the \ns\ sector, in which every odd field is invariant under a $2\pi$-rotation, and the Ramond sector, in which every odd field picks up a factor of $-1$ under a $2\pi$-rotation.
It follows that when acting on a \ns\ module, odd fields decompose as in \eqref{eq:NSdecomp} and their modes are indexed by integers.
However, when acting on a Ramond module, they decompose as
\begin{equation} \label{eq:Rdecomp}
	e(z) = \sum_{n \in \ZZ+\frac{1}{2}} e_n z^{-n-1}, \quad e \in \spn \set{e^+,e^-,f^+,f^-},
\end{equation}
so that the modes are indexed by half-integers.
Of course, the even fields decompose as per \eqref{eq:NSdecomp} in both sectors.

The spectral-flow functors $\sltwoonesfsymb{\xi}$, $\xi \in \cwlat$, give autoequivalences of the \ns\ and Ramond sectors, as do $\wrefsymb$, $\owrefsymb$ and $\sltwooneconjsymb$.
However, extending spectral flow to also allow $\xi \in \frac{1}{2} H + \cwlat$ then results in equivalences between the \ns\ and Ramond sectors.
These two sectors are thus categorically equivalent, so we will generally restrict attention to the \ns\ sector in what follows.

Indeed, we will (almost exclusively) concentrate on (\ns\ sector) $\usltwoone$-modules that are weight, lower bounded and almost irreducible.
Here:
\begin{itemize}
  \item \emph{Weight} means that $H_0$ and $G_0$ act semisimply, while $\slT_0$ may act with finite-rank Jordan blocks.
  We shall also insist that the triple intersections of the generalised eigenspaces of $\slT_0$ and the eigenspaces of $H_0$ and $G_0$ are \fdim.
  \item A module is said to be \emph{lower bounded} if the real parts of its conformal weights ($\slT_0$-eigenvalues) are bounded below.
  When the spectrum of $\slT_0$ is discrete, as will be the case in all our considerations, this implies that the module possesses an $\slT_0$-eigenspace of minimal conformal weight (minimal being measured by the real part).
  This eigenspace is known as the \emph{top space} of the module.
  \item Finally, a module with a top space is said to be \emph{almost irreducible} if it is generated by its top space and every nonzero submodule has a nonzero intersection with the top space.
\end{itemize}
Similar definitions apply to modules over more general \vas\ (we shall use these terms in this general context below, for example in \zcref{sec:almostirred}).

Given an $\sltwoone$-module $\Mod{M}$, we may use the generalised triangular decomposition \eqref{eq:tridecomp} to induce it to a level-$\kk$ $\asltwoone$-module, hence to a $\usltwoone$-module.
This induced module is lower bounded with a top space isomorphic to $\Mod{M}$.
Moreover, it has a unique \ai\ quotient $\aiq{\Mod{M}}$ that is obtained by quotienting by the sum of all submodules whose intersection with the top space is zero.
The top space of $\aiq{\Mod{M}}$ is thus isomorphic to $\Mod{M}$.
Clearly, if $\Mod{M}$ is an irreducible $\sltwoone$-module, then $\aiq{\Mod{M}}$ is an irreducible $\usltwoone$-module.

In this way, we construct a plethora of lower-bounded (almost-)irreducible weight $\usltwoone$-modules.
This includes the \hwms\ $\aiq{\fkac{\parity}}$, $\aiq{\fatyp{h,h+2}{\parity}}$, $\aiq{\fatyp{h,-h}{\parity}}$, $\aiq{\fikac{\parity}}$, $\aiq{\fiatyp{h,h+2}{\parity}}$ and $\aiq{\fiatyp{h,-h}{\parity}}$, their twists by $\wrefsymb$, and their dense cousins $\aiq{\fdkac{\parity}}$ and $\aiq{\fdatyp{\parity}}$.
Finally, there are also the spectral-flow twists of these $\usltwoone$-modules.
They are weight, but need not be lower bounded in general.

\subsection{Fermionic ghosts} \label{sec:fghosts}

The fermionic ghost system, also called the $bc$-system, is the \va\ $\fghosts$ strongly generated by two odd fields $\fb(z)$ and $\fc(z)$ satisfying
\begin{equation}
	\fb(z)\fc(w)\sim \frac{\vac}{(z-w)},\quad \fb(z)\fb(w)\sim\fc(z)\fc(w)\sim0.
\end{equation}
It admits a one-parameter family of conformal structures.
We choose the one with \emt
\begin{equation} \label{eq:fgT}
	\fgT = \no{\pd\fc\fb}.
\end{equation}
The central charge is then $-2$ and the fields $\fb(z)$ and $\fc(z)$ are primary with conformal weights $1$ and $0$, respectively.

The field $\no{\fb\fc}(z)$ generates a rank-$1$ \heis\ \vsa\ of $\fghosts$ whose zero mode induces a additional grading on $\fghosts$.
We have
\begin{equation}
	\begin{gathered}
		\no{\fb\fc}(z)\fb(w) \sim \frac{\fb(w)}{z-w}, \quad
		\no{\fb\fc}(z)\fc(w) \sim -\frac{\fc(w)}{z-w}, \quad
		\no{\fb\fc}(z)\no{\fb\fc}(w) \sim \frac{\vac}{(z-w)^2}, \\
		\fgT(z)\no{\fb\fc}(w) \sim \frac{\vac}{(z-w)^3} + \frac{\no{\fb\fc}(w)}{(z-w)^2} + \frac{\pd\no{\fb\fc}(w)}{z-w}.
	\end{gathered}
\end{equation}

The ($\ZZ_2$-graded) representation theory of $\fghosts$ is very simple: ignoring the global parity of a representation, $\fghosts$ itself is the only (untwisted) irreducible module and every finitely generated $\fghosts$-module is completely reducible.
In other words, the \ns\ sector consists of finite direct sums of $\fghosts$.
When the choice of the parity of the vacuum vector needs to be emphasised, we shall denote the vacuum module by $\fghosts^+$ (even parity) or $\fghosts^-$ (odd parity).

There is in addition a completely reducible twisted sector (the Ramond sector) in which there is also a unique irreducible, again up to a choice of global parity.
However, we may safely ignore this sector as it is equivalent to the untwisted sector through the action of a spectral-flow functor.
The underlying spectral-flow automorphisms $\fgsfsymb{\ell}$, have the following simple form:
\begin{equation}
	\fgsf{\ell}{\fb_n} = \fb_{n-\ell}, \quad \fgsf{\ell}{\fc_n} = \fc_{n+\ell}, \qquad \ell, n \in \tfrac{1}{2} \ZZ.
\end{equation}
When $\ell \in \ZZ$, the functor $\fgsfsymb{\ell}$ preserves the twisted and untwisted sectors, while it swaps the sectors if $\ell \in \ZZ+\frac{1}{2}$.
It is not difficult to show that $\fgsf{}{\fghosts^{\parity}} \cong \fghosts^{\nparity}$, see \cite[\S3.2]{CreUni19} for example.

\subsection{The half-lattice} \label{sec:fms}

Consider the abelian Lie algebra $\pi = \spn_{\CC} \set{\hlc,\hld}$, equipped with the indefinite symmetric bilinear form defined by
\begin{equation}
	\bilin{\hlc}{\hlc}=\bilin{\hld}{\hld}=0, \quad \bilin{\hlc}{\hld} = 2.
\end{equation}
The corresponding rank-$2$ \heis\ \va\ $\fboson$ is strongly generated by fields $\hlc(z)$ and $\hld(z)$ satisfying
\begin{equation} \label{ope:cd}
	\hlc(z)\hlc(w) \sim \hld(z)\hld(w) \sim0, \qquad \hlc(z)\hld(w) \sim \frac{2\,\vac}{(z-w)^2}.
\end{equation}
We form the group algebra $\CC[\ZZ \hlc] = \spn_{\CC} \set{\ee^{n\hlc} \st n \in \ZZ}$, noting that this is a $\pi$-module with action
\begin{equation}
	h \ee^{n\hlc} = \bilin{h}{n\hlc}\ee^{n\hlc}, \quad h \in \pi.
\end{equation}
The corresponding lattice \va\ extension $\hlat$ of $\fboson$ is strongly generated by $\hlc(z)$, $\hld(z)$ and the $\ee^{n\hlc}(z)$ with $n \in \ZZ$.
The defining \opes\ are given by \eqref{ope:cd} and
\begin{equation}
	\hlc(z)\ee^{n\hlc}(w) \sim \ee^{m\hlc}(z)\ee^{n\hlc}(w)\sim 0 , \quad \hld(z)\ee^{n\hlc}(w) \sim \frac{2n\,\ee^{n\hlc}(w)}{z-w}.
\end{equation}

The \va\ $\hlat$ admits a two-parameter family of \emts.
We shall only need the one defined by
\begin{equation}
	\hlT = \frac{1}{2} \no{\hlc\hld} - \frac{1}{2} \pd\hld.
\end{equation}
The central charge is then $2$ and the fields $\hlc(z)$, $\hld(z)$ and $\ee^{n\hlc}(z)$, $n\in\ZZ$, have conformal weights $1$, $1$ and $n$, respectively.

The irreducible weight $\hlat$-modules may be realised as direct sums of Fock spaces for $\fboson$, generated by $\ee^{\lambda\hlc+n\hld/2}$, where $n\in\ZZ$ and $\lambda$ belongs to the coset $[\nu] \in \CC/\ZZ$.
Such an irreducible is lower bounded (with respect to $\hlT$) if and only if $n=-1$.
We therefore define
\begin{equation}
	\hlmod{\nu} = \hlat \, \ee^{\nu\hlc-\hld/2}, \quad [\nu] \in \CC/\ZZ.
\end{equation}
The top space of $\hlmod{\nu}$ is spanned by the $\ee^{\lambda\hlc-\hld/2}$, with $\lambda\in[\nu]$.
It is easy to verify that these top space vectors have conformal weight $0$.

Since $\hlat$ contains a rank-$2$ Heisenberg \vsa, it admits a $2$-parameter family of spectral-flow automorphisms
\begin{equation}
	\hlsfsymb{\xi}, \quad \xi = \frac{1}{2}(\xi^{\hlc}\hlc + \xi^{\hld}\hld), \qquad \xi^{\hlc} \in \CC,\ \xi^{\hld} \in \ZZ.
\end{equation}
The action of these automorphisms is explicitly given by
\begin{equation}
	\hlsf{\xi}{\hlc_n} = \hlc_n-\xi^{\hld}\indic{n}{0}\vac,\quad
	\hlsf{\xi}{\hld_n} = \hld_n-\xi^{\hlc}\indic{n}{0}\vac,\quad
	\hlsf{\xi}{\ee^{m \hlc}_n} = \ee^{m \hlc}_{n-m\xi^{\hld}}, \qquad
	\xi \in \pi,\ m,n \in \ZZ.
\end{equation}
The corresponding invertible functors preserve the property of being lower bounded if and only if $\xi^{\hld}=0$.
Moreover, we have
\begin{equation}
	\hlsf{\xi^a a/2}{\hlmod{\nu}} \simeq \hlmod{\nu+\xi^{\hlc}}, \quad [\nu] \in \CC/\ZZ,\ \xi^{\hlc} \in \CC.
\end{equation}
The other irreducible representations may thus be obtained from the lower-bounded ones $\hlmod{\nu}$ by applying spectral flow.
In particular, we have $\hlat \cong \hlsf{\hld/2}{\hlmod{0}}$.

\subsection{$N=2$ minimal models} \label{sec:N=2}
The universal $N=2$ superconformal algebra $\untwo$ is the minimal (and principal) \qhr\ of the universal affine \svoa\ $\usltwoone$ \cite{KacQua03}.
As is well known, $\untwo$ is strongly and freely generated by two even fields, $J$ and $\ntT$, and two odd fields, $G^+$ and $G^-$.
The form of the defining \opes\ depend upon the choice of \emt\ $\ntT$.
We will take
\begin{equation} \label{opes:N=2}
	\begin{gathered}
		J(z)J(w) \sim -\frac{(2\kk+1)\vac}{(z-w)^2}, \quad
		J(z)G^+(w) \sim \frac{G^+(w)}{z-w}, \quad
		J(z)G^-(w) \sim -\frac{G^-(w)}{z-w}, \\
		\ntT(z)G^+(w) \sim \frac{2G^+(w)}{(z-w)^2} + \frac{\pd G^+(w)}{z-w}, \quad
		\ntT(z)G^-(w) \sim \frac{G^-(w)}{(z-w)^2} + \frac{\pd G^-(w)}{z-w}, \\
		\ntT(z)J(w) \sim -\frac{(2\kk+1)\vac}{(z-w)^3} + \frac{J(w)}{(z-w)^2} + \frac{\pd J(w)}{z-w}, \quad
		\ntT(z)\ntT(w) \sim \frac{2\ntT(w)}{(z-w)^2} + \frac{\pd \ntT(w)}{z-w}, \\
		G^+(z)G^+(w) \sim 0, \quad
		G^-(z)G^+(w) \sim -\frac{(2\kk+1)\vac}{(z-w)^3} - \frac{J(w)}{(z-w)^2} + \frac{\ntT(w)}{z-w}, \quad
		G^-(z)G^-(w) \sim 0,
	\end{gathered}
\end{equation}
so that the conformal weights of $G^+$ and $G^-$ are $2$ and $1$, respectively.
The central charge is then $0$.

A result of \cite{GorSim06} is that $\untwo$ is not simple if and only if $\kk$ is admissible, as per \eqref{eq:kuv}.
In these cases, the simple quotient \svoa\ will be denoted by $\sntwo$ or $\ntwomm$.
These minimal model \svoas\ are rational and $C_2$-cofinite if and only if $\uu=1$ (in which case, they are also unitary).
The trivial minimal model is $\sntwo[-1/2] = \ntwomm[1,2]$.

For $\vv>1$, the classification of irreducible weight $\ntwomm$-modules follows from that of the simple affine \voa\ associated to $\sltwo$ \cite{AdaVer95,RidRel15,AdaWei23} (at level $-2+\frac{\vv}{\uu}$) via the \ks\ coset construction \cite{KazNew89}.
For $\uu=1$, this has been discussed many times, see \cite{EhoUni96} for a detailed treatment.
We are more interested in the classification for $\uu>1$, which may be found in \cite{AdaRep98,CreUni19}.

As the standard module formalism of \cite{CreLog13,RidVer14} applies to the weight modules of the $\sltwo$ affine \voa\ \cite{CreMod13}, it also applies to the weight modules of $\ntwomm$.
We borrow the parameterisation of \cite{CreMod13}:
\begin{equation} \label{eq:sl2hwdata}
	\lambda_{r,s} = r-1-\frac{\vv}{\uu}s, \quad
	\Delta_{r,s} = \frac{(\uu r-\vv s)^2 - \uu^2}{4\uu\vv}.
\end{equation}
Noting that an irreducible weight $\untwo$-module is necessarily \hw, the irreducible weight $\ntwomm$-modules may be partitioned as follows.
\begin{description}
	\item[Atypical ($s=0$)] For $r=1,\dots,\vv-1$ and $\lambda=1-r,3-r,\dots,r-3,r-1$, there is an irreducible \hw\ $\ntwomm$-module $\ntihw[\lambda;r,0]{\parity}$.
	\item[Atypical ($s\ne0$)] For $r=1,\dots,\vv-1$, $s=1,\dots,\uu-1$ and $\lambda \in \lambda_{r,s}+2\ZZ$, there is an irreducible \hw\ $\ntwomm$-module $\ntihw{\parity}$.
	\item[Typical] For $r=1,\dots,\vv-1$, $s=1,\dots,\uu-1$ and $\lambda \notin \brac{\lambda_{r,s}+2\ZZ} \cup \brac{\lambda_{\vv-r,\uu-s}+2\ZZ}$, there is an irreducible \hw\ $\ntwomm$-module $\ntrhw{\parity}$.
\end{description}
In each case, the \hwv\ has $J_0$- and $\ntT_0$-eigenvalues given by
\begin{equation} \label{eq:N=2hwdata}
	j_{\lambda} = \frac{\uu}{\vv}\lambda, \quad
	\Delta_{\lambda;r,s} = \Delta_{r,s} - \frac{\uu}{4\vv} \lambda(\lambda-2) = \frac{(\uu r-\vv s)^2 - \uu^2(\lambda-1)^2}{4\uu\vv},
\end{equation}
respectively.
The label $\parity$ indicates the parity of the \hwv.
The vacuum module is $\ntwomm \cong \ntihw[0;1,0]{+}$.
\begin{theorem} \label{thm:N=2class}
	For coprime $\uu\in\ZZ_{\ge1}$ and $\vv\in\ZZ_{\ge2}$, every irreducible weight $\ntwomm$-module is isomorphic to one of the $\ntihw[\lambda;r,0]{\parity}$, $\ntihw{\parity}$ or $\ntrhw{\parity}$, with parameter ranges as above.
	Moreover, the only isomorphisms among these irreducibles are $\ntrhw{\parity} \cong \ntrhw[\lambda;\vv-r,\uu-s]{\parity}$.
\end{theorem}
\noindent Note that when $\uu=1$, the parameter $s$ only takes value $0$.
A complete set of irreducible $\ntwomm[1,\vv]$-modules is thus given by the $\ntihw[\lambda;r,0]{\parity}$ with $r=1,\dots,\vv-1$ and $\lambda=1-r,3-r,\dots,r-3,r-1$.

We remark that the top spaces of the typical irreducibles $\ntrhw{\parity}$ are always two-dimensional.
This is also true for the atypical irreducibles $\ntihw{\parity}$ unless the conformal weight of the \hwv\ is $0$.
The latter condition is only met by the $\ntihw[1-r;r,0]{\parity}$, for $r=1,\dots,\vv-1$, and the $\ntihw[\lambda_{r,s}+2;r,s]{\parity}$, for $r=1,\dots,\vv-1$ and $s=1,\dots,\uu-1$.
These modules all have one-dimensional top spaces.

The mode algebra of $\untwo$ also admits spectral-flow automorphisms $\ntwosfsymb{\ell}$, $\ell\in\ZZ$, defined by
\begin{equation}
	\ntwosfsymb{\ell}(J_n) = J_n + (2\kk+1) \ell \indic{n}{0} \vac, \quad
	\ntwosfsymb{\ell}(\ntT_n) = \ntT_n - \ell J_n - (2\kk+1) \frac{\ell(\ell-1)}{2} \indic{n}{0} \vac, \quad
	\ntwosfsymb{\ell}(G^\pm_n) = G^\pm_{n\mp\ell}.
\end{equation}
As in \eqref{eq:twistedaction}, these automorphisms lift to invertible endofunctors on the category of weight $\untwo$-modules.
In particular, if $v$ is a weight vector with $J_0$-eigenvalue $\frac{\uu}{\vv} \lambda$ and $\ntT_0$-eigenvalue $\Delta$, then we have
\begin{equation}
	\begin{aligned}
		J_0 \ntwosfsymb{}(v) &= \ntwosfsymb{} \brac[\big]{\ntwosfsymb{-}(J_0)v}
		= \brac*{\frac{\uu}{\vv}(\lambda-2)+1} \ntwosfsymb{}(v), \\
		\ntT_0 \ntwosfsymb{}(v) &=\ntwosfsymb{} \brac[\big]{\ntwosfsymb{-}(\ntT_0)v}
		= \brac*{\Delta+\frac{\uu}{\vv}(\lambda-2)+1} \ntwosfsymb{}(v).
	\end{aligned}
\end{equation}
The action of the spectral-flow functor $\ntwosfsymb{}$ on the irreducible weight $\ntwomm$-modules is then
\begin{equation} \label{eq:N=2sf}
	\begin{gathered}
		\qquad
		\ntwosfsymb{}(\ntrhw{\parity}) \simeq \ntrhw[\lambda-2:r,s]{\nparity}, \\
		\ntwosfsymb{}(\ntihw{\parity}) \simeq
		\begin{cases*}
			\ntihw[\lambda_{r,s-1};r,s-1]{\parity} & if $\lambda=\lambda_{r,s}+2$, \\
			\ntihw[\lambda-2;r,s]{\nparity} & otherwise.
		\end{cases*}
		\ntwosfsymb{}(\ntihw[\lambda;r,0]{\parity}) \simeq
		\begin{cases*}
			\ntihw[\lambda_{\vv-r,\uu-1};\vv-r,\uu-1]{\parity} & if $\lambda=1-r$, \\
			\ntihw[\lambda-2;r,0]{\nparity} & otherwise,
		\end{cases*}
	\end{gathered}
\end{equation}

\section{Inverse \qhr\ for $\sltwoone$} \label{sec:iqhr}

Our main focus is the representation theory of the simple affine \svoas\ associated to $\sltwoone$ at admissible levels.
Here, we describe explicit embeddings for these and their universal versions, generalising those introduced by Semikhatov for $\usltwo[\kk]$ in \cite{SemMFF93,SemInv94}.
These embeddings form the foundation for inverse \qhr, in particular for functors that construct irreducible \rhwms.
These functors generalise those introduced by Adamovi\'{c} for $\usltwo[\kk]$ and $\uaffvoa{\kk}{\osponetwo}$ in \cite{AdaRea17}.

\subsection{Universal \srs} \label{sec:embeduniv}

We begin by realising the universal affine \svoa\ $\usltwoone$ as a subalgebra of $\untwo\otimes\fghosts\otimes\hlat$.
These will be referred to as \emph{\srs}.
As with all such realisations, the difficulty lies in proving that they are embeddings.

In what follows, we will use the ``math convention''
\begin{equation}
	A(z) = \sum_{n\in\ZZ} A_{(n)} z^{-n-1}
\end{equation}
for the mode expansion of a field $A$ of some \va.
Given an integral vector $\lambda \in \ZZ^{\ell}$ and an element $A$ of a vertex algebra, we write
\begin{equation}\label{eq:notation_modes}
	A_{(\lambda)} = A_{(\lambda_{\ell})} \cdots A_{(\lambda_2)} A_{(\lambda_1)}, \quad
	A_{(-\lambda)} = A_{(-\lambda_1)} A_{(-\lambda_2)} \cdots A_{(-\lambda_\ell)},
\end{equation}
for notational simplicity.
We will also write $\lambda+n$ (or $-\lambda+n$), for any $n\in\ZZ$, to indicate that each coordinate $\lambda_i$ of $\lambda$ should be increased by $n$.

An important special case is when $\lambda$ is a partition $(\lambda_1 \ge \lambda_2\ge \dots \ge \lambda_{\ell})$.
Here, the $\lambda_i$ are positive integers called parts, the number of parts is the length $\ell(\lambda) = \ell \in \NN$ of the partition, and the sum of its parts is its weight $\abs{\lambda} = \lambda_1 + \dots + \lambda_{\ell}$.
We denote by $\partitions$ the set of all partitions and by $\partitions_>$ the set of strictly decreasing partitions, that is the set of partitions $\lambda$ satisfying $\lambda_1 > \lambda_2 > \dots > \lambda_{\ell}$.

Recall Li's filtration \cite{LiAbe04} for an arbitrary \va\ $\VOA{V}$ with vacuum $\vac$ and strong generators $\set{A_i \st i \in I}$.
This is the decreasing filtration $\VOA{V} = \LiFilt^0 \VOA{V} \supseteq \LiFilt^1 \VOA{V} \supseteq \cdots$ defined by
\begin{equation}
	\LiFilt^p \VOA{V} = \spn \set[\big]{A^{i_1}_{(-n_1-1)} \cdots A^{i_{\ell}}_{(-n_{\ell}-1)} \vac \st \ell\ge0,\ i_1,\dots,i_{\ell}\in I,\ n_1,\dots,n_{\ell}\ge0,\ n_1+\dots+n_{\ell}\ge p}, \quad p \in \NN.
\end{equation}
One of the many virtues of this filtration is that the (anti)commutators of the modes of the strong generators all vanish in the associated graded space
\begin{equation}
	\LiGr \VOA{V} = \bigoplus_{p \in \NN} \frac{\LiFilt^p \VOA{V}}{\LiFilt^{p+1} \VOA{V}}.
\end{equation}

\begin{theorem}\label{thm:IQHR}
	For all $\kk\ne-1$, there is a \sr\ $\phi^{\kk} \colon \usltwoone \hookrightarrow \untwo\otimes\fghosts\otimes\hlat$ whose action on the strong generators of $\usltwoone$ is given by
	\begin{equation}\label{eq:embed_N2}
		\begin{gathered}
			H \mapsto J+\no{\fb\fc}+\kk\hlc+\hld, \qquad
			G \mapsto -J-\no{\fb\fc}-\kk\hlc, \qquad
			e^+ \mapsto \fc\ee^{\hlc}, \qquad
			e^- \mapsto \fb, \qquad
			E \mapsto \ee^{\hlc}, \\
			f^- \mapsto \no{\brac[\big]{-\tfrac{1}{2}\fb\hld - J\fb + (\kk+1)(G^+ - \partial\fb)} \ee^{-\hlc}}, \qquad
			f^+ \mapsto -G^- - \tfrac{1}{2} \fc \hld - \kk \pd\fc, \\
			F \mapsto -\tfrac{1}{2} \no{\brac[\big]{\tfrac{1}{2} \hld\hld + J\hld + 2J\fb\fc +2 G^-\fb + \fb\fc\hld + (\kk+1)(-2\ntT - 2G^+\fc + \pd\hld + 2\pd\fb\fc)}\ee^{-\hlc}}.
		\end{gathered}
	\end{equation}
	Moreover, \eqref{eq:embed_N2} is a conformal embedding, meaning that it is injective and that the \emts\ satisfy
	\begin{equation} \label{eq:confembed}
		\slT \mapsto \ntT + \fgT + \hlT.
	\end{equation}
\end{theorem}
\begin{proof}
	It is straightforward, but tedious, to verify that $\phi^{\kk}$ is a (nonzero) homomorphism of \svoas\ and that \eqref{eq:confembed} holds.
	Our task is thus to prove that $\phi^{\kk}$ is injective.
	We shall do this by demonstrating that the composition
	\begin{equation}
		\Phi^{\kk} \colon \usltwoone \xhookrightarrow{\phi^{\kk}} \untwo\otimes\fghosts\otimes\hlat \lra \LiGr \brac[\big]{\untwo\otimes\fghosts\otimes\hlat}
	\end{equation}
	is injective.

	First, recall that $\usltwoone$ admits a \pbw\ basis given by the monomials
	\begin{equation} \label{eq:pbw-basis-sl21}
		E_{(-\beta)} e^+_{(-\beta_+)} e^-_{(-\beta_-)} (H+G)_{(-\mu)} G_{(-\nu)} f^+_{(-\gamma_+)} f^-_{(-\gamma_-)} F_{(-\gamma)} \vac,
	\end{equation}
	where $\mu,\nu,\beta,\gamma \in \partitions$ and $\beta_{\pm},\gamma_{\pm} \in \partitions_{>}$.
	The image in $\LiGr \brac[\big]{\untwo\otimes\fghosts\otimes\hlat}$ of each monomial is a linear combination of \pbw-type basis vectors of the form
	\begin{equation} \label{eq:pbw-basis-iqhr}
		\ee^{\hlc}_{(-\beta-1)} \fc_{(-\beta_+)} \fb_{(-\beta_-)}\hld_{(-\mu)}  J_{(-\nu)} G^-_{(-\gamma_+)} G^+_{(-\gamma_-)} \ntT_{(-\gamma)} (\vac \otimes \vac \otimes \ee^{n\hlc}),
	\end{equation}
	with the same conditions on the partitions as before, as well as $n\in\ZZ$.
	We remark that the vectors in \eqref{eq:pbw-basis-iqhr} feature no $\hlc$-modes nor $\ee^{-\hlc}$-modes because their action on $\ee^{n\hlc}$ can always be written in terms of the action of $\ee^{\hlc}$-modes using Schur functions, see for example \cite[Sec.~4]{AdaRea20}.

	Second, because we work in the associated graded space, the modes in \eqref{eq:pbw-basis-iqhr} all (anti)commute.
	This means that any of them may be assumed to be acting on $\vac \otimes \vac \otimes \ee^{n\hlc}$.
	For example, the image of $e^+_{(-\ell)}$ under $\Phi^{\kk}$ acts as
	\begin{equation}
		\begin{split}
			(\fc\ee^{\hlc})_{(-\ell)} (\vac \otimes \vac \otimes \ee^{n\hlc})
			&= \sum_{m\in\ZZ} \fc_{(-\ell+m)} \ee^{\hlc}_{(-m-1)} (\vac \otimes \vac \otimes \ee^{n\hlc}) \\
			&= \fc_{(-\ell)} (\vac \otimes \vac \otimes \ee^{(n+1)\hlc}) + \sum_{m>0} \fc_{(-\ell+m)} \ee^{\hlc}_{(-m-1)} (\vac \otimes \vac \otimes \ee^{n\hlc}).
		\end{split}
	\end{equation}
	Upgrading this to the product $\ee^+_{(-\beta_+)}$, $\beta_+ \in \partitions_>$, of modes thus gives
	\begin{equation}
		(\fc\ee^{\hlc})_{(-\beta_+)} (\vac \otimes \vac \otimes \ee^{n\hlc})
		= \fc_{(-\beta_+)} (\vac \otimes \vac \otimes \ee^{(n+\ell(\beta_+))\hlc}) + \sqbrac[\big]{\text{terms with $\fc$-partitions of weight $< \abs{\beta_+}$}}.
	\end{equation}
	We shall thus say that, under $\Phi^{\kk}$, the ``leading term'' of $\ee^+_{(-\beta_+)}$ is $\fc_{(-\beta_+)}$.
	The nonleading terms have $\fc$-partitions of the same length but strictly lower weight.

	We similarly identify leading terms in the $\Phi^{\kk}$-images of the modes of the other strong generators of $\usltwoone$.
	Omitting mode indices for brevity, these terms are reported in the following table:
	\begin{equation} \label{eq:leading-terms}
		\begin{tabular}{c||C|C|C|C|C|C|C|C}
			generator & E & e^+ & e^- & H+G & G & f^+ & f^- & F \\
			\hline
			leading term & \ee^{\hlc} & \fc & \fb & \hld & -J & -G^- & (\kk+1)G^+ & (\kk+1)\ntT
		\end{tabular}
		\:.
	\end{equation}
	We remark that the leading term is the only term for $E$, $e^-$ and $H+G$.
	For $G$, the leading term only involves $J$-modes while the nonleading terms involve replacing $J$-modes by modes of $\no{\fb\fc}$ or $\hlc$ (the latter of which can be written in terms of $\ee^{\hlc}$-modes).
	The $J$-partition in these nonleading terms therefore has strictly lower weight (and length).
	For $f^+$, the story is exactly the same, while for $f^-$ and $F$, one has nonleading terms of the types described above for both $e^+$ and $G$.
	The upshot in all cases is that the leading term corresponds to a partition whose weight is strictly greater than those of the partitions of the nonleading terms.

	Third, observe from \eqref{eq:embed_N2} that the homomorphism $\Phi^{\kk}$ is triangular in a sense that is illustrated by \eqref{eq:leading-terms}.
	Specifically, the image of each mode in the first row of \eqref{eq:leading-terms} (hence of $\usltwoone$) only involves the second-row modes (of $\untwo\otimes\fghosts\otimes\hlat$) that are directly below or to the left.
	For example, $f^+$ involves $G^-$ (which is below $f^+$) as well as $\fc$ and $\hld$ (which are left of $G^-$).
	This means that we can define a unique leading term of the $\Phi^{\kk}$-image of the monomial \eqref{eq:pbw-basis-sl21} as follows:
	\begin{itemize}
		\item Express the image as a linear combination of monomials of the form \eqref{eq:pbw-basis-iqhr} (with nonzero coefficients).
		\item Among these monomials, find the maximal weight of the $\ntT$-partition and discard all monomials of lower $\ntT$-weight.
		Because of triangularity, there is a unique $\ntT$-partition of maximal weight: $\gamma$.
		\item Among the remaining monomials, keep only those whose $G^+$-partition has maximal weight.
		A candidate is the $G^+$-partition $\gamma_-$, but nonleading terms from other generators might in principle result in a $G^+$-partition whose weight exceeds that of $\gamma_-$.
		However, triangularity ensures that this can only happen for the generator $\ntT$ and we have already discarded all its nonleading terms in the previous step.
		$\gamma_-$ is thus the unique $G^+$-partition of maximal weight.
		\item Repeat, moving from right to left along the second row of \eqref{eq:leading-terms}, concluding by triangularity that the partition for each $\usltwoone$-generator is the unique maximal-weight partition in the $\Phi^{\kk}$-image (and discarding any terms with partitions of lower weights).
		The only exception is the last generator $E$ for which we additionally delete any parts that are equal to $1$ --- these correspond to modes $\ee^{\hlc}_{(-1)}$ which change the value of $n$ in \eqref{eq:pbw-basis-iqhr}.
	\end{itemize}

	To summarise, we may order monomials of the form \eqref{eq:pbw-basis-iqhr} so as to maximise the weight of the $\ntT$-partition, then break ties by maximising the weight of the $G^+$-partition, then break ties by maximising the weight of the $G^-$-partition, and so on.
	With respect to this order, the leading term of the $\Phi^{\kk}$-image of \eqref{eq:pbw-basis-sl21} is $\alpha$ times the monomial \eqref{eq:pbw-basis-iqhr}, where $\alpha = (-1)^{\ell(\nu)+\ell(\gamma_+)} (\kk+1)^{\ell(\gamma_-)+\ell(\gamma)}$ is nonzero, $\beta$ is replaced by $\beta'$ (obtained from $\beta$ by deleting all parts equal to $1$ and then subtracting $1$ from each remaining part), and $n = \ell(\beta)-\ell(\beta') - \ell(\gamma_-) - \ell(\gamma)$.
	As these leading terms are linearly independent in $\LiGr \brac[\big]{\untwo\otimes\fghosts\otimes\hlat}$, we have proven that $\Phi^{\kk}$ (and hence $\phi^{\kk}$) is injective.
\end{proof}

An important application of the \sr\ \eqref{eq:embed_N2} is to the representation theory of $\usltwoone$.
In the following, we shall restrict our study to weight $\usltwoone$-modules and, specialising further, to weight modules of $\ssltwoone=\sltwoonemm$ at admissible levels $\kk=-1+\frac{\uu}{\vv}$.
The motivation is that the category of weight $\sltwoonemm$-modules is expected to be a nonfinite (but locally finite) modular tensor category.
We shall return to this important topic in a forthcoming paper.

The rest of the present paper aims to classify the irreducible weight $\usltwoone$- and $\sltwoonemm$-modules.
This proceeds by using \eqref{eq:embed_N2} to reconstruct families of \frms.
Recall that a weight $\usltwoone$-module is said to be \emph{\fr} if it lower bounded and its top space is a dense $\gltwo$-module.
These families turn out to include all the irreducible \frms.
Moreover, their reducible members lead to a complete set of \hw\ and \chwms\ (once spectral flow is taken into account).

\subsection{Almost irreducibility} \label{sec:almostirred}

The \sr\ \eqref{eq:embed_N2} gives a natural way to construct $\usltwoone$-modules from $\untwo$-modules \cite{AdaRea17}.
For if $\Mod{M}$ is a $\untwo$-module and $[\nu]\in\CC/\ZZ$, we obtain a $\usltwoone$-module
\begin{equation}\label{eq:relaxed_induction}
	\relhwinv{\Mod{M}} = \Mod{M} \otimes \fghosts \otimes \hlmod{\nu}
\end{equation}
by simply restricting the action from $\untwo \otimes \fghosts \otimes \hlat$ to $\usltwoone$.
It is not difficult to see that $\relhwinv{\Mod{M}}$ is weight and, if $\Mod{M} \ne 0$, \fr.

Our next aim is to determine for which $\Mod{M}$ and $[\nu] \in \CC/\ZZ$, the restricted module $\relhwinv{\Mod{M}}$ is irreducible.
For this, recall the notion of almost irreducibility from \zcref{sec:sl21mm}.
Generalising the method in \cite[Prop.~5.6]{AdaRea20}, the first step is to prove that $\fghosts \otimes \hlmod{\nu}$ is an \ai\ module for the \vsa\ $\VOA{U}$ of $\fghosts \otimes \hlat$ generated by the $\phi^{\kk}$-images of $E$, $e^\pm$ and $H+G$.
(We will generally suppress $\phi^{\kk}$ in what follows, for brevity.)
\begin{proposition}\label{prop:almost_irred_U}
	For all $[\nu]\in\CC/\ZZ$, the $\VOA{U}$-module $\fghosts\otimes\hlmod{\nu}$ is almost irreducible.
\end{proposition}
\begin{proof}
	We have the following bases for $\fghosts\otimes\hlmod{\nu}$:
	\begin{equation}
		\begin{split}
			\spn_\CC &\set[\big]{\fb_{-\beta_-} \fc_{-\beta_++1} \vac \otimes \hld_{-\mu} \hlc_{-\beta} \ee^{\lambda\hlc-\hld/2} \st \mu,\beta \in \partitions,\ \beta_-,\beta_+ \in \partitions_>,\ \lambda \in [\nu]} \\
			&= \spn_\CC \set[\big]{\fb_{-\beta_-} \fc_{-\beta_++1} \vac \otimes \hld_{-\mu} \ee^{\hlc}_{-\beta} \ee^{\lambda\hlc-\hld/2} \st \mu,\beta \in \partitions,\ \beta_-,\beta_+ \in \partitions_>,\ \lambda \in [\nu]} \\
			&= \spn_\CC \set[\big]{\hld_{-\mu} \fb_{-\beta_-} (\fc\ee^\hlc)_{-\beta_++1} \ee^{\hlc}_{-\beta} (\vac \otimes \ee^{\lambda\hlc-\hld/2}) \st \mu,\beta \in \partitions,\ \beta_-,\beta_+ \in \partitions_>,\ \lambda \in [\nu]} \\
			&= \spn_\CC \set[\big]{(H+G)_{-\mu} e^-_{-\beta_-} e^+_{-\beta_++1} E_{-\beta} (\vac \otimes \ee^{\lambda\hlc-\hld/2}) \st \mu,\beta \in \partitions,\ \beta_-,\beta_+ \in \partitions_>,\ \lambda \in [\nu]}.
		\end{split}
	\end{equation}
	The latter shows that $\fghosts\otimes\hlmod{\nu}$ is generated, as a $\VOA{U}$-module, by its top space
	\begin{equation}
		\topd{\fghosts\otimes\hlmod{\nu}}=\spn_\CC\set[\big]{\fc_0^m \vac \otimes \ee^{\lambda\hlc-\hld/2} \st m=0,1,\ \lambda \in [\nu]}.
	\end{equation}

	It remains to show that any nonzero submodule of $\fghosts\otimes\hlmod{\nu}$ has nonzero intersection with the top space.
	Take then $w\ne0$ in $\fghosts\otimes\hlmod{\nu}$.
  Without loss of generality, $w$ can be assumed to be an eigenvector of $\hld_0$.
  It therefore has the form
	\begin{equation} \label{eq:this-is-w}
		w = \:\sum_{\crampedclap{\mu,\beta \in \partitions,\ \beta_-,\beta_+ \in \partitions_>}}\: C(\mu,\beta; \beta_-,\beta_+) \fb_{-\beta_-} \fc_{-\beta_++1} \vac \otimes \hld_{-\mu} \hlc_{-\beta} \ee^{\lambda\hlc-\hld/2},
	\end{equation}
	where $\lambda \in [\nu]$ and $C(\mu,\beta; \beta_-,\beta_+) \in \CC$ is zero for all but a finite number of $4$-tuples $(\mu,\beta; \beta_-,\beta_+)$.

	Let $S^{(1)}$ denote the set of $\mu \in \partitions$ such that $C(\mu,\beta; \beta_-,\beta_+) \ne 0$ for some $\beta \in \partitions$ and $\beta_-, \beta_+ \in \partitions_>$.
  Since $w \ne 0$, $S^{(1)}$ is not empty and so we may choose $\mu^{(1)}\in S^{(1)}$ to have maximal weight among the elements of $S^{(1)}$ with maximal length.
  Then, $E_{\mu^{(1)}} = \ee^{\hlc}_{\mu^{(1)}}$ will annihilate all the monomials of \eqref{eq:this-is-w} except those with $\mu = \mu^{(1)}$.
  In fact, we have
	\begin{equation} \label{eq:this-is-w1}
		w^{(1)}
    = \ee^\hlc_{\mu^{(1)}} w
    = \:\sum_{\crampedclap{\beta \in \partitions,\ \beta_-,\beta_+ \in \partitions_>}}\: C^{(1)}(\beta; \beta_-,\beta_+) \fb_{-\beta_-} \fc_{-\beta_++1} \vac \otimes \hlc_{-\beta} \ee^{\brac*{\lambda+\ell(\mu^{(1)})}\hlc-\hld/2},
	\end{equation}
  where $C^{(1)}(\beta; \beta_-,\beta_+)$ is a nonzero multiple of $C(\mu^{(1)},\beta; \beta_-,\beta_+)$ (see \cite[Lem.~5.5]{AdaRea20}).
  It follows that $w^{(1)}\ne0$.

	Next, denote by $S^{(2)}$ the set of partitions $\beta \in \partitions$ such that $C^{(1)}(\beta; \beta_-,\beta_+) \ne 0$, for some $\beta_-, \beta_+ \in \partitions_>$.
  Again, $S^{(2)}$ is not empty and so there exists $\beta^{(2)} \in S^{(2)}$ of maximal weight among the maximal-length elements.
	Applying $(H+G)_{\beta^{(2)}} = \hld_{\beta^{(2)}}$ to \eqref{eq:this-is-w1}, all monomials are annihilated except those with $\beta=\beta^{(2)}$:
	\begin{equation}
		w^{(2)} = \hld_{\beta^{(2)}} w^{(1)}
    = \:\sum_{\crampedclap{\beta_-,\beta_+ \in \partitions_>}}\: C^{(2)}(\beta_-,\beta_+) \fb_{-\beta_-} \fc_{-\beta_++1} \vac \otimes \ee^{\brac*{\lambda+\ell(\mu^{(1)})}\hlc-\hld/2} \ne 0,
	\end{equation}
	since $C^{(2)}(\beta_-,\beta_+)$ is a nonzero multiple of $C^{(1)}(\beta^{(2)}; \beta_-,\beta_+)$.

  We now consider the set $S^{(3)}$ of $\beta_+ \in \partitions_>$ such that $C^{(2)}(\beta_-,\beta_+) \ne 0$, for some $\beta_- \in \partitions_>$.
  Taking $\beta_+^{(3)}$ to be maximal weight among the maximal-length elements, we conclude that
  \begin{equation}
    w^{(3)} = \fb_{\beta_+^{(3)}-1} w^{(2)}
    = \sum_{\beta_- \in \partitions_>} C^{(3)}(\beta_-) \fb_{-\beta_-} \vac \otimes \ee^{\brac*{\lambda+\ell(\mu^{(1)})}\hlc-\hld/2} \ne 0,
  \end{equation}
  where $C^{(3)}(\beta_-)$ is a nonzero multiple of $C^{(2)}(\beta_-,\beta_+^{(3)})$.

	Finally, we take $\beta_-^{(4)}$ to be the maximal weight element of the maximal-length elements of the set of $\beta_- \in \partitions_>$ with $C^{(3)}(\beta_-) \ne 0$.
  Acting with $e^+_{\beta_-^{(4)}} = (c\ee^{\hlc})_{\beta_-^{(4)}}$ thus gives
  \begin{equation}
    w^{(4)} = (c\ee^{\hlc})_{\beta_-^{(4)}} w^{(3)}
    = C^{(4)} \vac \otimes \ee^{\brac*{\lambda+\ell(\mu^{(1)})+\ell(\beta_-^{(4)})}\hlc-\hld/2},
  \end{equation}
  where $C^{(4)}$ is a nonzero multiple of $C^{(3)}(\beta_-^{(4)})$.
  But, $w^{(4)}$ is a nonzero element in the top space of $\fghosts\otimes\hlmod{\nu}$, meaning that the $\VOA{U}$-submodule generated by $w$ has nonzero intersection with this top.
\end{proof}

We can now answer our question of which $\Mod{M}$ and $[\nu] \in \CC/\ZZ$ give \ai\ $\usltwoone$-modules $\relhwinv{\Mod{M}}$.
\begin{theorem}\label{thm:almost_irred}
	If $\Mod{M}$ is a nonzero \ai\ $\untwo$-module, then the \fr\ $\usltwoone$-module $\relhwinv{\Mod{M}}$ defined in \eqref{eq:relaxed_induction} is almost irreducible.
\end{theorem}
\begin{proof}
  First, we prove that any nonzero submodule $\Mod{N}$ of $\relhwinv{\Mod{M}} = \Mod{M} \otimes \fghosts \otimes \hlmod{\nu}$ has nonzero intersection with the top space $\topd{\relhwinv{\Mod{M}}}$.
  By \zcref{prop:almost_irred_U}, acting on $\Mod{N}$ with modes of $\vac \otimes \VOA{U} \subset \usltwoone$ shows that $\Mod{N}$ contains a finite linear combination of elements of the form $w \otimes v_{\topp}$, where $w \in \Mod{M}$ and $v_{\topp} \in \topd{\fghosts \otimes \hlmod{\nu}}$.
  Since $(H+G)_0 = d_0$ acts semisimply on $\topd{\relhwinv{\Mod{M}}}$, with finite multiplicities, we can project onto its eigenspaces and preserve the property of being in $\Mod{N}$.
  In other words, $\Mod{N}$ contains a finite linear combination of elements of the form
  \begin{equation}
    w \otimes \fc_0^m \vac \otimes \ee^{\lambda\hlc-\hld/2}, \quad \text{where}\ w \in \Mod{M}\ \text{and}\ m=0,1
  \end{equation}
  ($\lambda \in [\nu]$ being now fixed).

  If these elements all have $m=0$, then all the freedom is in $w$ and the finite linear combination may be rewritten as a single term of the form $w \otimes v_{\topp}$.
  Otherwise, at least one of these elements has $m=1$.
  Then, acting with $e^-_0 = b_0$ converts them to $m=0$ elements while annihilating the rest.
  The result can again be written a single term of the form $w \otimes v_{\topp}$.
  We therefore conclude that $\Mod{N}$ always contains a nonzero element
  \begin{equation} \label{eq:wXvtop}
    w \otimes v_{\topp}, \quad \text{where}\ w \in \Mod{M}\ \text{and}\ v_{\topp} \in \topd{\fghosts \otimes \hlmod{\nu}}.
  \end{equation}

	Because $\Mod{M}$ is almost irreducible, there exists $U$ in the mode algebra of $\untwo$ such that $U w \in \topd{\Mod{M}}$.
  In fact, we may assume that $U$ is formed using only the positive modes $J_n$ ,$G^\pm_n$ and $\ntT_n$, $n>0$, of $\untwo$.
  If we can construct elements in the mode algebra of $\usltwoone$ that act on \eqref{eq:wXvtop} in the same way as these positive modes, then $\Mod{N}$ will contain a nonzero element of $\topd{\Mod{N}} \otimes \topd{\fghosts \otimes \hlmod{\nu}} = \topd{\relhwinv{\Mod{M}}}$, as desired.
  This construction uses a map $\psi$.
  It replaces the action on \eqref{eq:wXvtop} of a mode of $\untwo$ by that of a mode of $\usltwoone$ and is defined by
	\begin{equation}\label{eq:psi}
    \psi\colon
    J_n\mapsto -G_n,\quad
    \ntT_n\mapsto T_n,\quad
    G^-_n\mapsto-f^+_n,\quad
    G^+_n\mapsto\frac{1}{k+1}\brac[\big]{\no{Ef^-}-\no{Ge^-}}_n,
    \qquad n\in\ZZ.
	\end{equation}
  The \sr\ \eqref{eq:embed_N2} then shows that these replacements preserve the actions on \eqref{eq:wXvtop} as claimed, hence that $\Mod{N}$ has nonzero intersection with $\topd{\relhwinv{\Mod{M}}}$.

  We explain the argument for $G^+$, the other cases being very easy.
  First, note that for $n>0$,
  \begin{equation}
    \no{Ef^-}_n (w \otimes v_{\topp}) = \brac[\big]{(k+1) (G^+)_n - (Jb)_n} (w \otimes v_{\topp}),
  \end{equation}
  since $\no{\ee^{\hlc}\ee^{-\hlc}} = \vac$ and the omitted terms annihilate $v_{\topp}$.
  However, the action of $(Jb)_n$ may be replaced by that of
  \begin{equation}
    \no{Ge^-}_n (w \otimes v_{\topp}) = -(Jb)_n (w \otimes v_{\topp}).
  \end{equation}
  Rearranging, this verifies the formula for $\psi(G^+)$ in \eqref{eq:psi}.

	It remains to check that $\relhwinv{\Mod{M}}$ is generated by its top space $\topd{\relhwinv{M}}$.
	Let $\Mod{N}$ denote the submodule of $\relhwinv{\Mod{M}}$ generated by its top space.
  We claim that it suffices to prove that $m \otimes v_{\topp} \in \Mod{N}$, for all $m \in \Mod{M}$ and $v_{\topp} \in \topd{\fghosts\otimes\hlmod{\nu}}$.
  This again follows from \zcref{prop:almost_irred_U}.
  For if $m \otimes v_{\topp} \in \Mod{N}$, for all $v_{\topp} \in \topd{\fghosts\otimes\hlmod{\nu}}$, then we can act with $\vac \otimes \VOA{U} \subset \usltwoone$ to conclude that $m \otimes v \in \Mod{N}$, for all $v \in \fghosts\otimes\hlmod{\nu}$.

  Let $M$ denote the set of $m \in \Mod{M}$ such that $m \otimes v_{\topp} \in \Mod{N}$, for all $v_{\topp} \in \topd{\fghosts\otimes\hlmod{\nu}}$.
  Since $\topd{\Mod{M}} \subseteq M$, by definition, and $\Mod{M}$ is generated by its top space, we can show that $M = \Mod{M}$ (hence that $\Mod{N} = \relhwinv{\Mod{M}}$) by demonstrating that $m \in M$ implies that $A_{-n}m \in M$, for all $n>0$ and $A = J, \ntT, G^{\pm}$.
  For this, observe that the \sr\ \eqref{eq:embed_N2} gives
	\begin{equation}
		(A_{-n}m)\otimes v_{\topp} = \psi(A_{-n})(m\otimes v_{\topp}) + m\otimes (U_{-n} v_{\topp}),
	\end{equation}
  where $\psi$ was defined in \eqref{eq:psi} and $U_{-n}$ is some ($A$-dependent) element of the mode algebra of $\fghosts \otimes \hlat$.
  Now, $m \in M$, hence $m\otimes v_{\topp} \in \Mod{N}$, implies that $\psi(A_{-n})(m\otimes v_{\topp}) \in \Mod{N}$ (since $\psi(A_{-n})$ is in the mode algebra of $\usltwoone$) and $m\otimes (U_{-n} v_{\topp}) \in \Mod{N}$ (as above, using \zcref{prop:almost_irred_U}).
  It follows that $(A_{-n}m)\otimes v_{\topp} \in \Mod{N}$, hence $(A_{-n}m) \in M$ and so $M = \Mod{M}$.
  As above, this gives $\Mod{N} = \relhwinv{\Mod{M}}$, completing the proof.
\end{proof}

It follows that, when $\Mod{M}$ is almost irreducible, each $\relhwinv{\Mod{M}}$ may be identified from its Zhu image, an $\sltwoone$-module.
When $\Mod{M}$ is the irreducible \hw\ $\untwo$-module $\ntirr{\parity}$ whose \hwv\ $\hwvecntwo{\parity}$ has $J_0$- and $L_0$-eigenvalues $j$ and $\Delta$, respectively, this Zhu image is the top space
\begin{equation} \label{eq:univ-top-space}
  \topd[\big]{\relhwinv{\ntirr{\parity}}} = \spn \set[\big]{(G^-_0)^m \hwvecntwo{\parity} \otimes c_0^n \vac \otimes \ee^{\mu a - d/2}},
\end{equation}
where $n \in \set{0,1}$, $\mu \in [\nu]$ and $m \in \set{0}$ or $\set{0,1}$ depending on whether $\Delta=0$ or not, respectively.
A useful perspective on this is that taking the direct sum of these top spaces over $[\nu] \in \CC/\ZZ$, but fixing $j$ and $\Delta$, results in a \emph{coherent family} (in the sense of \cite{MatCla00,DimStr00}) of atypical or typical dense $\sltwoone$-modules, depending again on whether $\Delta=0$ or not, respectively.

\subsection{Minimal model \srs} \label{sec:embedminmod}

We turn now to determining the levels for which the \sr\ $\phi^{\kk}$ of \zcref{thm:IQHR} induces a nonzero map between the simple quotient \svoas.
For this, almost irreducibility (\zcref{thm:almost_irred}) is key.
\begin{theorem} \label{thm:simple_embedding}
	For all coprime $\uu \in \ZZ_{\ge1}$ and $\vv \in \ZZ_{\ge2}$, the \sr\ \eqref{eq:embed_N2} descends to an embedding $\sltwoonemm \hookrightarrow \ntwomm\otimes\fghosts\otimes\hlat$ of minimal models.
\end{theorem}
\begin{proof}
	Recall that when $\kk=-1+\frac{\uu}{\vv}$ is admissible, $\usltwoone$ and $\untwo$ are not simple.
	Denote by $\Imaxsltwoone$ the unique maximal ideal of $\usltwoone$, so that $\sltwoonemm \simeq \usltwoone/\Imaxsltwoone$.
	We will show that when $\vv\ne1$, the image of $\Imaxsltwoone$ vanishes under the composition
	\begin{equation}
		\psi^\kk \colon \usltwoone \xhookrightarrow{\phi^{\kk}} \untwo\otimes\fghosts\otimes\hlat \lsra \ntwomm\otimes\fghosts\otimes\hlat.
	\end{equation}

	Assume that $\psi^\kk(\Imaxsltwoone)$ is nonzero.
  It is then a nonzero submodule of the $\usltwoone$-module $\ntwomm\otimes\fghosts\otimes\hlat$.
	Apply the spectral-flow functor $\sltwoonesfsymb{-(H+G)/2}$ and note that this is identified with $\id\otimes\id\otimes\hlsfsymb{-\hld/2}$ under the realisation \eqref{eq:embed_N2}.
	Since $\hlat \cong \hlsf{\hld/2}{\hlmod{0}}$, it follows that $\sltwoonesf{-(H+G)/2}[\big]{\psi^\kk(\Imaxsltwoone)}$ is a nonzero submodule of $\ntwomm\otimes\fghosts\otimes\hlmod{0}$.
	But, $\ntwomm$ is an irreducible $\untwo$-module, so $\ntwomm\otimes\fghosts\otimes\hlmod{0}$ is an \ai\ $\usltwoone$-module by \zcref{thm:almost_irred}.
	Hence, $\sltwoonesf{-(H+G)/2}[\big]{\psi^\kk(\Imaxsltwoone)}$ has nonzero intersection with the top space of $\ntwomm\otimes\fghosts\otimes\hlmod{0}$.

	Vectors in this top space are (linear combinations of vectors) of the form $\hlsf{-\hld/2}{v}$ with
	\begin{equation}\label{eq:vect_in_top_space}
		v = \vac \otimes \fc_0^m \vac \otimes \ee^{\lambda\hlc} \in \ntwomm\otimes\fghosts\otimes\hlat, \quad m=0,1,\ \lambda\in[0]=\ZZ.
	\end{equation}
	However, given such a $v$ with $m=1$, it follows from \eqref{eq:embed_N2} and $\srt{-}(H+G) = 0$ that $e^-_0 \hlsf{-\hld/2}{v} = \hlsf{-\hld/2}{b_0 v}$ is also a nonzero vector in this top space.
	We may therefore suppose, without loss of generality, that $m=0$ in \eqref{eq:vect_in_top_space}.

	For $\hlsf{-\hld/2}{v}$ to also belong to $\sltwoonesf{-(H+G)/2}[\big]{\psi^\kk(\Imaxsltwoone)}$, it is necessary that $v \in \psi^\kk(\Imaxsltwoone)$ have positive conformal weight, hence that $\lambda\in\ZZ_{>0}$.
	Choose $v$ satisfying these conditions with minimal conformal weight.
	It must then be annihilated by $f^\pm_1$ and $F_1$ under the action \eqref{eq:embed_N2}.
	The vector $f^+_1$ annihilates all vectors of the form \eqref{eq:vect_in_top_space}, while $f^-_1$ annihilates those with $m=0$.
	It therefore remains to compute
	\begin{equation}
		F_1 v
		= -f^-_1f^+_0 \brac[\big]{\vac \otimes \vac \otimes \ee^{\lambda\hlc}}
		= \lambda f^-_1 \brac[\big]{\vac \otimes c_0 \vac \otimes \ee^{\lambda\hlc}}
		= -\lambda(\kk+1-\lambda) \vac \otimes \vac \otimes \ee^{(\lambda-1)\hlc}.
	\end{equation}
	As this vanishes if and only if $\lambda=\kk+1$, we conclude that such a $v$ exists if and only if $\lambda=\kk+1 \in \ZZ_{>0}$.

	If $\vv\ne1$, hence $\kk+1\notin\ZZ_{>0}$, we have a contradiction, proving that $\psi^\kk(\Imaxsltwoone)$ is zero.
	We therefore have the desired embedding.
	One the other hand, when $\vv=1$, it is easy to check that $E^{\kk+1}_{-1} \vac$ is a singular vector in $\usltwoone$ (so it belongs to $\Imaxsltwoone$) whose image under $\psi^{\kk}$ is $\vac\otimes\vac\otimes\ee^{(\kk+1)\hlc} \ne 0$.
	This concludes the proof.
\end{proof}

\section{Weight modules for $\sltwoone$ minimal models} \label{sec:wtmod}

We finally turn to our main results: classifications of irreducible weight modules for the admissible-level minimal model \svoas\ $\ssltwoone = \sltwoonemm$.
The easiest case is when $\vv=1$, in which case the level is a nonnegative integer: $\kk=\uu-1\in\NN$.
This case has already appeared in the literature, see \cite[\S6]{GorInt17}, but we include it for completeness and to provide additional new information that we expect will be useful for future investigations.

\subsection{Irreducible weight modules} \label{sec:irred}

Our first port of call is to understand the nature of an irreducible weight module of $\usltwoone$.
Given the result of Futorny and Tsylke \cite[Thm.~4.1]{FutCla01} for affine \km\ algebras, we expect that such a module is isomorphic to a spectral flow of some \rhwm.
We recall \cite{RidRel15} that:
\begin{itemize}
  \item A weight vector in an $\asltwoone$-module is called a \emph{\rhwv} if it annihilated by ${\asltwoone}^>$.
  \item An $\asltwoone$-module is a \emph{\rhwm} if it is generated by a single \rhwv.
\end{itemize}
This expectation can be confirmed directly; we refer to \cite[\S3.2]{AdaWei23} for how this works for $\usltwo[\kk]$ and the universal \bp\ algebras.
However, elementary arguments also suffice to establish this result for $\usltwoone$, provided that we use a slightly stronger result for $\usltwo[\kk]$.
\begin{lemma}[\protect{\cite[Lem.~3.3]{AraWei23}}] \label{lem:ACK}
	For $\kk\ne-2,0$, every finitely generated weight $\usltwo[\kk]$-module has a submodule that is a spectral flow of a lower-bounded module.
\end{lemma}
\noindent Here, we identify $\usltwo[\kk]$ with the \vsa\ of $\usltwoone$ generated by $E$, $F$ and $H$.
The spectral flow of $\usltwo[\kk]$ is then identified with $\sltwoonesfsymb{\zeta}$, for $\zeta \in \frac{1}{2}\ZZ H \subset \csub$.
\begin{theorem} \label{prop:irr->lb}
	Given $\kk \ne -2,-1,0$, let $\Mod{M}$ be an irreducible weight $\usltwoone$-module.
	Then, there exists $\xi \in \cwlat$ such that $\sltwoonesf{\xi}{\Mod{M}}$ is a \rhwm.
\end{theorem}
\begin{proof}
	Start with any nonzero $v_1 \in \Mod{M}$ and consider the $\usltwo[\kk]$-module $\Mod{N}_1$ generated by $v_1$.
	By \zcref{lem:ACK}, there exists $\ell \in \frac{1}{2}\ZZ$ such that $\sltwoonesf{\ell H}{\Mod{M}}$ has a lower-bounded submodule $\Mod{N}_2$.
	If $\ell \in \ZZ$, then $\sltwoonesf{\ell H}{\Mod{M}}$ is a $\usltwoone$-module in the \ns\ sector; otherwise it is a twisted $\usltwoone$-module in the Ramond sector, see \zcref{sec:sl21mm}.
	In either case, choose $v_2$ in the top space of $\Mod{N}_2$, so that it is annihilated by the $A_n$ with $A \in \set{E,F,H}$ and $n>0$.
	Without loss of generality, we may take $v_2$ to be a weight vector (for $\usltwoone$).

	Let $\fboson$ denote the Heisenberg \vsa\ generated by $G$.
	As $\kk\ne0$, the $\fboson$-module generated by $v_2$ is lower bounded, by \cite[Prop.~3.5]{AdaWei23}.
	There is thus a polynomial $p(G) \in \CC[G_1,G_2,\dots]$ such that $v_3 = p(G) v_2$ is weight and annihilated by the $G_n$ with $n>0$.
	Hence, $v_3 \in \sltwoonesf{\ell H}{\Mod{M}}$ is annihilated by the $A_n$ with $A \in \set{E,F,G,H}$ and $n>0$.

	Now fix $m \in \frac{1}{2} \ZZ$ such that $\ell+m \in \ZZ$ and both $e^+_{m+n}$ and $f^+_{m+n}$ annihilate $v_3$ for all $n>0$.
	Then, \eqref{eq:twistedaction} and \eqref{eq:defslsf} give $e^+_n \sltwoonesf{mG}{v_3} = \sltwoonesf{mG}{e^+_{m+n} v_3} = 0$, for all $n>0$, and (similarly) $f^+_n \sltwoonesf{mG}{v_3} = 0$.
	Since $\sltwoonesf{mG}{A_n} = A_n$, for all $A \in \set{E,F,G,H}$ and $n>0$, we see that $v_4 = \sltwoonesf{mG}{v_3}$ is weight and annihilated by the $A_n$ with $A \in \set{E,F,G,H,e^+,f^+}$ and $n>0$.
	Note that $v_4 \in \sltwoonesf{\xi}{\Mod{M}}$, where $\xi = \ell H + mG \in \cwlat$.
	($\sltwoonesf{\xi}{\Mod{M}}$ is thus a \ns\ module.)

	We claim that this module $\sltwoonesf{\xi}{\Mod{M}}$ is lower bounded.
	To show this, we will iteratively construct from $v_4$ a weight vector that is annihilated by all the $A_n$ with $A \in \sltwoone$ and $n>0$, that is a \rhwv.
	As $\Mod{M}$ is irreducible, this will show that $\sltwoonesf{\xi}{\Mod{M}}$ is an irreducible \rhwm, as desired.

	The first part of the iteration is to check if $e^-_n v_4 = 0$ for all $n>0$.
	If so, then we set $v_5 = v_4$ and go to the next step.
	If not, then there exists $N>0$ such that $e^-_N v_4 \ne 0$, but $e^-_n v_4 = 0$ for all $n>N$.
	It is now easy to see that $e^-_N v_4$ is weight, annihilated by the $A_n$ with $A \in \set{E,F,G,H,e^+,f^+}$ and $n>0$, and is annihilated by the $e^-_n$ with $n>N-1$.
	Iterating, with $v_4$ replaced by $e^-_N v_4$, we conclude that there exist $N_1 > \dots > N_r$ such that $e^-_{N_r} \cdots e^-_{N_1} v_4$ is weight, is annihilated by the $A_n$ with $A \in \set{E,F,G,H,e^+,f^+}$ and $n>0$, and is annihilated by the $e^-_n$ with $n>N_r-1$.
	For sufficiently large $r$, we will have $N_r \le 1$, hence $v_5 = e^-_{N_r} \cdots e^-_{N_1} v_4$ is weight and annihilated by the $A_n$ with $A \in \set{E,F,G,H,e^+,f^+,e^-}$.

	The second part is to repeat this iterative construction with $f^-$ and $v_5$ instead of $e^-$ and $v_4$.
	Because the modes of $e^-$ and $f^-$ anticommute, the result $v_6$ is a \rhwv\ in $\sltwoonesf{\xi}{\Mod{M}}$, completing the proof.
\end{proof}

Note that when $\kk=0$, the $\sltwoone$ minimal model $\sltwoonemm[1,1]$ is trivial.
Its irreducible weight modules are thus one-dimensional and so lower bounded.
Since $\kk=-2,-1$ are not admissible levels, \zcref{prop:irr->lb} implies the following result for $\sltwoone$ minimal models.
\begin{corollary} \label{cor:irr->lb}
	For all coprime positive integers $\uu$ and $\vv$, every irreducible weight $\sltwoonemm$-module is a spectral flow of a \rhwm.
\end{corollary}

\subsection{Classification for $\vv=1$} \label{sec:classv=1}

Assume that $\kk+1=\uu\in\ZZ_{>0}$.
As noted in the proof of \zcref{thm:simple_embedding}, the vector $E_{-1}^{\uu}\vac$ is a singular vector in $\usltwoone$.
In fact, this singular vector generates the maximal ideal $\Imaxsltwoone$ of $\usltwoone$ \cite[Cor.~6.4.3]{GorInt17}.
Its image in the (untwisted) Zhu algebra is then $E^{\uu} \in \uealg{\sltwoone}$.
A simple argument, see for example \cite[Prop.~7]{RidAdm17}, now shows that the (untwisted) Zhu algebra of the simple quotient is
\begin{equation}
	\zhu[\big]{\sltwoonemm[\uu,1]} \cong \frac{\uealg{\sltwoone}}{\genby{E^{\uu}}}.
\end{equation}
An \ai\ $\usltwoone$-module is thus an $\sltwoonemm[\uu,1]$-module if and only if its top space is annihilated by $E^{\uu}$.

This condition implies that the top space of an irreducible $\sltwoonemm[\uu,1]$-module is \fdim.
Referring back to our discussion of these modules in \zcref{sec:sl21fdmods}, we obtain the classification of irreducible lower-bounded $\sltwoonemm[\uu,1]$-modules.
Recall the notation $\aiq{-}$ introduced for \ai\ quotients in \zcref{sec:sl21mm}.
\begin{theorem} \label{thm:classv=1}
	Given $\uu \in \ZZ_{>0}$, any given irreducible lower-bounded $\sltwoonemm[\uu,1]$-module is isomorphic to one and only one of the following \hwms:
	\begin{itemize}
		\item The $\aiq{\fkac{\parity}}$, with $h=0,1,\dots,\uu-2$ and $g \ne -h,h+2$.
		\item The $\aiq{\fatyp{h,-h}{\parity}}$, with $h=0,1,\dots,\uu-1$.
		\item The $\aiq{\fatyp{h,h+2}{\parity}}$, with $h=0,1,\dots,\uu-2$.
	\end{itemize}
\end{theorem}
\noindent We mention that when $\uu=2$, this classification may be independently deduced from the fact \cite{CreRel11} that $\sltwoonemm[2,1]$ is a \sce\ of the affine \svoa\ associated with $\gloneone$ (see also \zcref{sec:ex}).

The conformal weights of the top spaces of these \hwms\ are easily deduced from \eqref{eq:sugawara}:
\begin{equation} \label{eq:conf-wt-v=1}
	\Delta^{\uu,1}_{h,g} = \frac{h(h+2) - g(g-2)}{4\uu}.
\end{equation}
The result of course only depends on the highest weight, not on whether the top space is typical or atypical as an $\sltwoone$-module.
We note that these conformal weights are unbounded below as $g$ may take arbitrary values in the typical case.
However, when the top space is atypical, its conformal weight is $0$.

If $\uu=1$, then $\sltwoonemm[1,1] \cong \CC$ is the trivial \svoa\ and \zcref{thm:classv=1} correctly gives only two irreducibles: $\aiq{\fatyp{0,0}{+}}$ and $\aiq{\fatyp{0,0}{-}}$.
Assume now that $\uu>1$.
Then, \zcref{thm:classv=1} gives an uncountably infinite number of (inequivalent) irreducible $\sltwoonemm[\uu,1]$-modules.
It is also easy to prove that there exist reducible but indecomposable $\sltwoonemm[\uu,1]$-modules $\aiq{\fkac{\parity}}$ with $g=-h$ and $h+2$.
For example, $\aiq{\fkac[0,0]{+}}$ is indecomposable with a submodule isomorphic to $\aiq{\fatyp{1,-1}{-}}$ and a quotient isomorphic to the vacuum module $\aiq{\fatyp{0,0}{+}}$.
The weight category of $\sltwoonemm[\uu,1]$ is thus nonfinite and nonsemisimple.
\begin{figure}
  \begin{tikzpicture}[xscale=2.5,yscale=0.8,->,thick]
    \node[minimum width=2cm] (0l) at (0,0) {$\Vdots$};
    \node[minimum width=2cm] (0m) at (1,1) {$\Vdots$};
    \node[minimum width=2cm] (0r) at (2,0) {$\Vdots$};
    \node (1l) at (0,2) {$\kac[h,g-4\uu]{\parity}$};
    \node (1m) at (1,3) {$\kac[\uu-2-h,g-3\uu]{\nparity}$};
    \node (1r) at (2,2) {$\kac[h,g-4\uu]{\parity}$};
    \node (2l) at (0,4) {$\kac[h,g-2\uu]{\parity}$};
    \node (2m) at (1,5) {$\kac[\uu-2-h,g-\uu]{\nparity}$};
    \node (2r) at (2,4) {$\kac[h,g-2\uu]{\parity}$};
    \node (3l) at (0,6) {$\kac[h,g]{\parity}$};
    \node (3m) at (1,7) {$\kac[\uu-2-h,g+\uu]{\nparity}$};
    \node (3r) at (2,6) {$\kac[h,g]{\parity}$};
    \node (4l) at (0,8) {$\kac[h,g+2\uu]{\parity}$};
    \node (4m) at (1,9) {$\kac[\uu-2-h,g+3\uu]{\nparity}$};
    \node (4r) at (2,8) {$\kac[h,g+2\uu]{\parity}$};
    \node (5l) at (0,10) {$\kac[h,g+4\uu]{\parity}$};
    \node[minimum width=2cm] (5m) at (1,11) {$\Vdots$};
    \node (5r) at (2,10) {$\kac[h,g+4\uu]{\parity}$};
    \node[minimum width=2cm] (6l) at (0,12) {$\Vdots$};
    \node[minimum width=2cm] (6r) at (2,12) {$\Vdots$};
    \draw (6l) -- (5l);
    \draw (5l) -- (4l);
    \draw (4l) -- (3l);
    \draw (3l) -- (2l);
    \draw (2l) -- (1l);
    \draw (1l) -- (0l);
    \draw (5m) -- (4m);
    \draw (4m) -- (3m);
    \draw (3m) -- (2m);
    \draw (2m) -- (1m);
    \draw (1m) -- (0m);
    \draw (6r) -- (5r);
    \draw (5r) -- (4r);
    \draw (4r) -- (3r);
    \draw (3r) -- (2r);
    \draw (2r) -- (1r);
    \draw (1r) -- (0r);
    \draw (5m) -- (5r);
    \draw (5l) -- (4m);
    \draw (4m) -- (4r);
    \draw (4l) -- (3m);
    \draw (3m) -- (3r);
    \draw (3l) -- (2m);
    \draw (2m) -- (2r);
    \draw (2l) -- (1m);
    \draw (1m) -- (1r);
    \draw (1l) -- (0m);
  \end{tikzpicture}
  \hspace{0.05\textwidth}
  \begin{tikzpicture}[xscale=2.5,yscale=0.8,->,thick]
    \node[minimum width=2cm] (0l) at (0,0) {$\Vdots$};
    \node[minimum width=2cm] (0m) at (1,1) {$\Vdots$};
    \node[minimum width=2cm] (0r) at (2,0) {$\Vdots$};
    \node (1l) at (0,2) {$\atyp{0,2-4\uu}{\parity}$};
    \node (1m) at (1,3) {$\atyp{\uu-2,2-3\uu}{\nparity}$};
    \node (1r) at (2,2) {$\atyp{0,2-4\uu}{\parity}$};
    \node (2l) at (0,4) {$\atyp{0,2-2\uu}{\parity}$};
    \node[fill=blue!20] (2m) at (1,5) {$\atyp{\uu-1,1-\uu}{\parity}$};
    \node (2r) at (2,4) {$\atyp{0,2-2\uu}{\parity}$};
    \node[fill=green!20] (3l) at (0,6) {$\atyp{0,0}{\parity}$};
    \node[fill=red!20] (3m) at (1,7) {$\atyp{\uu-2,\uu}{\nparity}$};
    \node[fill=green!20] (3r) at (2,6) {$\atyp{0,0}{\parity}$};
    \node (4l) at (0,8) {$\atyp{0,2\uu}{\parity}$};
    \node (4m) at (1,9) {$\atyp{\uu-2,3\uu}{\nparity}$};
    \node (4r) at (2,8) {$\atyp{0,2\uu}{\parity}$};
    \node (5l) at (0,10) {$\atyp{0,4\uu}{\parity}$};
    \node[minimum width=2cm] (5m) at (1,11) {$\Vdots$};
    \node (5r) at (2,10) {$\atyp{0,4\uu}{\parity}$};
    \node[minimum width=2cm] (6l) at (0,12) {$\Vdots$};
    \node[minimum width=2cm] (6r) at (2,12) {$\Vdots$};
    \draw (6l) -- (5l);
    \draw (5l) -- (4l);
    \draw (4l) -- (3l);
    \draw (3l) -- (2l);
    \draw (2l) -- (1l);
    \draw (1l) -- (0l);
    \draw (5m) -- (4m);
    \draw (4m) -- (3m);
    \draw (3m) -- (2m);
    \draw (2m) -- (1m);
    \draw (1m) -- (0m);
    \draw (6r) -- (5r);
    \draw (5r) -- (4r);
    \draw (4r) -- (3r);
    \draw (3r) -- (2r);
    \draw (2r) -- (1r);
    \draw (1r) -- (0r);
    \draw (5m) -- (5r);
    \draw (5l) -- (4m);
    \draw (4m) -- (4r);
    \draw (4l) -- (3m);
    \draw (3m) -- (3r);
    \draw (3l) -- (2m);
    \draw (2m) -- (2r);
    \draw (2l) -- (1m);
    \draw (1m) -- (1r);
    \draw (1l) -- (0m);
  \end{tikzpicture}
  \\[5mm]
  \begin{tikzpicture}[xscale=3,yscale=0.8,->,thick]
		\node at (1,-1) {($h \ne 0, \uu-1$)};
    \node[minimum width=2cm] (0l) at (0,0) {$\Vdots$};
    \node[minimum width=2cm] (0m) at (1,1) {$\Vdots$};
    \node[minimum width=2cm] (0r) at (2,0) {$\Vdots$};
    \node (1l) at (0,2) {$\atyp{h-1,-h+1-4\uu}{\nparity}$};
    \node (1m) at (1,3) {$\atyp{\uu-1-h,-h+1-3\uu}{\parity}$};
    \node (1r) at (2,2) {$\atyp{h-1,-h+1-4\uu}{\nparity}$};
    \node (2l) at (0,4) {$\atyp{h-1,-h+1-2\uu}{\nparity}$};
    \node (2m) at (1,5) {$\atyp{\uu-1-h,-h+1-\uu}{\parity}$};
    \node (2r) at (2,4) {$\atyp{h-1,-h+1-2\uu}{\nparity}$};
    \node[fill=blue!20] (3l) at (0,6) {$\atyp{h,-h}{\parity}$};
    \node[fill=red!20] (3m) at (1,7) {$\atyp{\uu-2-h,-h+\uu}{\nparity}$};
    \node[fill=blue!20] (3r) at (2,6) {$\atyp{h,-h}{\parity}$};
    \node (4l) at (0,8) {$\atyp{h,-h+2\uu}{\parity}$};
    \node (4m) at (1,9) {$\atyp{\uu-2-h,-h+3\uu}{\nparity}$};
    \node (4r) at (2,8) {$\atyp{h,-h+2\uu}{\parity}$};
    \node (5l) at (0,10) {$\atyp{h,-h+4\uu}{\parity}$};
    \node[minimum width=2cm] (5m) at (1,11) {$\Vdots$};
    \node (5r) at (2,10) {$\atyp{h,-h+4\uu}{\parity}$};
    \node[minimum width=2cm] (6l) at (0,12) {$\Vdots$};
    \node[minimum width=2cm] (6r) at (2,12) {$\Vdots$};
    \draw (6l) -- (5l);
    \draw (5l) -- (4l);
    \draw (4l) -- (3l);
    \draw (3l) -- (2l);
    \draw (2l) -- (1l);
    \draw (1l) -- (0l);
    \draw (5m) -- (4m);
    \draw (4m) -- (3m);
    \draw (3m) -- (2m);
    \draw (2m) -- (1m);
    \draw (1m) -- (0m);
    \draw (6r) -- (5r);
    \draw (5r) -- (4r);
    \draw (4r) -- (3r);
    \draw (3r) -- (2r);
    \draw (2r) -- (1r);
    \draw (1r) -- (0r);
    \draw (5m) -- (5r);
    \draw (5l) -- (4m);
    \draw (4m) -- (4r);
    \draw (4l) -- (3m);
    \draw (3m) -- (3r);
    \draw (3l) -- (2m);
    \draw (2m) -- (2r);
    \draw (2l) -- (1m);
    \draw (1m) -- (1r);
    \draw (1l) -- (0m);
  \end{tikzpicture}
	\caption{%
	  The spectral-flow orbits of the typical and atypical irreducible \hw\ $\sltwoonemm[\uu,1]$-modules with $\uu>1$.
	  Arrows pointing south and south-east correspond to the action of the spectral-flow functors $\sltwoonesfsymb{G}$ and $\sltwoonesfsymb{(H+G)/2}$, respectively.
	  The colours indicate irreducibles whose top spaces are atypical as $\sltwoone$-modules (blue corresponds to $g=-h$ and red to $g=h+2$; green is the vacuum module).
	} \label{fig:sf-orbits-v=1}
\end{figure}

It is interesting (and useful) to analyse how these irreducible $\sltwoonemm[\uu,1]$-modules are related by twisting.
For twists by $\wrefsymb$, $\owrefsymb$ and $\sltwooneconjsymb$, this follows immediately from \zcref{prop:fdimtwists}.
In particular, the $\wrefsymb$-twist of such a module is isomorphic to the module itself.
To analyse twists by spectral flow, a preparatory \lcnamezcref{lem:specflow-hwv} will be useful.
It holds quite generally, not just for nonnegative-integer levels.
\begin{lemma} \label{lem:specflow-hwv}
	\leavevmode
	\begin{itemize}
		\item If $v$ is a \rhwv\ that is also annihilated by $E_0$ and $f^-_0$, then $\sltwoonesf{G}{v}$ is a \hwv.
		\item If $v$ is a \rhwv\ that is also annihilated by $f^+_0$ and $f^-_0$, then $\sltwoonesf{(H+G)/2}{v}$ is a \hwv.
	\end{itemize}
\end{lemma}
\begin{proof}
	It is easy to see that $\sltwoonesf{G}{v}$ is a \hwv\ if it is annihilated by $E_0$, $f^+_0$ and $f^-_1$.
	The first assertion therefore follows from the following calculations using \eqref{eq:twistedaction} and \eqref{eq:defslsf}:
	\begin{equation}
		E_0 \sltwoonesf{G}{v} = \sltwoonesf{G}{E_0 v} = 0, \quad
		f^+_0 \sltwoonesf{G}{v} = \sltwoonesf{G}{f^+_1 v} = 0, \quad
		f^-_1 \sltwoonesf{G}{v} = \sltwoonesf{G}{f^-_0 v} = 0.
	\end{equation}
	The second assertion follows similarly.
\end{proof}
\noindent One can moreover verify that $\sltwoonesfsymb{G}$ and $\sltwoonesfsymb{(H+G)/2}$ are the only (nontrivial) spectral flows that always map \rhwvs\ to \hwvs.

It follows easily from \eqref{eq:twistedaction} and \eqref{eq:defslsf} that if $v$ has $\sltwoone$-weight $(h,g)$, then $\sltwoonesf{G}{v}$ and $\sltwoonesf{(H+G)/2}{v}$ have $\sltwoone$-weights $(h,g-2\kk)$ and $(h+\kk,g-\kk)$, respectively.
Exploiting the classification of irreducible \hw\ $\sltwoone$-modules, we thereby arrive at the following useful (general) result.
\begin{proposition} \label{prop:specflow-hwv}
	Let $\aMod{M}$ be an irreducible \hw\ $\sltwoonemm$-module whose \hwv\ has $\sltwoone$-weight $(h,g)^{\parity}$, where $\parity$ denotes its parity.
	Then:
	\begin{itemize}
		\item $\sltwoonesf{G}{\aMod{M}}$ is also an irreducible \hw\ $\sltwoonemm$-module corresponding to $\sltwoone$-weight and parity
		\begin{equation}
			\begin{cases*}
				(0,2-2\tfrac\uu\vv)^{\parity} & if $h=g=0$, \\
				(h-1,-h+1-2\tfrac\uu\vv)^{\nparity} & if $g=-h$ and $h\ne0$, \\
				(h+1,h+3-2\tfrac\uu\vv)^{\nparity} & if $g=h+2$ and $h\ne-1$, \\
				(h,g-2\tfrac\uu\vv)^{\parity} & otherwise.
			\end{cases*}
		\end{equation}
		\item $\sltwoonesfsymb{(H+G)/2}\wref{\aMod{M}}$ is likewise an irreducible \hw\ $\sltwoonemm$-module with $\sltwoone$-weight and parity
		\begin{equation}
			\begin{cases*}
				(-h-1+\tfrac\uu\vv,g+1-\tfrac\uu\vv)^{\parity} & if $g=-h$, \\
				(-h-2+\tfrac\uu\vv,g-\tfrac\uu\vv)^{\nparity} & otherwise.
			\end{cases*}
		\end{equation}
	\end{itemize}
\end{proposition}
\noindent As noted above, $\wref{\aMod{M}} \cong \aMod{M}$ when the irreducible $\aMod{M}$ has a \fdim\ top space.
This \lcnamezcref{prop:specflow-hwv} therefore gives us complete information about the spectral flows of these modules and thus, in particular, of all irreducible \hw\ $\sltwoonemm[\uu,1]$-modules.

Note that twisting by spectral flow need not preserve the atypical/typical distinction of $\sltwoone$-modules.
For example, a \hw\ $\sltwoone$-module of highest weight $(h,2\uu-h)$ is \emph{typical} for $h \ne \uu-1$.
Supposing once again that $\vv=1$, $\aiq{\fkac[h,2\uu-h]{+}}$ is an irreducible \hw\ $\sltwoonemm[\uu,1]$-module whose \hwv\ has $\sltwoone$-weight $(h,2\uu-h)$.
By \zcref{prop:specflow-hwv}, its image under $\sltwoonesfsymb{G}$ is an irreducible \hw\ $\sltwoonemm[\uu,1]$-module corresponding to the \emph{atypical} $\sltwoone$-weight $(h,-h)$.
The top space of this spectral flow is thus an atypical $\sltwoone$-module.

Examples like these suggest that it will be conceptually useful to extend the notions of typicality and atypicality to weight $\usltwoone$-modules.
We thus follow \cite{SalGL105,CreRel11} and define an irreducible to be \emph{atypical} if it is isomorphic to the spectral-flow twist of a module whose top space is atypical as a $\sltwoone$-module.
Otherwise, it is \emph{typical}.
This definition also suggests a more concise notation for irreducible \hw\ $\sltwoonemm[\uu,1]$-modules, namely
\begin{equation} \label{eq:defK&A-v=1}
	\begin{aligned}
		\kac{\parity} &= \aiq{\fkac{\parity}}, \quad \text{if}\ g \ne -h, h+2 \bmod{2\uu}, \\
		\atyp{h,g}{\parity} &=
		\begin{cases*}
			\aiq{\fatyp{h,g}{\parity}}, & if $g = -h$ or $g = h+2$, \\
			\aiq{\fkac{\parity}}, & if $g = -h+2n\uu$ or $g = h+2+2n\uu$ for some $n \in \ZZ \setminus \set{0}$.
		\end{cases*}
	\end{aligned}
\end{equation}
The $\kac{\parity}$ are now always typical and the $\atyp{h,g}{\parity}$ are always atypical.

With this, we can easily compute the spectral-flow orbits of the irreducible \hw\ $\sltwoonemm[\uu,1]$-modules using \zcref{prop:specflow-hwv}.
\begin{proposition} \label{prop:v=1sf}
	Given $\uu \in \ZZ_{>1}$, the spectral-flow orbits of the irreducible lower-bounded $\sltwoonemm[\uu,1]$-modules are as depicted in \zcref{fig:sf-orbits-v=1}.
	In particular, the spectral flows of the typical irreducibles are
	\begin{equation} \label{eq:typ-v=1-sf}
		\sltwoonesf{G}{\kac{\parity}} \cong \kac[h,g-2\uu]{\parity}, \quad
		\sltwoonesf{(H+G)/2}{\kac{\parity}} \cong \kac[\uu-2-h,g-\uu]{\nparity}
	\end{equation}
	and those of the atypicals $\atyp{h,g}{\parity}$ follow the same pattern unless their top space is an atypical $\sltwoone$-module (so unless $g=-h$ or $h+2$).
	Moreover, $\sltwoonesfsymb{H}$ sends each irreducible to itself.
\end{proposition}
\begin{proof}
	Using the description of the Kac modules $\kac{\parity}$ presented in \zcref{fig:kac}, it is easy to check that a relaxed highest-weight vector $v$ of $\kac{\parity}$ (or $\atyp{h,g}{\parity}$ with $g\neq-h,h+2$), that is annihilated by $E_0$ and $f^-_0$, has $\sltwoone$-weight $(h,g-2)$. The first isomorphism then follows from applying the first part of \zcref{lem:specflow-hwv}. The second isomorphism similarly follows from the second part of \zcref{lem:specflow-hwv}.
\end{proof}

\subsection{The \fr\ classification for $\vv>1$} \label{sec:rhwms}

Instead of relying on Zhu algebras, as we did when $\vv=1$, we shall classify irreducible $\sltwoonemm$-modules by using \iqhr, following \cite{AdaWei23}.
As inverse reduction naturally constructs \fr\ modules, we start with their classification.
The \hw\ classification will be obtained subsequently in \zcref{sec:hwms}.

Consider the first the \fr\ modules of the universal \svoa\ $\usltwoone$.
Recall the irreducible \hw\ $\untwo$-module $\ntirr{\parity}$, where $j,\Delta\in\CC$ denote the $J_0$- and $L_0$-eigenvalues on the \hwv\ $\hwvecntwo{\parity}$.
By \zcref{thm:almost_irred}, $\relhwinv{\ntirr{\parity}}$ is an \ai\ lower-bounded $\usltwoone$-module, for all $j,\Delta \in \CC$ and $[\nu] \in \CC/\ZZ$.
\begin{proposition}\label{thm:relaxed_universal}
	Given $j,\Delta \in \CC$ and $[\nu] \in \CC/\ZZ$, the \fr\ $\usltwoone$-module $\relhwinv{\ntirr{\parity}}$:
	\begin{itemize}
		\item is always indecomposable with
		\begin{equation}\label{eq:identification_top_dense}
			\relhwinv{\ntirr{\parity}} \cong
			\begin{cases*}
				\aiq[\big]{\fdkac[{[j-\kk+2\nu], \kk+2-j; 2(\kk+1)\Delta}]{\parity}}, & if $\Delta \ne 0$, \\
				\aiq[\big]{\fdatyp[{[j-\kk-1+2\nu], \kk+1-j; 0}]{\nparity}}, & if $\Delta = 0$.
			\end{cases*}
		\end{equation}
		\item never has a \hwv, but when reducible has a \wthwv\ of the form
		\begin{equation}
			G^-_0 \hwvecntwo{\parity} \otimes \fc_0 \vac \otimes \ee^{\mu\hlc-\hld/2} \quad (\Delta \ne 0) \qquad \text{or} \qquad
			\hwvecntwo[j;0]{\parity} \otimes \fc_0 \vac \otimes \ee^{\mu\hlc-\hld/2} \quad (\Delta=0),
		\end{equation}
		where $\mu \in [\nu]$ satisfies
    \begin{equation} \label{eq:wthwv}
      \mu^2 - (\kk+3-j) \mu + \brac[\big]{\kk+2-j - (\kk+1)\Delta} = 0 \quad (\Delta \ne 0) \qquad \text{or} \qquad
      \mu = 1,\ k+1-j \quad (\Delta=0).
    \end{equation}
		\item is reducible if and only if
		\begin{equation}\label{eq:univ-relaxed-irred}
			\pm\sqrt{(\kk+1-j)^2 + 4(\kk+1)\Delta} \in [j-\kk-1+2\nu] \quad (\Delta \ne 0) \qquad \text{or} \qquad
      [2\nu] \ne [0], [2\kk-2j] \quad (\Delta=0).
		\end{equation}
	\end{itemize}
\end{proposition}
\begin{proof}
	We first recall from \eqref{eq:univ-top-space} that the top space of $\relhwinv{\ntirr{\parity}}$ is a dense $\sltwoone$-module spanned by the
	\begin{equation} \label{eq:top-space-vectors}
		(G^-_0)^m \hwvecntwo{\parity} \otimes \fc_0^n \vac \otimes \ee^{\mu\hlc-\hld/2},
	\end{equation}
	with $n=0,1$, $\mu \in [\nu]$ and either $m=0$, when $\Delta=0$, or $m=0,1$, otherwise.
	Using \eqref{eq:embed_N2} and \eqref{eq:confembed}, we see that these are eigenvectors of $H_0$ and $G_0$ of conformal weight $\Delta$.
	Moreover, the eigenvalue of $G_0$ is maximised when we maximise both $m$ and $n$.

	When $\Delta\ne0$, calculation shows that $\topd[\big]{\relhwinv{\ntirr{\parity}}}$ is isomorphic to the typical dense $\sltwoone$-module $\fdkac{\parity}$ with $E$ acting injectively and
	\begin{equation}
		[h] = [j-\kk+2\nu], \quad g = \kk+2-j, \quad q = 2(\kk+1)\Delta.
	\end{equation}
	For $\Delta=0$, since $m=0$, the top space is instead isomorphic to the $E$-injective atypical dense $\sltwoone$-module $\fdatyp{\nparity}$ with
	\begin{equation}
		[h] = [j-\kk-1+2\nu], \quad g = \kk+1-j.
	\end{equation}
	As this top space is indecomposable as an $\sltwoone$-module in both cases, it follows that its \ai\ Zhu induction is indecomposable as a $\usltwoone$-module.
	But, $\relhwinv{\ntirr{\parity}}$ is almost irreducible (\zcref{thm:almost_irred}), hence it is isomorphic to this induction and so is also indecomposable.

	Moreover, an \ai\ module is irreducible if and only if its top space is irreducible as a module over the Zhu algebra. Hence it remains to check when the top space of $\relhwinv{\ntirr{\parity}}$ is irreducible as an $\sltwoone$-module.
	For this, we could appeal to the irreducibility criterion for dense $\sltwoone$-modules and their atypical quotients in \zcref{cor:infdimirrclass}.
  However, we want to be more precise.

	No top space vector \eqref{eq:top-space-vectors} can be a \hwv\ because $E_0$ acts injectively.
	But, a top space vector can be a \wthwv, when $m$ and $n$ are maximised so that $e^+_0$ and $f^+_0$ annihilate it.
	The requirement then reduces to being annihilated by $F_0$.
	As explicit calculations with this mode (see \eqref{eq:embed_N2}) are tedious, we instead note that the $\sltwoone$ Casimir eigenvalue $q = 2(\kk+1)\Delta$ of a \wthwv\ is given by $\frac12 h(h-2)-\frac12 g(g-2)$.
	Substituting the $H_0$- and $G_0$-eigenvalues of \eqref{eq:top-space-vectors} then results in \eqref{eq:wthwv}.
  Solving, we arrive at \eqref{eq:univ-relaxed-irred}.
\end{proof}

\begin{theorem} \label{prop:completeness_relaxed_mod}
	Every irreducible \fr\ $\usltwoone$-module is isomorphic to $\relhwinv{\ntirr{\parity}}$ for some irreducible \hw\ $\untwo$-module $\ntirr{\parity}$, $j,\Delta \in \CC$, and some $[\nu] \in \CC/\ZZ$.
\end{theorem}
\begin{proof}
	If $\modM$ is an irreducible \fr\ $\usltwoone$-module, then its top space $\topd{\modM}$ is an irreducible dense $\sltwoone$-module isomorphic to one of the dense modules listed in \zcref{cor:infdimirrclass}.
	The latter is determined by its $H_0$-eigenvalues $[h] \in \CC/2\ZZ$, its maximal $G_0$-eigenvalue $g \in \CC$ and its eigenvalue $q \in \CC$ of the quadratic Casimir $\Cassltwoone$.
	But, it follows from \eqref{eq:identification_top_dense} that this data completely and uniquely determines $j,\Delta \in \CC$ and $[\nu] \in \CC/\ZZ$.
	Since \ai\ Zhu inductions are determined up to isomorphism by their top spaces, we only have to match parities of the eigenvalue-$g$ states to obtain the desired isomorphism $\modM \cong \relhwinv{\ntirr{\parity}}$.
\end{proof}

We turn now to the classification of irreducible \fr\ $\sltwoonemm$-modules (with $\vv>1$).
First, note that when $\ntirr{\parity}$ is one of the irreducible \hw\ $\ntwomm$-modules listed in \zcref{thm:N=2class}, hence when $j = j_{\lambda}$ and $\Delta = \Delta_{\lambda;r,s}$ as in \eqref{eq:N=2hwdata}, \zcref{thm:relaxed_universal} simplifies considerably.
For this, it is convenient to write $\ntirr{\parity} = \mtirr{\parity}$ and set
\begin{equation} \label{eq:gh}
	g_{\lambda} = 1 - \frac\uu\vv(\lambda-1), \quad h_{s,r} = s-1 - \frac{\uu}{\vv}r.
\end{equation}
We also recall the notation $\lambda_{r,s}$, which was defined in \eqref{eq:sl2hwdata}.
Finally, note that $\Delta_{\lambda;r,s}=0$ if and only if $\lambda=\lambda_{r,s}+2$ (with $s\ne0$) or $\lambda=1-r$ and $s=0$.
\begin{corollary} \label{cor:relaxed-mm}
	Assume that $\vv>1$ and let $\mtirr{\parity}$ be an irreducible \hw\ $\ntwomm$-module.
  Then, the indecomposable \fr\ $\sltwoonemm$-module $\relhwinv{\mtirr{\parity}}$ is reducible if and only if
  \begin{equation} \label{eq:nu+-}
    [\nu] =
    \begin{dcases*}
      \sqbrac[\Big]{\frac{\uu}{2\vv} (\lambda_{r,s}+2 - \lambda)},\ \sqbrac[\Big]{\frac{\uu}{2\vv} (\lambda_{\vv-r,\uu-s}+2 - \lambda)} & if $\Delta_{\lambda;r,s}\ne0$, \\
      [0],\ \sqbrac[\Big]{-\frac{\uu}{\vv}(\lambda-1)} & if $\Delta_{\lambda;r,s}=0$.
    \end{dcases*}
  \end{equation}
  Moreover, when $\relhwinv{\mtirr{\parity}}$ is reducible, it has a unique (up to scalar multiples) \wthwv\ of weight $(h,g)$, where
  \begin{equation} \label{eq:wthwv-h-g}
    g =
    \begin{dcases*}
      g_{\lambda} & if $\Delta_{\lambda;r,s}\ne0$, \\
      g_{\lambda}-1 & if $\Delta_{\lambda;r,s}=0$,
    \end{dcases*}
    \qquad
    h =
    \begin{dcases*}
      h_{s,r}+2,\ h_{\uu-s,\vv-r}+2 & if $\Delta_{\lambda;r,s}\ne0$, \\
      g_{\lambda}-1,\ -(g_{\lambda}-1)+2 & if $\Delta_{\lambda;r,s}=0$.
    \end{dcases*}
  \end{equation}
\end{corollary}
\begin{proof}
  This is straightforward substitution, except for the uniqueness claim.
  The latter follows because $r = 1,\dots,\vv-1$ implies, via an easy check, that there are two distinct cosets $[\nu] \in \CC/\ZZ$ for which $\relhwinv{\mtirr{\parity}}$ is reducible.
\end{proof}

We thus have a large collection of irreducible \fr\ $\sltwoonemm$-modules.
The next question is thus whether we have them all.
In other words, we want an analogue of \zcref{prop:completeness_relaxed_mod} for $\sltwoonemm$.
We start with the following \lcnamezcref{lem:density}.
It uses the Semikhatov embedding $\phi^{\kk}$ of \zcref{thm:IQHR}.
\begin{lemma}\label{lem:density}
	For any $v \in \untwo \otimes \fghosts$ and $n\gg 0$, we have $v\otimes \ee^{n\hlc} \in \phi^{\kk}\brac[\big]{\usltwoone}$.
\end{lemma}
\begin{proof}
  We follow the method developed in \cite[App.~A]{KawRel18}, see also \cite[Lem.~3.14]{AdaWei23}.
  For this, we introduce a bigrading that uses the eigenvalues of $\frac12 d_0 = \phi^{\kk}\brac[\big]{\frac12 (H_0+G_0)}$ and $\ntT_0+\fgT_0+\hlT_0 = \phi^{\kk}(T_0)$.
  It is clearly sufficient to prove the statement when $v$ is homogeneous with respect to this bigrading.
  Since $e^{n\hlc}$ has grade $(n,n)$, the idea now is to show that the dimensions of the grade-$(n,\Delta+n)$ subspaces of $\usltwoone$ and $\untwo \otimes \fghosts \otimes \hlat$ match for all $\Delta$ and all $n \gg 0$.

  We shall show this by analysing the following easily deduced character formulae:
  \begin{equation} \label{eq:uchars}
    \begin{aligned}
      \fch{\usltwoone}{z;q}
      &= \traceover{\usltwoone} \zz^{(H_0+G_0)/2} \qq^{T_0}
      = \prod_{i\ge1} \frac{(1+\zz\qq^i) (1+\qq^i)^2 (1+\zz^{-1}\qq^i)}{(1-\zz\qq^i) (1-\qq^i)^2 (1-\zz^{-1}\qq^i)}, \\
      \fch{\untwo \otimes \fghosts \otimes \hlat}{z;q}
      &= \traceover{\untwo \otimes \fghosts \otimes \hlat} \zz^{d_0/2} \qq^{\ntT_0+\fgT_0+\hlT_0}
      = \delta(\zz\qq) \prod_{i\ge1} \frac{(1+\qq^{i+1}) (1+\qq^i)^2 (1+\qq^{i-1})}{(1-\qq^i)^3 (1-\qq^{i+1})}.
    \end{aligned}
  \end{equation}
  (Here, $\delta(\yy) = \sum_{m \in \ZZ} \yy^m$ is the formal delta function supported at $\yy=1$.)
  More precisely, we shall demonstrate the coincidence (in an appropriate sense) of the corresponding \emph{string functions}
  \begin{equation}
    \strfun{\Mod{M}} = \oint_0 \fch{\Mod{M}}{\zz;\qq} \zz^{-n-1} \,\frac{\dd\zz}{2\pi\ii}
  \end{equation}
  as $n \to \infty$.
  These encode the dimensions of the grade-$(n,\Delta)$ subspaces with $n$ fixed.

  The string functions of $\untwo \otimes \fghosts \otimes \hlat$ are easily computed:
  \begin{equation}
    \strfun{\untwo \otimes \fghosts \otimes \hlat} = \qq^n \prod_{i\ge1} \frac{(1+\qq^{i-1}) (1+\qq^i)^2 (1+\qq^{i+1})}{(1-\qq^i)^3 (1-\qq^{i+1})}.
  \end{equation}
  Normalising them by $\qq^{-n}$ results in an $n$-independent function.
  The proof will thus be complete when we show that the $n \to \infty$ limiting string function of $\usltwoone$, upon also normalising by $\qq^{-n}$, gives the same function.

  We start the limiting analysis of $\strfun{\usltwoone}$ by noting that its character in \eqref{eq:uchars} should be expanded in the region specified by $\abs{\qq} < 1$ and $\abs{\qq} < \abs{\zz} < \abs{\qq}^{-1}$.
  It follows that we may assume that $\abs{\zz\qq} < 1$, hence that the character may be written in the form
  \begin{equation}
    \frac{1}{1-\zz\qq} \prod_{i\ge1} \frac{(1+\zz\qq^i) (1+\qq^i)^2 (1+\zz^{-1}\qq^i)}{(1-\zz\qq^{i+1}) (1-\qq^i)^2 (1-\zz^{-1}\qq^i)}
    = \sum_{\ell\ge0} \zz^{\ell} \qq^{\ell} \sum_{m\ge0} P_m(\zz) \qq^m,
  \end{equation}
  where the $P_m$ are Laurent polynomials.
  This gives the following form for the string functions:
  \begin{equation}
    \strfun{\usltwoone} = \sum_{\ell,m\ge0} \oint_0 P_m(\zz) \zz^{\ell-n-1} \,\frac{\dd\zz}{2\pi\ii} \,\qq^{\ell+m}.
  \end{equation}

  The key observation is that when $n$ is larger than the highest power of $\zz$ in $P_m$, the residue does not change upon modifying the sum over $\ell$ from nonnegative integers to all integers.
  In the $n \to \infty$ limit, we therefore have, using the standard properties of the formal delta function,
  \begin{equation}
    \begin{split}
      \lim_{n\to\infty} \qq^{-n} \strfun{\usltwoone}
      &= \lim_{n\to\infty} \qq^{-n} \oint_0 \sum_{\ell \in \ZZ} \zz^{\ell} \qq^{\ell} \sum_{m\ge0} P_m(\zz) \qq^m \, \zz^{-n-1} \,\frac{\dd\zz}{2\pi\ii} \\
      &= \lim_{n\to\infty} \oint_0 \delta(\zz\qq) (\zz\qq)^{-n} \zz^{-1} \prod_{i\ge1} \frac{(1+\zz\qq^i) (1+\qq^i)^2 (1+\zz^{-1}\qq^i)}{(1-\zz\qq^{i+1}) (1-\qq^i)^2 (1-\zz^{-1}\qq^i)} \,\frac{\dd\zz}{2\pi\ii} \\
      &= \prod_{i\ge1} \frac{(1+\qq^{i-1}) (1+\qq^i)^2 (1+\qq^{i+1})}{(1-\qq^i)^3 (1-\qq^{i+1})} \oint_0 \delta(\zz\qq) \zz^{-1} \,\frac{\dd\zz}{2\pi\ii} \\
      &= \qq^{-n} \strfun{\untwo \otimes \fghosts \otimes \hlat}.
    \end{split}
  \end{equation}
  This completes the proof.
\end{proof}

\begin{theorem}\label{prop:completeness_relaxed_mod_simple}
	For $\vv>1$, every irreducible \fr\ $\sltwoonemm$-module is isomorphic to $\relhwinv{\mtirr{\parity}}$ for some irreducible \hw\ $\ntwomm$-module $\mtirr{\parity}$ and some $[\nu] \in \CC/\ZZ$.
\end{theorem}
\begin{proof}
	The proof follows that of \cite[Thm.~3.15]{AdaWei23}.
	Let $\modM$ be an irreducible \fr\ $\sltwoonemm$-module.
  It is also an irreducible \fr\ $\usltwoone$-module and so, by \zcref{prop:completeness_relaxed_mod}, it is isomorphic to $\relhwinv{\ntirr{\parity}}$ for an appropriate choice of $j$, $\Delta$, $[\nu]$ and $\parity$.
	It remains to show that $\relhwinv{\ntirr{\parity}}$ is also an $\sltwoonemm$-module, equivalently that $\ntirr{\parity}$ is isomorphic to an irreducible $\ntwomm$-module $\mtirr{\parity}$.

	Assume that this is not the case.
  We will then show that $\relhwinv{\ntirr{\parity}}$ is not an $\sltwoonemm$-module.
	If $\ntirr{\parity}$ is not a $\ntwomm$-module, then it is not annihilated by the maximal ideal $\Imaxntwo$ of $\untwo$.
  In particular, $\Imaxntwo$ cannot annihilate the generating \hwv\ $\hwvecntwo{\parity}$.

	There therefore exists $\chi\in\Imaxntwo$ such that $\chi_m\hwvecntwo{\parity}\ne0$ for some $m \in \ZZ$.
  Moreover, we may take $m$ to be maximal with this property.
	By \zcref{lem:density}, there also exists $n$ such that $\chi \otimes \vac \otimes \ee^{n\hlc}$ belongs to $\usltwoone \subset \untwo \otimes \fghosts \otimes \hlat$.
	We claim that $\chi \otimes \vac \otimes \ee^{n\hlc}$ in fact belongs to the maximal ideal $\Imaxsltwoone$ of $\usltwoone$.
  For otherwise, there would exist $U$ in the mode algebra of $\usltwoone$ such that
  \begin{equation}
    U (\chi \otimes \vac \otimes \ee^{n\hlc}) = \vac_{\usltwoone} = \vac_{\untwo} \otimes \vac_{\fghosts} \otimes \vac_{\hlat},
  \end{equation}
	which contradicts $\chi\in\Imaxntwo$.

	Finally, we use the maximality of $m$ to show that the action of $\chi \otimes \vac \otimes \ee^{n\hlc} \in \Imaxsltwoone$ on $\relhwinv{\ntirr{\parity}}$ is nonzero:
	\begin{equation}
		\begin{split}
      (\chi \otimes \vac \otimes \ee^{n\hlc})_m \brac[\big]{\hwvecntwo{\parity} \otimes \vac \otimes \ee^{\nu\hlc-\hld/2}}
      &= \chi_m \hwvecntwo{\parity} \otimes \vac \otimes \ee^{n\hlc}_0 \ee^{\nu\hlc-\hld/2} \\
      &= \chi_m \hwvecntwo{\parity} \otimes \vac \otimes \ee^{(\nu+n)\hlc-\hld/2}
      \ne 0.
    \end{split}
	\end{equation}
	The maximal ideal $\Imaxsltwoone$ therefore does not annihilate $\relhwinv{\ntirr{\parity}}$ and so $\relhwinv{\ntirr{\parity}}$ is not an $\sltwoonemm$-module.
\end{proof}

Referring back to \zcref{thm:relaxed_universal}, we now identify the irreducible \fr\ $\sltwoonemm$-modules in terms of their top spaces.
Recall the notation of \eqref{eq:gh} and note that all cosets in the following \lcnamezcref{cor:identifying_relaxed_mod_simple} belong to $\CC/2\ZZ$.
\begin{theorem} \label{cor:identifying_relaxed_mod_simple}
	For $\vv>1$, the following is a complete list of irreducible \fr\ $\sltwoonemm$-modules:
	\begin{enumerate}
		\item\label{it:fr1} For each $r=1,\dots,\vv-1$, $s=1,\dots,\uu-1$ and $\lambda \notin [\lambda_{r,s}], [\lambda_{\vv-r,\uu-s}]$, choose $[h] \ne [h_{s,r}], [h_{\uu-s,\vv-r}]$ and set $g=g_{\lambda}$ and $q = \frac{2\uu}{\vv} \Delta_{\lambda;r,s}$.
		Then, $\aiq{\fdkac{\parity}}$ is an irreducible \fr\ $\sltwoonemm$-module.
		Moreover, the module obtained from $r$, $s$, $\lambda$ and $[h]$ is isomorphic to that obtained from $\vv-r$, $\uu-s$, $\lambda$ and $[h]$.
		\item\label{it:fr2} For each $r=1,\dots,\vv-1$, $s=1,\dots,\uu-1$ and $\lambda \in [\lambda_{r,s}]$ with $\lambda \ne \lambda_{r,s}+2$, take $[h]$, $g$ and $q$ as in \ref{it:fr1}.
		Then, $\aiq{\fdkac{\parity}}$ is an irreducible \fr\ $\sltwoonemm$-module.
		\item\label{it:fr3} For each $r=1,\dots,\vv-1$ and $\lambda = r-1, r-3, \dots, 3-r$, choose $[h] \ne [1+\frac\uu\vv r], [1-\frac\uu\vv r]$ and take $g$ and $q$ as in \ref{it:fr1} (but with $s=0$).
		Then, $\aiq{\fdkac{\parity}}$ is likewise an irreducible \fr\ $\sltwoonemm$-module.
		\item\label{it:fr4} For each $r=1,\dots,\vv-1$ and $s=1,\dots,\uu-1$, take $g = h_{s,r}+1$ and choose $[h] \ne [g], [-g]$.
		Then, $\aiq{\fdatyp{\parity}}$ is an irreducible \fr\ $\sltwoonemm$-module.
		\item\label{it:fr5} Finally, for each $r=1,\dots,\vv-1$, take $g = \frac{\uu}{\vv} r$ and choose $[h] \ne [g], [-g]$.
		Then, $\aiq{\fdatyp{\parity}}$ is an irreducible \fr\ $\sltwoonemm$-module.
	\end{enumerate}
  The only isomorphisms between these modules are as in \ref{it:fr1} above.
\end{theorem}
\begin{proof}
	We only detail the first case, which corresponds to choosing the irreducible $\ntwomm$-module $\mtirr{\parity}$ to be typical: $\mtirr{\parity} = \ntrhw{\parity}$ with $\lambda \notin [\lambda_{r,s}], [\lambda_{\vv-r,\uu-s}]$.
	As noted in \zcref{sec:N=2}, the conformal weight $\Delta = \Delta_{\lambda;r,s}$ of such a module is nonzero, so \eqref{eq:N=2hwdata} and \zcref{thm:relaxed_universal} identify its images under the inverse reduction functors (parameterised by $[\nu] \in \CC/\ZZ$) as the \frms\ $\relhwinv{\ntrhw{\parity}} \cong \aiq{\fdkac{\parity}}$ with $[h] = \sqbrac[\big]{\tfrac{\uu}{\vv}(\lambda-1)+2\nu+1}$, while $g$ and $q$ are as stated.
	Moreover, these are $\sltwoonemm$-modules by \zcref{thm:simple_embedding}.
	Finally, \zcref{cor:relaxed-mm} guarantees that these modules are irreducible as long as we avoid the two specific cosets given for $[h]$.

	The remaining cases correspond to $\mtirr{\parity} = \ntihw{\parity}$ with $\lambda \in [\lambda_{r,s}]$ but $\lambda \ne \lambda_{r,s}+2$, $\mtirr{\parity} = \ntihw[\lambda;r,0]{\parity}$, with $\lambda \ne 1-r$, $\mtirr{\parity} = \ntihw[\lambda_{r,s}+2;r,s]{\parity}$ and $\mtirr{\parity} = \ntihw[1-r;r,0]{\parity}$, respectively.
	For each, the analysis is very similar, noting that the last two correspond to $\Delta = 0$ in \zcref{thm:relaxed_universal}.
\end{proof}

To study the action of spectral flow, we define a \emph{semi-\hwv} to be a \rhwv\ that is annihilated by $e^+_0$ and $f^+_0$.
In particular, a \hwv\ is also a semi-\hwv.
Moreover, a weight vector is semi-\hw\ if and only if it is annihilated by $e^+_0$, $f^+_0$, $e^-_1$ and $f^-_1$.
The analogue of \zcref{lem:specflow-hwv} for semi-\hwvs\ is then as follows.
\begin{lemma} \label{lem:specflow-shwv}
  If $v$ is a \rhwv\ that is also annihilated by $e^-_0$ and $f^-_0$, then $\sltwoonesf{G}{v}$ is a semi-\hwv.
\end{lemma}
\noindent Again, this is the only (nontrivial) spectral flow that always maps a \rhwv\ to a semi-\hwv.

With this, we can explore the spectral-flow orbits of the \fr\ irreducibles.
As in \zcref{sec:classv=1}, we find it useful to adopt the convention that an irreducible $\sltwoonemm$-module is atypical if at least one of its spectral flows has an atypical top space, as an $\sltwoone$-module.
Otherwise, the irreducible $\sltwoonemm$-module is typical.
This matches the convention used for (a)typicality of irreducible $\ntwomm$-modules in \zcref{sec:N=2}.

Inspired by this, we make the following definitions, generalising those of \eqref{eq:defK&A-v=1} for $\vv=1$.
Given $r=1,\dots,\vv-1$ and $s=1,\dots,\uu-1$, let
\begin{equation} \label{eq:defK&A}
  \begin{aligned}
    \dkac{\parity} &= \aiq{\fdkac[{[h]},g_{\lambda};q]{\parity}}, \quad \text{when}\ \lambda \notin [\lambda_{r,s}], [\lambda_{\vv-r,\uu-s}]\ \text{and}\ [h] \ne [h_{s,r}], [h_{\uu-s,\vv-r}], \\
    \datyp{\parity} &=
    \begin{cases*}
      \aiq{\fdkac[{[h]},g_{\lambda};q]{\parity}}, & when $\lambda = \lambda_{r,s}+2+n$, $n \in 2\ZZ \setminus \set{0}$, and $[h] \ne [h_{s,r}], [h_{\uu-s,\vv-r}]$, \\
      \aiq{\fdatyp[{[h],g_{\lambda}-1;0}]{\parity}}, & when $\lambda = \lambda_{r,s}+2$, so $n=0$, and $[h] \ne [g_{\lambda}-1], [1-g_{\lambda}]$,
    \end{cases*} \\
    \datyp[{[h],n;r,0}]{\parity} &=
    \begin{cases*}
      \aiq{\fdkac[{[h]},g_{\lambda};q]{\parity}}, & when $\lambda = r+1+n$, $n \in \set{-2,-4,\dots,-2(r-1)}$, and $[h] \ne [h_{0,r}], [h_{\uu,\vv-r}]$, \\
      \aiq{\fdatyp[{[h],g_{\lambda}-1;0}]{\parity}}, & when $\lambda = 1-r$, so $n=-2r$, and $[h] \ne [g_{\lambda}-1], [1-g_{\lambda}]$.
    \end{cases*}
  \end{aligned}
\end{equation}
Here, $g_{\lambda}$ and $q=2\frac\uu\vv\Delta_{\lambda;r,s}$ were given in \eqref{eq:N=2hwdata} and \eqref{eq:gh} (taking $s=0$ in the second atypical definition).
The typical definition above corresponds to \ref{it:fr1} in \zcref{cor:identifying_relaxed_mod_simple}, the first atypical definition to \ref{it:fr2} and \ref{it:fr4}, while the second atypical definition corresponds to \ref{it:fr3} and \ref{it:fr5}.

\begin{figure}
  \begin{tikzpicture}[xscale=2.5,yscale=0.8,->,thick]
    \node[minimum width=2cm] (0) at (0,0) {$\Vdots$};
    \node (1) at (0,2) {$\dkac[{[h],\lambda+4;r,s}]{\parity}$};
    \node (2) at (0,4) {$\dkac[{[h],\lambda+2;r,s}]{\parity}$};
    \node (3) at (0,6) {$\dkac[{[h],\lambda;r,s}]{\parity}$};
    \node (4) at (0,8) {$\dkac[{[h],\lambda-2;r,s}]{\parity}$};
    \node (5) at (0,10) {$\dkac[{[h],\lambda-4;r,s}]{\parity}$};
    \node[minimum width=2cm] (6) at (0,12) {$\Vdots$};
    \draw (6) -- (5);
    \draw (5) -- (4);
    \draw (4) -- (3);
    \draw (3) -- (2);
    \draw (2) -- (1);
    \draw (1) -- (0);
    \begin{scope}[shift={(1.5,-1)}]
      \node[minimum width=2cm] (0) at (0,0) {$\Vdots$};
      \node (1) at (0,2) {$\datyp[{[h+1],4;r,s+1}]{\nparity}$};
      \node (2) at (0,4) {$\datyp[{[h+1],2;r,s+1}]{\nparity}$};
      \node[fill=violet!20] (3) at (0,6) {$\datyp[{[h],0;r,s+1}]{\parity}$};
      \node (4) at (0,8) {$\datyp[{[h],-2;r,s}]{\parity}$};
      \node (5) at (0,10) {$\datyp[{[h],-4;r,s}]{\parity}$};
      \node (6) at (0,12) {$\datyp[{[h],-6;r,s}]{\parity}$};
      \node[minimum width=2cm] (7) at (0,14) {$\Vdots$};
      \draw (7) -- (6);
      \draw (6) -- (5);
      \draw (5) -- (4);
      \draw (4) -- (3);
      \draw (3) -- (2);
      \draw (2) -- (1);
      \draw (1) -- (0);
      \node at (0,-1) {($s \ne \uu-1$)};
    \end{scope}
    \begin{scope}[shift={(3,-4)}]
			\node[minimum width=2cm] (0) at (0,0) {$\Vdots$};
	    \node (1) at (0,2) {$\datyp[{[h],2;r,1}]{\parity}$};
	    \node[fill=violet!20] (2) at (0,4) {$\datyp[{[h+1],0;r,1}]{\nparity}$};
	    \node (3) at (0,6) {$\datyp[{[h+1],-2;r,0}]{\nparity}$};
	    \node (4) at (0,8) {$\datyp[{[h+1],-4;r,0}]{\nparity}$};
			\node[minimum width=2cm] (5) at (0,10) {$\Vdots$};
	    \node (6) at (0,12) {$\datyp[{[h+1],-2(r-1);r,0}]{\nparity}$};
	    \node[fill=violet!20] (7) at (0,14) {$\datyp[{[h],-2r;r,0}]{\parity}$};
	    \node (8) at (0,16) {$\datyp[{[h],-2;\vv-r,\uu-1}]{\parity}$};
	    \node (9) at (0,18) {$\datyp[{[h],-4;\vv-r,\uu-1}]{\parity}$};
	    \node[minimum width=2cm] (10) at (0,20) {$\Vdots$};
	    \draw (10) -- (9);
	    \draw (9) -- (8);
	    \draw (8) -- (7);
	    \draw (7) -- (6);
	    \draw (6) -- (5);
	    \draw (5) -- (4);
	    \draw (4) -- (3);
	    \draw (3) -- (2);
	    \draw (2) -- (1);
	    \draw (1) -- (0);
		\end{scope}
    \begin{scope}[shift={(4.5,-2)}]
			\node[minimum width=2cm] (0) at (0,0) {$\Vdots$};
	    \node (1) at (0,2) {$\datyp[{[h],-2(\vv-r-1);\vv-r,0}]{\parity}$};
	    \node[fill=violet!20] (2) at (0,4) {$\datyp[{[h+1],-2(\vv-r);\vv-r,0}]{\nparity}$};
	    \node (3) at (0,6) {$\datyp[{[h+1],-2;r,0}]{\nparity}$};
			\node[minimum width=2cm] (4) at (0,8) {$\Vdots$};
	    \node (5) at (0,10) {$\datyp[{[h+1],-2(r-1);r,0}]{\nparity}$};
	    \node[fill=violet!20] (6) at (0,12) {$\datyp[{[h],-2r;r,0}]{\parity}$};
	    \node (7) at (0,14) {$\datyp[{[h],-2;\vv-r,0}]{\parity}$};
	    \node[minimum width=2cm] (8) at (0,16) {$\Vdots$};
	    \draw (8) -- (7);
	    \draw (7) -- (6);
	    \draw (6) -- (5);
	    \draw (5) -- (4);
	    \draw (4) -- (3);
	    \draw (3) -- (2);
	    \draw (2) -- (1);
	    \draw (1) -- (0);
      \draw [rounded corners=2mm] (0) -- (0,-1) -- (0.75,-1) -- (0.75,17) -- (0,17) -- (8);
      \node at (0,-2) {($\uu=1$)};
		\end{scope}
  \end{tikzpicture}
	\caption{%
	  The orbits under $\sltwoonesfsymb{G}$ of the (a)typical \fr\ $\sltwoonemm[\uu,1]$-modules with $\vv>1$ (other spectral flows immediately lead to irreducibles that are not lower bounded).
	  Colour indicates an atypical top space (and so the corresponding $\ntwomm$-module has a $1$-dimensional top space).
	} \label{fig:sf-orbits-fr}
\end{figure}

We emphasise the case $\uu=1$ as it is distinguished by having no irreducible \fr\ $\sltwoonemm$-modules of types \ref{it:fr1}, \ref{it:fr2} and \ref{it:fr4} (in the list of \zcref{cor:identifying_relaxed_mod_simple}).
A complete list is therefore instead obtained by choosing $r=1,\dots,\vv-1$, then taking the $\datyp[{[h],n;r,0}]{\parity}$, with $[h] \ne [1\pm\frac{r}{\vv}]$ and $n = -2,-4,\dots,-2(r-1)$, and the $\datyp[{[h],-2r;r,0}]{\parity}$, with $[h] \ne [\pm\frac{r}{\vv}]$.
These are all mutually inequivalent.

With this, the spectral-flow orbits are as follows.
\begin{proposition} \label{prop:v>1-fr-sf}
  For $\vv>1$, the spectral-flow orbits of the irreducible \fr\ $\sltwoonemm$-modules are as depicted in \zcref{fig:sf-orbits-fr}.
  In particular, the spectral flows of the typical irreducibles include
  \begin{equation}
    \sltwoonesf{G}{\dkac{\parity}} \cong \dkac[{[h],\lambda+2;r,s}]{\parity},
  \end{equation}
  and those of the atypicals $\datyp{\parity}$ follow the same pattern unless the top space of the source or target is an atypical $\sltwoone$-module (so unless $n=-2$, $n=0$ and $s\ne0$, or $n=-2r$ and $s=0$).
  Moreover, flows $\sltwoonesfsymb{\xi}$ with $\xi \in \cwlat$ not proportional to $G$ result in irreducibles that are not lower bounded.
\end{proposition}

\subsection{The \hw\ classification for $\vv>1$} \label{sec:hwms}

We next analyse the irreducible \hw\ $\sltwoonemm$-modules, again for $\vv>1$, that arise as submodules of the reducible relaxed modules $\relhwinv{\mtirr{\parity}}$.
Here, as above, $\mtirr{\parity}$ denotes one of the irreducible \hw\ $\ntwomm$-modules introduced in \zcref{sec:N=2}.
By \zcref{cor:relaxed-mm}, $\relhwinv{\mtirr{\parity}}$ is reducible for precisely two cosets $[\nu] \in \CC/\ZZ$.

\begin{proposition}\label{prop:wthwm_classification}
	Assume that $\vv>1$ and let $\mtirr{\parity}$ denote an irreducible \hw\ $\ntwomm$-module.
	Then, the reducible \fr\ $\sltwoonemm$-module $\relhwinv{\mtirr{\parity}}$ has an irreducible \wthw\ submodule with an \infdim\ top space.
  Moreover, this submodule is isomorphic to:
	\begin{itemize}
		\item $\aiq[\big]{\wref{\fiatyp{-(g_{\lambda}-1),g_{\lambda}-1}{\nparity}}}$ or $\aiq[\big]{\wref{\fiatyp{(g_{\lambda}-1)-2,g_{\lambda}-1}{\nparity}}}$, if $\mtirr{\parity} \simeq \ntihw[1-r;r,0]{\parity}$ or $\mtirr{\parity} \simeq \ntihw[\lambda_{r,s}+2;r,s]{\parity}$ with $s>0$.
		\item $\aiq[\big]{\wref{\fikac[h_{s,r},g_{\lambda}]{\parity}}}$ or $\aiq[\big]{\wref{\fikac[h_{\uu-s,\vv-r},g_{\lambda}]{\parity}}}$, otherwise.
	\end{itemize}
\end{proposition}
\begin{proof}
  By \zcref{cor:relaxed-mm}, $\relhwinv{\mtirr{\parity}}$ has a \wthwv\ of weight $(h_{s,r}+2, g_{\lambda})$ or $(h_{\uu-s,\vv-r}+2, g_{\lambda})$, if $\Delta_{\lambda;r,s} \ne 0$, and $(-(g_{\lambda}-1)+2,g_{\lambda}-1)$ or $(g_{\lambda}-1,g_{\lambda}-1)$, if $\Delta_{\lambda;r,s} = 0$.
  Since $\wrefsymb$ negates $H_0$-eigenvalues and preserves $G_0$-eigenvalues, we obtain the weights of the \hwms\ in the statement by noticing that $-(h_{s,r}+2) = h_{\uu-s,\vv-r}$.
  It is easy to check that these $H_0$-eigenvalues are never a nonnegative integer (in fact, never an integer), so the corresponding \hw\ $\sltwoone$-submodule is \infdim\ and irreducible, by \zcref{prop:infdimloewy}.
  We thus only need to prove that the \wthwv\ generates an irreducible submodule.
  But, this is immediate from \zcref{thm:almost_irred} because a submodule of an \ai\ module is irreducible if and only if the submodule's top space is irreducible.
\end{proof}

\begin{theorem}\label{thm:completeness_hw_infdim}
	For $\vv>1$, every irreducible \wthw\ $\sltwoonemm$-module, with an \infdim\ top space, can be realised as a submodule of some reducible \fr\ $\sltwoonemm$-module $\relhwinv{\mtirr{\parity}}$ and every irreducible \hw\ $\sltwoonemm$-module, with an \infdim\ top space, can be realised as a quotient of some $\relhwinv{\mtirr{\parity}}$.
\end{theorem}
\begin{proof}
	Let $\aMod{M}$ be an irreducible \wthw\ $\sltwoonemm$-module with an \infdim\ top space.
  Its top space is thus an \infdim\ irreducible \wthw\ $\sltwoone$-module, hence $\topd{\aMod{M}}$ is isomorphic to one of the irreducible \wthw\ $\sltwoone$-modules listed in \zcref{cor:infdimirrclass}.
  Noting that $E$ acts injectively on $\topd{\aMod{M}}$, we may localise to construct a reducible dense $\sltwoone$-module $\Mod{R}$ that contains $\topd{\aMod{M}}$ as a submodule.
  Because $E$ acts bijectively on $\Mod{R}$, comparing weights and multiplicities proves (see also \eqref{ses:reducible_atypical_dense} and \eqref{ses:reducible_doubly_atypical_dense}) that $\Mod{R}$ is isomorphic to the top space of some reducible \fr\ $\sltwoonemm$-module $\relhwinv{\ntirr{\parity}}$.

  In fact, $\topd{\aMod{M}}$ is a module for the Zhu algebra of $\sltwoonemm$, hence it follows from the argument of \cite[Thm.~5.3]{KawRel19} that $\Mod{R}$ is also a Zhu-module (this uses the well known fact that $\uealg{\sltwoone}$ is noetherian).
  The \ai\ quotient of its Zhu-induction is therefore an $\sltwoonemm$-module \cite{DeSFin05}.
  The proof of \zcref{prop:completeness_relaxed_mod_simple} shows that $\relhwinv{\ntirr{\parity}}$, despite its reducibility, is a $\sltwoonemm$-module only if $\ntirr{\parity}$ is a $\ntwomm$-module.
  We therefore have $\ntirr{\parity} \simeq \mtirr{\parity}$, for some irreducible $\ntwomm$-module $\mtirr{\parity}$.

  It only remains to show that $\aMod{M}$ is a submodule of $\relhwinv{\mtirr{\parity}}$.
  But, this is easy: $\relhwinv{\mtirr{\parity}}$ has a submodule that is generated by $\topd{\aMod{M}}$ and this submodule must be irreducible because $\topd{\aMod{M}}$ is irreducible and $\relhwinv[\nu_\pm]{\mtirr{\parity}}$ is almost irreducible.
  This submodule is thus isomorphic to $\aMod{M}$.

	The proof for \infdim\ irreducible \hwms\ now starts by observing that the quotient module $\aMod{Q} = \relhwinv{\mtirr{\parity}} \big/ \aMod{M}$ has a \hwv\ in its top space.
  By using the almost-irreducibility of $\relhwinv{\mtirr{\parity}}$, see the proof of \cite[Prop.~3.16]{AdaWei23} for details, we see that this vector actually generates $\aMod{Q}$.
  The corresponding irreducible \hwm\ is thus a quotient of $\aMod{Q}$, hence it is also a quotient of $\relhwinv[\nu_\pm]{\mtirr{\parity}}$.
  Given that all \infdim\ irreducible \wthwms\ arise as submodules, it is now easy to see directly that all \infdim\ irreducible \hwms\ arise as quotients.
  (Alternatively, one can show the equivalence by composing $\wrefsymb$ with the usual duality functor.)
\end{proof}

\zcref{thm:completeness_hw_infdim} implies that, when $\vv>1$, the only irreducible \wthw\ $\sltwoonemm$-modules with \infdim\ top spaces are those appearing in \zcref{prop:wthwm_classification} and their $\wrefsymb$-twists are the only irreducible \hw\ $\sltwoonemm$-modules with \infdim\ top spaces.

Our final remaining task is to classify the irreducible \hw\ $\sltwoonemm$-modules with \fdim\ top spaces.
Our strategy will apply spectral flow to the irreducible \hw\ $\sltwoonemm$-modules with \infdim\ top spaces.
For this purpose, we also establish the following result.
\begin{lemma} \label{lem:inv-specflow-hwv}
	Suppose that $v$ is a \hwv.
  Then:
  \begin{itemize}
    \item If $e^+_{-1} v=0$, then $\sltwoonesf{-(H+G)/2}{v}$ is a \wthwv.
    \item Otherwise, $\sltwoonesf{-(H+G)/2}{e^+_{-1}v}$ is a \wthwv.
  \end{itemize}
\end{lemma}
\begin{proof}
	First, note that $\sltwoonesf{-(H+G)/2}{v}$ is a \rhwv\ that is annihilated by $F_0$, $f^+_0$ and $f^-_0$.
  Since $e^+_0\sltwoonesf{-(H+G)/2}{v}=\sltwoonesf{-(H+G)/2}{e^+_{-1}v}$, it follows that $\sltwoonesf{-(H+G)/2}{v}$ is a \wthwv\ if $e^+_{-1}v=0$.
	Otherwise, $\sltwoonesf{-(H+G)/2}{e^+_{-1}v}$ is still a \rhwv\ annihilated by $F_0$ and $f^+_0$, but now $e^+_0\sltwoonesf{-(H+G)/2}{e^+_{-1}v}=0$ since $(e^+_{-1})^2=0$.
\end{proof}

\begin{proposition}\label{thm:completeness_hw_finitedim}
	For $\vv>1$, every irreducible \hw\ $\sltwoonemm$-module, with a \fdim\ top space, can be realised as a spectral flow of a \wthw\ $\sltwoonemm$-module with an \infdim\ top space.
\end{proposition}
\begin{proof}
	Assume that $\modM$ is an irreducible \hw\ $\sltwoonemm$-module with a \fdim\ top space.
  Its top space is therefore isomorphic to one of the irreducible \fdim\ $\sltwoone$-modules of \zcref{prop:fdimirrclass}.
	In particular, the $H_0$-eigenvalue $h$ of the \hwv\ $v$ that generates $\modM$ is a non-negative integer: $h\in\NN$.

	By \zcref{lem:inv-specflow-hwv}, the spectrally flowed module $\sltwoonesf{-(H+G)/2}{\modM}$ is a \wthwm\ generated by $\sltwoonesf{-(H+G)/2}{v}$ or $\sltwoonesf{-(H+G)/2}{e^+_{-1}v}$, according to whether the latter is $0$ or not.
  Moreover, we have, by \eqref{eq:defslsf},
	\begin{equation}
		H_0\sltwoonesf{-(H+G)/2}{v}=(h-\kk) \sltwoonesf{-(H+G)/2}{v}
		\quad\text{and}\quad
		H_0\sltwoonesf{-(H+G)/2}{e^+_{-1}v}= (h+1-\kk)\sltwoonesf{-(H+G)/2}{e^+_{-1}v}.
	\end{equation}
	Since $h-\kk\notin\ZZ$, $\sltwoonesf{-(H+G)/2}{\modM}$ is in both cases a \wthw\ $\sltwoonemm$-module with an \infdim\ top space.
\end{proof}

We have already classified the irreducible \hw\ $\sltwoonemm$-modules with \infdim\ top spaces (\zcref{prop:wthwm_classification,thm:completeness_hw_infdim}).
The proof of \zcref{thm:completeness_hw_finitedim} shows that $\sltwoonesfsymb{-(H+G)/2}$ takes irreducible \hwms\ with \fdim\ top spaces to irreducible \wthwms\ with \infdim\ top spaces.
The action of $\sltwoonesfsymb{(H+G)/2}$ thus allows us to complete the \fdim\ classification: we simply apply it to each of the modules of \zcref{prop:wthwm_classification} and check if the $H_0$-eigenvalue of the \hwv\ is a nonnegative integer.
For this, we record the converse of \zcref{lem:inv-specflow-hwv} (which also serves as a generalisation of \zcref{lem:specflow-hwv}).
The proof is very similar and will be omitted.
\begin{lemma} \label{lem:conv-specflow-hwv}
  Suppose that $w$ is a \wthwv.
  Then:
  \begin{itemize}
    \item If $f^-_0 w=0$, then $\sltwoonesf{(H+G)/2}{w}$ is a \hwv.
    \item Otherwise, $\sltwoonesf{(H+G)/2}{f^-_0 w}$ is a \hwv.
  \end{itemize}
  Moreover, if $w$ generates an irreducible module, then $f^-_0 w = 0$ if and only if the weight $(h,g)$ of $w$ satisfies $g=h$.
\end{lemma}

\begin{theorem} \label{thm:class-hw-irreps}
	For $\vv>1$, the irreducible \hw\ $\sltwoonemm$-modules with \infdim\ top spaces are precisely the following:
	\begin{enumerate}
		\item\label{hw1} The $\aiq[\big]{{\fikac[h,g]{\parity}}}$ with $h=h_{s,r}$ and $g=g_\lambda$, where $r=1,\dots,\vv-1$, $s=1,\dots,\uu-1$ and $\lambda\notin[\lambda_{r,s}],[\lambda_{\vv-r,\uu-s}]$.
		\item\label{hw2} The $\aiq[\big]{{\fikac[h,g]{\parity}}}$ with $h = h_{s,r}$ or $h_{\uu-s,\vv-r}$ and $g=g_\lambda$, where $r=1,\dots,\vv-1$, $s=1,\dots,\uu-1$ and $\lambda\in[\lambda_{r,s}]$ but $\lambda\neq\lambda_{r,s}+2$.
		\item\label{hw3} The $\aiq[\big]{{\fikac[h,g]{\parity}}}$ with $h = h_{0,r}$ or $h_{\uu,\vv-r}$ and $g=g_\lambda$, where $r=1,\dots,\vv-1$ and $\lambda=r-1,r-3,\dots, 3-r$.
		\item\label{hw4} The $\aiq[\big]{{\fiatyp{h,g}{\parity}}}$ with $h=-g$ or $g-2$ and $g=g_{\lambda}-1$, where $r=1,\dots,\vv-1$, $s=1,\dots,\uu-1$ and $\lambda=\lambda_{r,s}+2$.
		\item\label{hw5} The $\aiq[\big]{{\fiatyp{h,g}{\parity}}}$ with $h=-g$ or $g-2$ and $g=g_{\lambda}-1$, where $r=1,\dots,\vv-1$ and $\lambda=1-r$.
	\end{enumerate}
	The irreducible \hw\ $\sltwoonemm$-modules with \fdim\ top spaces are the following:
	\begin{enumerate}[label=(\textnormal{\roman*}),align=left]
		\item\label{hwfd1} The $\aiq[\big]{{\fkac[s-1,g]{\parity}}}$ with $g = g_{\lambda+1}$, where $s=1,\dots,\uu-1$ and $\lambda\notin[\lambda_{1,s}],[\lambda_{\vv-1,\uu-s}]$.
		\item\label{hwfd2}
    \begin{enumerate}
      \item\label{hwfd2a} The $\aiq[\big]{{\fkac[s-1,g]{\parity}}}$ with $g = g_{\lambda+1}$, where $s=1,\dots,\uu-1$ and $\lambda\in[\lambda_{1,s}]$ but $\lambda\ne\lambda_{1,s}, \lambda_{1,s}+2$.
      \item The $\aiq[\big]{{\fatyp{s-1,s+1}{\parity}}}$, where $s=1,\dots,\uu-1$ (this is \ref{hwfd2a} with $\lambda=\lambda_{1,s}$).
      \item\label{hwfd2c} The $\aiq[\big]{{\fkac[s-1,g]{\parity}}}$ with $g = g_{\lambda+1}$, where $s=1,\dots,\uu-1$ and $\lambda\in[\lambda_{\vv-1,\uu-s}]$ but $\lambda\ne\lambda_{\vv-1,\uu-s}+2$.
    \end{enumerate}
		\item\label{hwfd3} The $\aiq[\big]{{\fkac[\uu-1,g]{\parity}}}$ with $g = g_{\lambda+1}$, where $\lambda = \vv-2, \vv-4, \dots, 4-\vv$.
		\item\label{hwfd4}
    \begin{enumerate}
      \item The $\aiq[\big]{{\fkac[s-1,g]{\parity}}}$ with $g = g_{\lambda+1}$, where $s=1,\dots,\uu-1$ and $\lambda = \lambda_{1,s}+2$.
      \item The $\aiq[\big]{{\fatyp{s,-s}{\parity}}}$, where $s=1,\dots, \uu-1$.
    \end{enumerate}
		\item\label{hwfd5}
    \begin{enumerate}
      \item $\aiq[\big]{{\fkac[\uu-1,g]{\parity}}}$, with $g=g_{\lambda+1}$, where $\lambda=2-\vv$.
      \item $\aiq[\big]{{\fatyp{0,0}{\parity}}}$.
    \end{enumerate}
	\end{enumerate}
\end{theorem}
\begin{proof}
  The modules in \ref{hw1}--\ref{hw5} are simply a restatement of \zcref{prop:wthwm_classification}, separated into five cases as in \zcref{cor:identifying_relaxed_mod_simple} for computational convenience.
  The modules in \ref{hwfd1} are obtained from \ref{hw1} as follows:
  \begin{itemize}
    \item The highest weight in \ref{hw1} is $(h_{s,r},g_{\lambda})$, hence twisting by $\wrefsymb$ brings it to $(h_{\uu-s,\vv-r}+2,g_{\lambda})$.
    \item Since $h_{\uu-s,\vv-r}+2 = g_{\lambda}$ if and only if $\lambda = \lambda_{\vv-r,\uu-s}+2$, which is excluded from \ref{hw1}, \zcref{lem:conv-specflow-hwv} says that the highest weight of the spectral flow is obtained by subtracting $(1,1)$ (action of $f^-_0$) and adding $(\kk,-\kk)$ (action of $\sltwoonesfsymb{(H+G)/2}$).
    \item The resulting highest weight is thus $(h_{\uu-s,\vv-r}+\frac\uu\vv, g_{\lambda}-\frac\uu\vv) = (h_{\uu-s,\vv-1-r}, g_{\lambda+1})$.
    The $H_0$-eigenvalue is therefore a nonnegative integer if and only if $r=\vv-1$, leading to the highest weight $(h_{\uu-s,0}, g_{\lambda+1})$ and the constraint $\lambda\notin[\lambda_{\vv-1,s}],[\lambda_{1,\uu-s}]$.
    Relabelling $s \to \uu-s$ gives \ref{hwfd1} after checking that the top spaces are typical $\sltwoone$-modules.
  \end{itemize}
  Similarly, the three cases of \ref{hwfd2} follow from the two possibilities for $h$ in \ref{hw2} with the extra case arising simply because the top space is an atypical $\sltwoone$-module when $\lambda = \lambda_{1,s}$.
  On the other hand, \ref{hw3} only produces a single case for \ref{hwfd3} because $h=h_{\uu,\vv-r}$ never results in a highest weight with a nonnegative-integer $H_0$-eigenvalue.
  Finally, \ref{hw4} and \ref{hw5} each produce two cases for \ref{hwfd4} and \ref{hwfd5} (respectively).
  For both, one of these cases invokes the clause of \zcref{lem:conv-specflow-hwv} in which $f^-_0$ acts as $0$.
\end{proof}

Note once again that the case $\uu=1$ is distinguished by being the only one with finitely many irreducible \hwms.
Specifically, the full set for $\uu=1$ consists of those in \ref{hw3}, \ref{hw5}, \ref{hwfd3} and \ref{hwfd5} (in the list of \zcref{thm:class-hw-irreps}).
It is easy to check that there are $\vv(\vv-1)$ irreducible \hwms\ with \infdim\ top spaces and $\vv$ with \fdim\ top spaces, resulting in $\vv^2$ irreducible \hwms\ in total.
Of course, there are still infinitely many irreducible \frms, even when $\uu=1$ (see \zcref{cor:identifying_relaxed_mod_simple}).

Note also that the atypicality conditions $g=-h$ and $g=h+2$ never occur simultaneously for top spaces of irreducible \hw\ $\sltwoonemm$-modules.
In other words, $(h,g)=(-1,1)$ is not a highest weight of any $\sltwoonemm$-module.

\begin{figure} 
	\begin{tikzpicture}[xscale=2.5,yscale=0.8,->,thick]
		\node at (0.5,0) {($\lambda\notin[\lambda_{r,s}],[\lambda_{\vv-r,\uu-s}]$, $r \ne \vv-1$)};
		\node[minimum width=2cm] (1l) at (0,2) {$\Vdots$};
		\node (2l) at (0,4) {$\wref{\ikac[\lambda+3;\vv-1-r,\uu-s]{\nparity}}$};
		\node (3l) at (0,6) {$\wref{\ikac[\lambda+1;\vv-1-r,\uu-s]{\nparity}}$};
		\node (4l) at (0,8) {$\wref{\ikac[\lambda-1;\vv-1-r,\uu-s]{\nparity}}$};
		\node (5l) at (0,10) {$\wref{\ikac[\lambda-3;\vv-1-r,\uu-s]{\nparity}}$};
		\node[minimum width=2cm] (6l) at (0,12) {$\Vdots$};
		\node[minimum width=2cm] (0m) at (1,1) {$\Vdots$};
		\node (1m) at (1,3) {$\ikac[\lambda+4;r,s]{\parity}$};
		\node (2m) at (1,5) {$\ikac[\lambda+2;r,s]{\parity}$};
		\node (3m) at (1,7) {$\ikac[\lambda;r,s]{\parity}$};
		\node (4m) at (1,9) {$\ikac[\lambda-2;r,s]{\parity}$};
		\node (5m) at (1,11) {$\ikac[\lambda-4;r,s]{\parity}$};
		\node[minimum width=2cm] (6m) at (1,13) {$\Vdots$};
		\draw (6l) -- (5l);
		\draw (5l) -- (4l);
		\draw (4l) -- (3l);
		\draw (3l) -- (2l);
		\draw (2l) -- (1l);
		\draw (6m) -- (5m);
		\draw (5m) -- (4m);
		\draw (4m) -- (3m);
		\draw (3m) -- (2m);
		\draw (2m) -- (1m);
		\draw (1m) -- (0m);
		\draw (6l) -- (5m);
		\draw (5l) -- (4m);
		\draw (4l) -- (3m);
		\draw (3l) -- (2m);
		\draw (2l) -- (1m);
		\begin{scope}[shift={(2.5,0)}]
			\node at (1,0) {($\lambda\notin[\lambda_{r,s}], [\lambda_{\vv-r,\uu-s}]$)};
			\node[minimum width=2cm] (1l) at (0,2) {$\Vdots$};
			\node (2l) at (0,4) {$\wref{\ikac[\lambda+3;\vv-1,\uu-s]{\nparity}}$};
			\node (3l) at (0,6) {$\wref{\ikac[\lambda+1;\vv-1,\uu-s]{\nparity}}$};
			\node (4l) at (0,8) {$\wref{\ikac[\lambda-1;\vv-1,\uu-s]{\nparity}}$};
			\node (5l) at (0,10) {$\wref{\ikac[\lambda-3;\vv-1,\uu-s]{\nparity}}$};
			\node[minimum width=2cm] (6l) at (0,12) {$\Vdots$};
			\node[minimum width=2cm] (0m) at (1,1) {$\Vdots$};
			\node (1m) at (1,3) {$\kac[\lambda+4;s]{\parity}$};
			\node (2m) at (1,5) {$\kac[\lambda+2;s]{\parity}$};
			\node (3m) at (1,7) {$\kac[\lambda;s]{\parity}$};
			\node (4m) at (1,9) {$\kac[\lambda-2;s]{\parity}$};
			\node (5m) at (1,11) {$\kac[\lambda-4;s]{\parity}$};
			\node[minimum width=2cm] (6m) at (1,13) {$\Vdots$};
			\node[minimum width=2cm] (1r) at (2,2) {$\Vdots$};
			\node (2r) at (2,4) {$\ikac[\lambda+3;\vv-1,\uu-s]{\nparity}$};
			\node (3r) at (2,6) {$\ikac[\lambda+1;\vv-1,\uu-s]{\nparity}$};
			\node (4r) at (2,8) {$\ikac[\lambda-1;\vv-1,\uu-s]{\nparity}$};
			\node (5r) at (2,10) {$\ikac[\lambda-3;\vv-1,\uu-s]{\nparity}$};
			\node[minimum width=2cm] (6r) at (2,12) {$\Vdots$};
			\draw (6l) -- (5l);
			\draw (5l) -- (4l);
			\draw (4l) -- (3l);
			\draw (3l) -- (2l);
			\draw (2l) -- (1l);
			\draw (6m) -- (5m);
			\draw (5m) -- (4m);
			\draw (4m) -- (3m);
			\draw (3m) -- (2m);
			\draw (2m) -- (1m);
			\draw (1m) -- (0m);
			\draw (6r) -- (5r);
			\draw (5r) -- (4r);
			\draw (4r) -- (3r);
			\draw (3r) -- (2r);
			\draw (2r) -- (1r);
			\draw (6l) -- (5m);
			\draw (5m) -- (5r);
			\draw (5l) -- (4m);
			\draw (4m) -- (4r);
			\draw (4l) -- (3m);
			\draw (3m) -- (3r);
			\draw (3l) -- (2m);
			\draw (2m) -- (2r);
			\draw (2l) -- (1m);
			\draw (1m) -- (1r);
		\end{scope}
	\end{tikzpicture}
	\caption{%
		The spectral-flow orbits of the typical irreducible \hw\ $\sltwoonemm$-modules when $\uu,\vv>1$.
		Flows that lead outside the pictured regions correspond to irreducibles that are not lower bounded.
		Otherwise, the conventions are the same as those of \zcref{fig:sf-orbits-v=1}.
	} \label{fig:sf-orbits-hw-typ}
\end{figure}

\begin{figure} 
	\begin{tikzpicture}[xscale=2.5,yscale=0.8,->,thick]
		\node at (0.5,0) {($r \ne \vv-1$, $s \ne \uu-1$)};
		\node[minimum width=2cm] (1l) at (0,2) {$\Vdots$};
		\node (2l) at (0,4) {$\wref{\iatypu{2;\vv-1-r,\uu-1-s}{\parity}}$};
		\node[fill=blue!20] (3l) at (0,6) {$\wref{\iatypu{0;\vv-1-r,\uu-1-s}{\nparity}}$};
		\node (4l) at (0,8) {$\wref{\iatypu{-2;\vv-1-r,\uu-s}{\nparity}}$};
		\node (5l) at (0,10) {$\wref{\iatypu{-4;\vv-1-r,\uu-s}{\nparity}}$};
		\node[minimum width=2cm] (6l) at (0,12) {$\Vdots$};
		\node[minimum width=2cm] (0m) at (1,1) {$\Vdots$};
		\node (1m) at (1,3) {$\iatyp{4;r,s+1}{\nparity}$};
		\node (2m) at (1,5) {$\iatyp{2;r,s+1}{\nparity}$};
		\node[fill=red!20] (3m) at (1,7) {$\iatyp{0;r,s+1}{\parity}$};
		\node (4m) at (1,9) {$\iatyp{-2;r,s}{\parity}$};
		\node (5m) at (1,11) {$\iatyp{-4;r,s}{\parity}$};
		\node[minimum width=2cm] (6m) at (1,13) {$\Vdots$};
		\draw (6l) -- (5l);
		\draw (5l) -- (4l);
		\draw (4l) -- (3l);
		\draw (3l) -- (2l);
		\draw (2l) -- (1l);
		\draw (6m) -- (5m);
		\draw (5m) -- (4m);
		\draw (4m) -- (3m);
		\draw (3m) -- (2m);
		\draw (2m) -- (1m);
		\draw (1m) -- (0m);
		\draw (6l) -- (5m);
		\draw (5l) -- (4m);
		\draw (4l) -- (3m);
		\draw (3l) -- (2m);
		\draw (2l) -- (1m);
		\begin{scope}[shift={(2.5,-14)}]
			\node at (1,0) {($s \ne \uu-1$)};
			\node[minimum width=2cm] (1l) at (0,2) {$\Vdots$};
			\node (2l) at (0,4) {$\wref{\iatyp{4;\vv-1,\uu-s}{\parity}}$};
			\node (3l) at (0,6) {$\wref{\iatyp{2;\vv-1,\uu-s}{\parity}}$};
			\node[fill=red!20] (4l) at (0,8) {$\wref{\iatyp{0;\vv-1,\uu-s}{\nparity}}$};
			\node (5l) at (0,10) {$\wref{\iatyp{-2;\vv-1,\uu-1-s}{\nparity}}$};
			\node[minimum width=2cm] (6l) at (0,12) {$\Vdots$};
			\node[minimum width=2cm] (0m) at (1,1) {$\Vdots$};
			\node (1m) at (1,3) {$\atypu{5;s}{\nparity}$};
			\node (2m) at (1,5) {$\atypu{3;s}{\nparity}$};
			\node[fill=blue!20] (3m) at (1,7) {$\atypu{1;s+1}{\parity}$};
			\node (4m) at (1,9) {$\atypu{-1;s+1}{\parity}$};
			\node (5m) at (1,11) {$\atypu{-3;s+1}{\parity}$};
			\node[minimum width=2cm] (6m) at (1,13) {$\Vdots$};
			\node[minimum width=2cm] (1r) at (2,2) {$\Vdots$};
			\node (2r) at (2,4) {$\iatyp{4;\vv-1,\uu-s}{\parity}$};
			\node (3r) at (2,6) {$\iatyp{2;\vv-1,\uu-s}{\parity}$};
			\node[fill=red!20] (4r) at (2,8) {$\iatyp{0;\vv-1,\uu-s}{\nparity}$};
			\node (5r) at (2,10) {$\iatyp{-2;\vv-1,\uu-1-s}{\nparity}$};
			\node[minimum width=2cm] (6r) at (2,12) {$\Vdots$};
			\draw (6l) -- (5l);
			\draw (5l) -- (4l);
			\draw (4l) -- (3l);
			\draw (3l) -- (2l);
			\draw (2l) -- (1l);
			\draw (6m) -- (5m);
			\draw (5m) -- (4m);
			\draw (4m) -- (3m);
			\draw (3m) -- (2m);
			\draw (2m) -- (1m);
			\draw (1m) -- (0m);
			\draw (6r) -- (5r);
			\draw (5r) -- (4r);
			\draw (4r) -- (3r);
			\draw (3r) -- (2r);
			\draw (2r) -- (1r);
			\draw (6l) -- (5m);
			\draw (5m) -- (5r);
			\draw (5l) -- (4m);
			\draw (4m) -- (4r);
			\draw (4l) -- (3m);
			\draw (3m) -- (3r);
			\draw (3l) -- (2m);
			\draw (2m) -- (2r);
			\draw (2l) -- (1m);
			\draw (1m) -- (1r);
		\end{scope}
		\begin{scope}[shift={(0,-14)}]
			\node at (0.5,0) {($r \ne 1$, $s \ne \uu-1$)};
			\node[minimum width=2cm] (1l) at (0,2) {$\Vdots$};
			\node (2l) at (0,4) {$\wref{\iatyp{4;r-1,s+1}{\parity}}$};
			\node (3l) at (0,6) {$\wref{\iatyp{2;r-1,s+1}{\parity}}$};
			\node[fill=red!20] (4l) at (0,8) {$\wref{\iatyp{0;r-1,s+1}{\nparity}}$};
			\node (5l) at (0,10) {$\wref{\iatyp{-2;r-1,s}{\nparity}}$};
			\node[minimum width=2cm] (6l) at (0,12) {$\Vdots$};
			\node[minimum width=2cm] (0m) at (1,1) {$\Vdots$};
			\node (1m) at (1,3) {$\iatypu{4;\vv-r,\uu-1-s}{\nparity}$};
			\node (2m) at (1,5) {$\iatypu{2;\vv-r,\uu-1-s}{\nparity}$};
			\node[fill=blue!20] (3m) at (1,7) {$\iatypu{0;\vv-r,\uu-1-s}{\parity}$};
			\node (4m) at (1,9) {$\iatypu{-2;\vv-r,\uu-s}{\parity}$};
			\node (5m) at (1,11) {$\iatypu{-4;\vv-r,\uu-s}{\parity}$};
			\node[minimum width=2cm] (6m) at (1,13) {$\Vdots$};
			\draw (6l) -- (5l);
			\draw (5l) -- (4l);
			\draw (4l) -- (3l);
			\draw (3l) -- (2l);
			\draw (2l) -- (1l);
			\draw (6m) -- (5m);
			\draw (5m) -- (4m);
			\draw (4m) -- (3m);
			\draw (3m) -- (2m);
			\draw (2m) -- (1m);
			\draw (1m) -- (0m);
			\draw (6l) -- (5m);
			\draw (5l) -- (4m);
			\draw (4l) -- (3m);
			\draw (3l) -- (2m);
			\draw (2l) -- (1m);
		\end{scope}
		\begin{scope}[shift={(2.5,0)}]
			\node at (1,0) {($s \ne \uu-1$)};
			\node[minimum width=2cm] (1l) at (0,2) {$\Vdots$};
			\node (2l) at (0,4) {$\wref{\iatypu{2;\vv-1,\uu-1-s}{\parity}}$};
			\node[fill=blue!20] (3l) at (0,6) {$\wref{\iatypu{0;\vv-1,\uu-1-s}{\nparity}}$};
			\node (4l) at (0,8) {$\wref{\iatypu{-2;\vv-1,\uu-s}{\nparity}}$};
			\node (5l) at (0,10) {$\wref{\iatypu{-4;\vv-1,\uu-s}{\nparity}}$};
			\node[minimum width=2cm] (6l) at (0,12) {$\Vdots$};
			\node[minimum width=2cm] (0m) at (1,1) {$\Vdots$};
			\node (1m) at (1,3) {$\atyp{3;s+1}{\nparity}$};
			\node (2m) at (1,5) {$\atyp{1;s+1}{\nparity}$};
			\node[fill=red!20] (3m) at (1,7) {$\atyp{-1;s}{\parity}$};
			\node (4m) at (1,9) {$\atyp{-3;s}{\parity}$};
			\node (5m) at (1,11) {$\atyp{-5;s}{\parity}$};
			\node[minimum width=2cm] (6m) at (1,13) {$\Vdots$};
			\node[minimum width=2cm] (1r) at (2,2) {$\Vdots$};
			\node (2r) at (2,4) {$\iatypu{2;\vv-1,\uu-1-s}{\parity}$};
			\node[fill=blue!20] (3r) at (2,6) {$\iatypu{0;\vv-1,\uu-1-s}{\nparity}$};
			\node (4r) at (2,8) {$\iatypu{-2;\vv-1,\uu-s}{\nparity}$};
			\node (5r) at (2,10) {$\iatypu{-4;\vv-1,\uu-s}{\nparity}$};
			\node[minimum width=2cm] (6r) at (2,12) {$\Vdots$};
			\draw (6l) -- (5l);
			\draw (5l) -- (4l);
			\draw (4l) -- (3l);
			\draw (3l) -- (2l);
			\draw (2l) -- (1l);
			\draw (6m) -- (5m);
			\draw (5m) -- (4m);
			\draw (4m) -- (3m);
			\draw (3m) -- (2m);
			\draw (2m) -- (1m);
			\draw (1m) -- (0m);
			\draw (6r) -- (5r);
			\draw (5r) -- (4r);
			\draw (4r) -- (3r);
			\draw (3r) -- (2r);
			\draw (2r) -- (1r);
			\draw (6l) -- (5m);
			\draw (5m) -- (5r);
			\draw (5l) -- (4m);
			\draw (4m) -- (4r);
			\draw (4l) -- (3m);
			\draw (3m) -- (3r);
			\draw (3l) -- (2m);
			\draw (2m) -- (2r);
			\draw (2l) -- (1m);
			\draw (1m) -- (1r);
		\end{scope}
	\end{tikzpicture}
	\caption{%
		Some of the spectral-flow orbits of the atypical irreducible \hw\ $\sltwoonemm$-modules when $\uu>2$ and $\vv>1$ (these orbits do not appear when $\uu=2$).
		Conventions are the same as in \zcref{fig:sf-orbits-v=1,fig:sf-orbits-hw-typ}.
	} \label{fig:sf-orbits-hw-atyp1}
\end{figure}

\begin{figure}
	\begin{tikzpicture}[xscale=2.75,yscale=0.8,->,thick]
		\node at (0.5,0) {($r \ne 1$)};
		\node[minimum width=2cm] (1l) at (0,2) {$\Vdots$};
		\node (2l) at (0,4) {$\wref{\iatyp{2;r-1,1}{\nparity}}$};
		\node[fill=red!20] (3l) at (0,6) {$\wref{\iatyp{0;r-1,1}{\parity}}$};
		\node (4l) at (0,8) {$\wref{\iatyp{-2;r-1,0}{\parity}}$};
		\node[minimum width=2cm] (5l) at (0,10) {$\Vdots$};
		\node (6l) at (0,12) {$\wref{\iatyp{-2(r-2);r-1,0}{\parity}}$};
		\node[fill=blue!20] (7l) at (0,14) {$\wref{\iatyp{-2(r-1);r-1,0}{\nparity}}$};
		\node (8l) at (0,16) {$\wref{\iatypu{-2;r-1,1}{\nparity}}$};
		\node[minimum width=2cm] (9l) at (0,18) {$\Vdots$};
		\node[minimum width=2cm] (0m) at (1,1) {$\Vdots$};
		\node (1m) at (1,3) {$\iatypu{2;\vv-r,\uu-1}{\parity}$};
		\node[fill=blue!20] (2m) at (1,5) {$\iatypu{0;\vv-r,\uu-1}{\nparity}$};
		\node (3m) at (1,7) {$\iatypu{-2;r,0}{\nparity}$};
		\node[minimum width=2cm] (4m) at (1,9) {$\Vdots$};
		\node (5m) at (1,11) {$\iatypu{-2(r-2);r,0}{\nparity}$};
		\node (6m) at (1,13) {$\iatypu{-2(r-1);r,0}{\nparity}$};
		\node[fill=red!20] (7m) at (1,15) {$\iatypu{-2r;r,0}{\parity}$};
		\node (8m) at (1,17) {$\iatyp{-2;\vv-r,\uu-1}{\parity}$};
		\node[minimum width=2cm] (9m) at (1,19) {$\Vdots$};
		\draw (9l) -- (8l);
		\draw (8l) -- (7l);
		\draw (7l) -- (6l);
		\draw (6l) -- (5l);
		\draw (5l) -- (4l);
		\draw (4l) -- (3l);
		\draw (3l) -- (2l);
		\draw (2l) -- (1l);
		\draw (9m) -- (8m);
		\draw (8m) -- (7m);
		\draw (7m) -- (6m);
		\draw (6m) -- (5m);
		\draw (5m) -- (4m);
		\draw (4m) -- (3m);
		\draw (3m) -- (2m);
		\draw (2m) -- (1m);
		\draw (1m) -- (0m);
		\draw (9l) -- (8m);
		\draw (8l) -- (7m);
		\draw (7l) -- (6m);
		\draw (6l) -- (5m);
		\draw (4l) -- (3m);
		\draw (3l) -- (2m);
		\draw (2l) -- (1m);
		\begin{scope}[shift={(2.5,0)}]
			\node[minimum width=2cm] (1l) at (0,2) {$\Vdots$};
			\node (2l) at (0,4) {$\wref{\iatyp{2;\vv-1,1}{\nparity}}$};
			\node[fill=red!20] (3l) at (0,6) {$\wref{\iatyp{0;\vv-1,1}{\parity}}$};
			\node (4l) at (0,8) {$\wref{\iatyp{-2;\vv-1,0}{\parity}}$};
			\node[minimum width=2cm] (5l) at (0,10) {$\Vdots$};
			\node (6l) at (0,12) {$\wref{\iatyp{-2(\vv-2);\vv-1,0}{\parity}}$};
			\node[fill=blue!20] (7l) at (0,14) {$\wref{\iatyp{-2(\vv-1);\vv-1,0}{\nparity}}$};
			\node (8l) at (0,16) {$\wref{\iatypu{-2;\vv-1,1}{\nparity}}$};
			\node[minimum width=2cm] (9l) at (0,18) {$\Vdots$};
			\node[minimum width=2cm] (9m) at (1,19) {$\Vdots$};
			\node (8m) at (1,17) {$\atyp{-3;\uu-1}{\parity}$};
			\node[fill=red!20] (7m) at (1,15) {$\atyp{-1;\uu-1}{\parity}$};
			\node (6m) at (1,13) {$\atypu{1-2(\vv-1);0}{\nparity}$};
			\node (5m) at (1,11) {$\atypu{1-2(\vv-2);0}{\nparity}$};
			\node[minimum width=2cm] (4m) at (1,9) {$\Vdots$};
			\node (3m) at (1,7) {$\atypu{-1;0}{\nparity}$};
			\node[fill=blue!20] (2m) at (1,5) {$\atypu{1;\uu-1}{\nparity}$};
			\node (1m) at (1,3) {$\atypu{3;\uu-1}{\parity}$};
			\node[minimum width=2cm] (0m) at (1,1) {$\Vdots$};
			\node[minimum width=2cm] (1r) at (2,2) {$\Vdots$};
			\node (2r) at (2,4) {$\iatyp{2;\vv-1,1}{\nparity}$};
			\node[fill=red!20] (3r) at (2,6) {$\iatyp{0;\vv-1,1}{\parity}$};
			\node[minimum width=2cm] (4r) at (2,8) {$\Vdots$};
			\node (5r) at (2,10) {$\iatyp{-2(\vv-3);\vv-1,0}{\parity}$};
			\node (6r) at (2,12) {$\iatyp{-2(\vv-2);\vv-1,0}{\parity}$};
			\node[fill=blue!20] (7r) at (2,14) {$\iatyp{-2(\vv-1);\vv-1,0}{\nparity}$};
			\node (8r) at (2,16) {$\iatypu{-2;\vv-1,1}{\nparity}$};
			\node[minimum width=2cm] (9r) at (2,18) {$\Vdots$};
			\draw (9l) -- (8l);
			\draw (8l) -- (7l);
			\draw (7l) -- (6l);
			\draw (6l) -- (5l);
			\draw (5l) -- (4l);
			\draw (4l) -- (3l);
			\draw (3l) -- (2l);
			\draw (2l) -- (1l);
			\draw (9m) -- (8m);
			\draw (8m) -- (7m);
			\draw (7m) -- (6m);
			\draw (6m) -- (5m);
			\draw (5m) -- (4m);
			\draw (4m) -- (3m);
			\draw (3m) -- (2m);
			\draw (2m) -- (1m);
			\draw (1m) -- (0m);
			\draw (9r) -- (8r);
			\draw (8r) -- (7r);
			\draw (7r) -- (6r);
			\draw (6r) -- (5r);
			\draw (5r) -- (4r);
			\draw (4r) -- (3r);
			\draw (3r) -- (2r);
			\draw (2r) -- (1r);
			\draw (9l) -- (8m);
			\draw (8m) -- (8r);
			\draw (8l) -- (7m);
			\draw (7m) -- (7r);
			\draw (7l) -- (6m);
			\draw (6m) -- (6r);
			\draw (6l) -- (5m);
			\draw (5m) -- (5r);
			\draw (4l) -- (3m);
			\draw (3m) -- (3r);
			\draw (3l) -- (2m);
			\draw (2m) -- (2r);
			\draw (2l) -- (1m);
			\draw (1m) -- (1r);
		\end{scope}
	\end{tikzpicture}
	\caption{%
		Some more atypical spectral-flow orbits when $\uu,\vv>1$.
		Again, conventions are as in \zcref{fig:sf-orbits-v=1,fig:sf-orbits-hw-typ}.
} \label{fig:sf-orbits-hw-atyp2}
\end{figure}

\begin{figure}
	\begin{tikzpicture}[xscale=2.75,yscale=0.8,->,thick]
		\node at (0.5,0) {($r \ne \vv-1$)};
		\node[minimum width=2cm] (0l) at (0,1) {$\Vdots$};
		\node (1l) at (0,3) {$\wref{\iatypu{2;\vv-1-r,\uu-1}{\nparity}}$};
		\node[fill=blue!20] (2l) at (0,5) {$\wref{\iatypu{0;\vv-1-r,\uu-1}{\parity}}$};
		\node (3l) at (0,7) {$\wref{\iatypu{-2;r+1,0}{\parity}}$};
		\node (4l) at (0,9) {$\wref{\iatypu{-4;r+1,0}{\parity}}$};
		\node[minimum width=2cm] (5l) at (0,11) {$\Vdots$};
		\node (6l) at (0,13) {$\wref{\iatypu{-2r;r+1,0}{\parity}}$};
		\node[fill=red!20] (7l) at (0,15) {$\wref{\iatypu{-2(r+1);r+1,0}{\nparity}}$};
		\node (8l) at (0,17) {$\wref{\iatyp{-2;\vv-1-r,\uu-1}{\nparity}}$};
		\node[minimum width=2cm] (9l) at (0,19) {$\Vdots$};
		\node[minimum width=2cm] (1m) at (1,2) {$\Vdots$};
		\node (2m) at (1,4) {$\iatyp{2;r,1}{\parity}$};
		\node[fill=red!20] (3m) at (1,6) {$\iatyp{0;r,1}{\nparity}$};
		\node (4m) at (1,8) {$\iatyp{-2;r,0}{\nparity}$};
		\node[minimum width=2cm] (5m) at (1,10) {$\Vdots$};
		\node (6m) at (1,12) {$\iatyp{-2(r-1);r,0}{\nparity}$};
		\node[fill=blue!20] (7m) at (1,14) {$\iatyp{-2r;r,0}{\parity}$};
		\node (8m) at (1,16) {$\iatypu{-2;r,1}{\parity}$};
		\node[minimum width=2cm] (9m) at (1,18) {$\Vdots$};
		\draw (9l) -- (8l);
		\draw (8l) -- (7l);
		\draw (7l) -- (6l);
		\draw (6l) -- (5l);
		\draw (5l) -- (4l);
		\draw (4l) -- (3l);
		\draw (3l) -- (2l);
		\draw (2l) -- (1l);
		\draw (1l) -- (0l);
		\draw (9m) -- (8m);
		\draw (8m) -- (7m);
		\draw (7m) -- (6m);
		\draw (6m) -- (5m);
		\draw (5m) -- (4m);
		\draw (4m) -- (3m);
		\draw (3m) -- (2m);
		\draw (2m) -- (1m);
		\draw (8l) -- (8m);
		\draw (7l) -- (7m);
		\draw (6l) -- (6m);
		\draw (4l) -- (4m);
		\draw (3l) -- (3m);
		\draw (2l) -- (2m);
		\draw (1l) -- (1m);
		\begin{scope}[shift={(2.5,1)}]
			\node[minimum width=2cm] (1l) at (0,2) {$\Vdots$};
			\node (2l) at (0,4) {$\wref{\iatypu{4;\vv-1,\uu-1}{\nparity}}$};
			\node (3l) at (0,6) {$\wref{\iatypu{2;\vv-1,\uu-1}{\nparity}}$};
			\node[fill=blue!20] (4l) at (0,8) {$\wref{\iatypu{0;\vv-1,\uu-1}{\parity}}$};
			\node[fill=red!20] (5l) at (0,10) {$\wref{\iatypu{-2;1,0}{\nparity}}$};
			\node (6l) at (0,12) {$\wref{\iatyp{-2;\vv-1,\uu-1}{\nparity}}$};
			\node (7l) at (0,14) {$\wref{\iatyp{-4;\vv-1,\uu-1}{\nparity}}$};
			\node[minimum width=2cm] (8l) at (0,16) {$\Vdots$};
			\node (8m) at (1,17) {$\Vdots$};
			\node (7m) at (1,15) {$\atypu{-5;1}{\parity}$};
			\node (6m) at (1,13) {$\atypu{-3;1}{\parity}$};
			\node (5m) at (1,11) {$\atypu{-1;1}{\parity}$};
			\node[fill=green!20] (4m) at (1,9) {$\atyp{0;0}{\parity}$};
			\node (3m) at (1,7) {$\atyp{1;1}{\parity}$};
			\node (2m) at (1,5) {$\atyp{3;1}{\parity}$};
			\node (1m) at (1,3) {$\atyp{5;1}{\parity}$};
			\node[minimum width=2cm] (0m) at (1,1) {$\Vdots$};
			\node[minimum width=2cm] (1r) at (2,2) {$\Vdots$};
			\node (2r) at (2,4) {$\iatypu{4;\vv-1,\uu-1}{\nparity}$};
			\node (3r) at (2,6) {$\iatypu{2;\vv-1,\uu-1}{\nparity}$};
			\node[fill=blue!20] (4r) at (2,8) {$\iatypu{0;\vv-1,\uu-1}{\parity}$};
			\node[fill=red!20] (5r) at (2,10) {$\iatypu{-2;1,0}{\nparity}$};
			\node (6r) at (2,12) {$\iatyp{-2;\vv-1,\uu-1}{\nparity}$};
			\node (7r) at (2,14) {$\iatyp{-4;\vv-1,\uu-1}{\nparity}$};
			\node[minimum width=2cm] (8r) at (2,16) {$\Vdots$};
			\draw (8l) -- (7l);
			\draw (7l) -- (6l);
			\draw (6l) -- (5l);
			\draw (5l) -- (4l);
			\draw (4l) -- (3l);
			\draw (3l) -- (2l);
			\draw (2l) -- (1l);
			\draw (8m) -- (7m);
			\draw (7m) -- (6m);
			\draw (6m) -- (5m);
			\draw (5m) -- (4m);
			\draw (4m) -- (3m);
			\draw (3m) -- (2m);
			\draw (2m) -- (1m);
			\draw (1m) -- (0m);
			\draw (8r) -- (7r);
			\draw (7r) -- (6r);
			\draw (6r) -- (5r);
			\draw (5r) -- (4r);
			\draw (4r) -- (3r);
			\draw (3r) -- (2r);
			\draw (2r) -- (1r);
			\draw (8l) -- (7m);
			\draw (7m) -- (7r);
			\draw (7l) -- (6m);
			\draw (6m) -- (6r);
			\draw (6l) -- (5m);
			\draw (5m) -- (5r);
			\draw (5l) -- (4m);
			\draw (4m) -- (4r);
			\draw (4l) -- (3m);
			\draw (3m) -- (3r);
			\draw (3l) -- (2m);
			\draw (2m) -- (2r);
			\draw (2l) -- (1m);
			\draw (1m) -- (1r);
		\end{scope}
	\end{tikzpicture}
	\caption{%
		The remaining atypical spectral-flow orbits when $\uu,\vv>1$.
		Again, conventions are as in \zcref{fig:sf-orbits-v=1,fig:sf-orbits-hw-typ}.
} \label{fig:sf-orbits-hw-atyp3}
\end{figure}

\begin{figure}
	\begin{tikzpicture}[xscale=2.9,yscale=0.9,->,thick]
		\node at (0.5,-0.5) {($r \ne \vv-1$)};
		\node (1l) at (0,2) {$\wref{\iatyp{-2r;r+1,0}{\parity}}$};
		\node[fill=red!20] (2l) at (0,4) {$\wref{\iatypu{-2(r+1);r+1,0}{\nparity}}$};
		\node (3l) at (0,6) {$\wref{\iatyp{-2;\vv-r-1,0}{\nparity}}$};
		\node[minimum width=2cm] (4l) at (0,8) {$\Vdots$};
		\node (5l) at (0,10) {$\wref{\iatyp{-2(\vv-r-2);\vv-r-1,0}{\nparity}}$};
		\node[fill=blue!20] (6l) at (0,12) {$\wref{\iatyp{-2(\vv-r-1);\vv-r-1,0}{\parity}}$};
		\node (7l) at (0,14) {$\wref{\iatypu{-2;r+1,1}{\parity}}$};
		\node (8l) at (0,16) {$\wref{\iatypu{-4;r+1,1}{\parity}}$};
		\node[minimum width=2cm] (9l) at (0,18) {$\Vdots$};
		\node (0m) at (1,1) {$\iatyp{-2(r-1);r,0}{\nparity}$};
		\node[fill=blue!20] (1m) at (1,3) {$\iatyp{-2r;r,0}{\parity}$};
		\node (2m) at (1,5) {$\iatypu{-2;\vv-r,0}{\parity}$};
		\node[minimum width=2cm] (3m) at (1,7) {$\Vdots$};
		\node (4m) at (1,9) {$\iatypu{-2(\vv-r-2);\vv-r,0}{\parity}$};
		\node (5m) at (1,11) {$\iatypu{-2(\vv-r-1);\vv-r,0}{\parity}$};
		\node[fill=red!20] (6m) at (1,13) {$\iatypu{-2(\vv-r);\vv-r,0}{\nparity}$};
		\node (7m) at (1,15) {$\iatyp{-2;r,0}{\nparity}$};
		\node[minimum width=2cm] (8m) at (1,17) {$\Vdots$};
		\draw (9l) -- (8l);
		\draw (8l) -- (7l);
		\draw (7l) -- (6l);
		\draw (6l) -- (5l);
		\draw (5l) -- (4l);
		\draw (4l) -- (3l);
		\draw (3l) -- (2l);
		\draw (2l) -- (1l);
		\draw (8m) -- (7m);
		\draw (7m) -- (6m);
		\draw (6m) -- (5m);
		\draw (5m) -- (4m);
		\draw (4m) -- (3m);
		\draw (3m) -- (2m);
		\draw (2m) -- (1m);
		\draw (1m) -- (0m);
		\draw (8l) -- (7m);
		\draw (7l) -- (6m);
		\draw (6l) -- (5m);
		\draw (5l) -- (4m);
		\draw (3l) -- (2m);
		\draw (2l) -- (1m);
		\draw [rounded corners=2mm] (1l) -- (0,0) -- (-0.65,0) -- (-0.65,19) -- (0,19) -- (9l);
		\draw [rounded corners=2mm] (0m) -- (1,-0.15) -- (-0.7,-0.15) -- (-0.7,19.15) -- (1,19.15) -- (8m);
		\begin{scope}[shift={(2.25,4)}]
			\node[minimum width=2cm] (6l) at (0,12) {$\Vdots$};
			\node (5l) at (0,10) {$\wref{\iatyp{-4;\vv-1,0}{\nparity}}$};
			\node (4l) at (0,8) {$\wref{\iatyp{-2;\vv-1,0}{\nparity}}$};
			\node[fill=red!20] (3l) at (0,6) {$\wref{\iatypu{-2;1,0}{\nparity}}$};
			\node[fill=blue!20] (2l) at (0,4) {$\wref{\iatyp{-2(\vv-1);\vv-1,0}{\parity}}$};
			\node (1l) at (0,2) {$\wref{\iatyp{-2(\vv-2);\vv-1,0}{\nparity}}$};
			\node[minimum width=2cm] (5m) at (1,11) {$\Vdots$};
			\node (4m) at (1,9) {$\atypu{-3;0}{\parity}$};
			\node (3m) at (1,7) {$\atypu{-1;0}{\parity}$};
			\node[fill=green!20] (2m) at (1,5) {$\atyp{0;0}{\parity}$};
			\node (1m) at (1,3) {$\atypu{1-2(\vv-1);0}{\parity}$};
			\node (0m) at (1,1) {$\atypu{1-2(\vv-2);0}{\parity}$};
			\node[minimum width=2cm] (5r) at (2,10) {$\Vdots$};
			\node (4r) at (2,8) {$\iatyp{-2;\vv-1,0}{\nparity}$};
			\node[fill=red!20] (3r) at (2,6) {$\iatypu{-2;1,0}{\nparity}$};
			\node[fill=blue!20] (2r) at (2,4) {$\iatyp{-2(\vv-1);\vv-1,0}{\parity}$};
			\node (1r) at (2,2) {$\iatyp{-2(\vv-2);\vv-1,0}{\nparity}$};
			\node (0r) at (2,0) {$\iatyp{-2(\vv-3);\vv-1,0}{\nparity}$};
			\draw (6l) -- (5l);
			\draw (5l) -- (4l);
			\draw (4l) -- (3l);
			\draw (3l) -- (2l);
			\draw (2l) -- (1l);
			\draw (5m) -- (4m);
			\draw (4m) -- (3m);
			\draw (3m) -- (2m);
			\draw (2m) -- (1m);
			\draw (1m) -- (0m);
			\draw (5r) -- (4r);
			\draw (4r) -- (3r);
			\draw (3r) -- (2r);
			\draw (2r) -- (1r);
			\draw (1r) -- (0r);
			\draw (5l) -- (4m);
			\draw (4m) -- (4r);
			\draw (4l) -- (3m);
			\draw (3m) -- (3r);
			\draw (3l) -- (2m);
			\draw (2m) -- (2r);
			\draw (2l) -- (1m);
			\draw (1m) -- (1r);
			\draw (1l) -- (0m);
			\draw (0m) -- (0r);
      \draw [rounded corners=2mm] (0r) -- (2,-0.85) -- (2.45,-0.85) -- (2.45,10.85) -- (2,10.85) -- (5r);
      \draw [rounded corners=2mm] (0m) -- (1,-1) -- (2.5,-1) -- (2.5,12) -- (1,12) -- (5m);
      \draw [rounded corners=2mm] (1l) -- (0,-1.15) -- (2.55,-1.15) -- (2.55,13.15) -- (0,13.15) -- (6l);
		\end{scope}
	\end{tikzpicture}
	\caption{%
		The complete set of spectral-flow orbits when $\uu=1$.
		Note that $\sltwoonesfsymb{G}$ now acts periodically (up to isomorphism) with period $\vv$.
		Again, conventions are as in \zcref{fig:sf-orbits-v=1,fig:sf-orbits-hw-typ}.
} \label{fig:sf-orbits-u=1}
\end{figure}

As in the previous two sections, see \eqref{eq:defK&A-v=1} and \eqref{eq:defK&A}, we now extend the notions of typicality and atypicality for \hwms\ so that they are compatible with the action of spectral flow.
Referring once again to the partitioning of \zcref{thm:class-hw-irreps}, we introduce notation for the so-extended typical irreducible \hw\ $\sltwoonemm$-modules as follows:
\begin{enumerate}
	\item[\ref{hw1}] $\ikac{\parity} = \aiq{\fikac[h_{s,r},g_{\lambda}]{\parity}}$, where $r=1,\dots,\vv-1$, $s=1,\dots,\uu-1$ and $\lambda \notin [\lambda_{r,s}], [\lambda_{\vv-r,\uu-s}]$.
	\item[\ref{hwfd1}] $\kac[\lambda;s]{\parity} = \aiq{\fkac[s-1,g_{\lambda}]{\parity}}$, where $s=1,\dots,\uu-1$ and $\lambda \notin [\lambda_{0,s}], [\lambda_{\vv,\uu-s}]$.
\end{enumerate}
We propose a more intricate notation for the atypicals in order to fully exploit our parameterisation:
\begin{enumerate}
	\item[\ref{hw2}, \ref{hw4}] $
  \begin{aligned}[t]
    \iatyp{n;r,s}{\parity} &=
    \begin{cases*}
      \aiq{\fikac[h_{s,r},h_{s,r}+2-n\uu/\vv]{\parity}} & if $n \ne 0$, \\
      \aiq{\fiatyp{h_{s,r}-1,h_{s,r}+1}{\parity}} & if $n=0$,
    \end{cases*}
    & &\text{where}\ r=1,\dots,\vv-1,\ s=1,\dots,\uu-1\ \text{and}\ n \in 2\ZZ,
    \\
    \iatypu{n;r,s}{\parity} &=
    \begin{cases*}
      \aiq{\fikac[h_{s,r},-h_{s,r}-n\uu/\vv]{\parity}} & if $n \ne 0$, \\
      \aiq{\fiatyp{h_{s,r}+1,-h_{s,r}-1}{\parity}} & if $n=0$,
    \end{cases*}
    & &\text{where}\ r=1,\dots,\vv-1,\ s=1,\dots,\uu-1\ \text{and}\ n \in 2\ZZ.
  \end{aligned}
	$
	\item[\ref{hw3}, \ref{hw5}] $
  \begin{aligned}[t]
    \iatyp{n;r,0}{\parity} &=
    \begin{cases*}
      \aiq{\fikac[h_{0,r},h_{0,r}+2-n\uu/\vv]{\parity}} & if $n=-2,-4,\dots,-2(r-1)$, \\
      \aiq{\fiatyp{h_{0,r}+1,-h_{0,r}-1}{\parity}} & if $n=-2r$,
    \end{cases*}
    & &\text{where}\ r=1,\dots,\vv-1,
    \\
    \iatypu{n;r,0}{\parity} &=
    \begin{cases*}
      \aiq{\fikac[h_{\uu,\vv-r},-h_{\uu,\vv-r}-n\uu/\vv]{\parity}} & if $n=-2,-4,\dots,-2(r-1)$, \\
      \aiq{\fiatyp{h_{\uu,\vv-r}-1,h_{\uu,\vv-r}+1}{\parity}} & if $n=-2r$,
    \end{cases*}
    & &\text{where}\ r=1,\dots,\vv-1.
  \end{aligned}
	$
	\item[\ref{hwfd2}, \ref{hwfd4}] $
	\begin{aligned}[t]
		\atyp{n;s}{\parity} &=
		\begin{cases*}
			\aiq{\fkac[s-1,s+1-(n+1)\uu/\vv]{\parity}} & if $n \ne -1$, \\
			\aiq{\fatyp{s-1,s+1}{\parity}} & if $n=-1$,
		\end{cases*}
    & &\text{where}\ s=1,\dots,\uu-1\ \text{and}\ n \in 2\ZZ+1,
		\\
		\atypu{n;s}{\parity} &=
		\begin{cases*}
			\aiq{\fkac[s-1,1-s-(n-1)\uu/\vv]{\parity}} & if $n \ne 1$, \\
			\aiq{\fatyp{s,-s}{\parity}} & if $n=1$,
		\end{cases*}
    & &\text{where}\ s=1,\dots,\uu-1\ \text{and}\ n \in 2\ZZ+1.
	\end{aligned}
	$
	\item[\ref{hwfd3}, \ref{hwfd5}] $
  \begin{aligned}[t]
    \atyp{0;0}{\parity} &= \aiq{\fatyp{0,0}{\parity}}, \\
    \atypu{n;0}{\parity} &= \aiq{\fkac[\uu-1,1-\uu-(n-1)\uu/\vv]{\parity}}, & &\text{where}\ n=-1,-3,\dots,1-2(\vv-1).
  \end{aligned}
  $
\end{enumerate}
In this notation, the vacuum module is $\atyp{0;0}{+}$.

The spectral-flow orbits of these modules are thus as follows.
\begin{proposition}
	For $\vv>1$, the spectral flows of the ($\wrefsymb$-twisted) \hw\ $\sltwoonemm$-modules are as depicted in \zcref{fig:sf-orbits-hw-typ,fig:sf-orbits-hw-atyp1,fig:sf-orbits-hw-atyp2,fig:sf-orbits-hw-atyp3} (if $\uu>1$) and in \zcref{fig:sf-orbits-u=1} (if $\uu=1$).
	In the typical case, these spectral flows include
  \begin{equation}
    \begin{aligned}
      \sltwoonesf{G}{\ikac{\parity}} &\cong \ikac[\lambda+2;r,s]{\parity}, &&&
      \sltwoonesf{(H+G)/2}[\big]{\wref{\ikac{\parity}}} &\cong
      \begin{cases*}
        \ikac[\lambda+1;\vv-1-r,\uu-s]{\nparity} & if $r\ne\vv-1$, \\
        \kac[\lambda+1;\uu-s]{\nparity} & if $r=\vv-1$.
      \end{cases*}
      \\
      \sltwoonesf{G}{\kac[\lambda;s]{\parity}} &\cong \kac[\lambda+2;s]{\parity}, &&&
      \sltwoonesf{(H+G)/2}[\big]{\kac[\lambda;s]{\parity}} &\cong \ikac[\lambda+1;\vv-1,\uu-s]{\nparity}.
    \end{aligned}
  \end{equation}
	For the atypicals, applying $\sltwoonesfsymb{G}$ generally increases $n$ by $2$, while applying $\sltwoonesfsymb{(H+G)/2}$ generally exchanges underlined with non-underlined modules and increases $n$ by $0$ (if not underlined) or $2$ (if underlined).
	In all cases, the result is different when the top space of the source or target is an atypical $\sltwoone$-module (so when $n=-2$, $0$, or $n=-2r$ and $s=0$).
	Moreover, flows corresponding to elements of $\cwlat$ that fall outside the depictions in the figures result in irreducibles that are not lower bounded.
\end{proposition}

\subsection{Examples} \label{sec:ex}

We finish with a selection of examples, to make our classification results a little more concrete.
Recall from \zcref{sec:classv=1} that $\sltwoonemm[1,1]$ ($\kk=0$) is trivial and so its irreducibles are limited to $\atyp{0,0}{+}$ and $\atyp{0,0}{-}$.
As our modules always come with two parity flavours, we shall generally ignore this extra degree of freedom when describing numbers of irreducibles.
The trivial $\sltwoone$ minimal model thus has a unique irreducible (ignoring parity).

\subsubsection{$\sltwoonemm[2,1]$ $(\kk=1)$}

For this \svoa, every irreducible weight module is highest weight.
There is a $1$-parameter family of typical irreducible \hwms, namely the $\kac[0,g]{\pm}$ with $g \notin 2\ZZ$.
The conformal weight of the \hwv\ is given by $-\frac18g(g-2)$.
To complete the classification, we add the atypical irreducible \hwms\ $\atyp{0,g}{\pm}$, with $g \in 2\ZZ$, as well as $\atyp{1,-1}{\pm}$.
The conformal weight of $\atyp{0,2n}{\pm}$ is $-\frac12n(n-1)$, while that of $\atyp{1,-1}{\pm}$ is $0$.
This spectrum is of course very well known because $\sltwoonemm[2,1]$ is a \sce\ of the universal (and simple) affine \svoa\ $\uaffvoa{}{\gloneone}$ \cite{CreRel11}.

It is interesting to point out that the atypical irreducibles form a single spectral-flow orbit (see \zcref{fig:sf-orbits-v=1}).
As the vacuum module $\atyp{0,0}{+}$ is atypical, it follows that all the atypical irreducibles are simple currents.
Moreover, the conformal weights of these simple currents are all integers.
Unfortunately, they are never positive integers, which means that the \sce\ will not be a \emph{conical} \svoa\ (meaning one that is lower bounded, with \fdim\ $T_0$-eigenspaces and a $1$-dimensional $T_0$-eigenspace of eigenvalue $0$).
Nevertheless, it is easy to check that the extended algebra has a unique irreducible module, corresponding to the atypical orbit, and a unique irreducible $\ZZ_2$-twisted module, corresponding to the typical orbit with $g \in 2\ZZ+1$.

One may of course try to recover a conical extended algebra by taking the parafermionic coset \cite{AugMod17}.
More precisely, we may consider in $\sltwoonemm[2,1]$ the commutant of the rank-$2$ Heisenberg \voa\ generated by $H$ and $G$.
This coset is a \voa\ of central charge $-2$ and is also expected to have a similarly large \sce\ \cite{CreSch16}.
Moreover, we know \cite{CreRel11} that the corresponding coset of $\uaffvoa{}{\gloneone}$ is the singlet algebra, suggesting that the \sce\ of our coset is the symplectic fermions algebra $\uaffvoa{}{\SLSA{psl}{1}{1}}$.
Of course, this can in fact be checked with a little calculation.
We emphasise that $\uaffvoa{}{\SLSA{psl}{1}{1}}$ is $C_2$-cofinite but not rational.

\subsubsection{$\sltwoonemm[3,1]$ $(\kk=2)$}

Again, every irreducible weight $\sltwoonemm[3,1]$-module is highest weight.
Referring to \zcref{thm:classv=1}, there are now two $1$-parameter families of typical irreducibles.
One consists of the $\kac[0,g]{\pm}$, with $g \notin 6\ZZ,\ 6\ZZ+2$, and the other consists of the $\kac[1,g]{\pm}$, with $g \notin 6\ZZ-1,\ 6\ZZ+3$.
As per the previous example, the gaps are filled by the atypical irreducibles $\atyp{0,g}{\pm}$, $g \in 6\ZZ,\ 6\ZZ+2$, and $\atyp{1,g}{\pm}$, $g \in 6\ZZ-1,\ 6\ZZ+3$.
Once again, there is an extra atypical: $\atyp{2,-2}{\pm}$.
The conformal weights are as follows:
\begin{center}
	\begin{tabular}{CCC|CCC|C}
		\kac[0,g]{\pm} & \atyp{0,6n}{\pm} & \atyp{0,6n+2}{\pm} & \kac[1,g]{\pm} & \atyp{1,6n-1}{\pm} & \atyp{1,6n+3}{\pm} & \atyp{2,-2}{\pm} \\
		\hline
		-\frac{1}{12} g(g-2) & -n(3n-1) & -n(3n+1) & \frac{1}{4} - \frac{1}{12} g(g-2) & -n(3n-2) & -n(3n+2) & 0
	\end{tabular}
	.
\end{center}

This time, the irreducible atypicals split into two spectral-flow orbits.
Referring to \zcref{fig:sf-orbits-v=1}, the orbit of the vacuum module $\atyp{0,0}{+}$ consists of the $\atyp{0,6n}{+}$, $\atyp{0,-6n-4}{+}$, $\atyp{1,6n+3}{-}$ and $\atyp{1,-6n-7}{-}$, with $n \in \NN$, along with $\atyp{2,-2}{+}$.
The conformal weights are again all non-positive integers (this is a general feature when $\vv=1$), so we have a very large $\ZZ$-graded (but nonconical) \sce.
The atypical orbits correspond to irreducible modules for this extension, while there is a third irreducible module corresponding to the orbit of $\kac[0,4]{\pm}$ (or $\kac[1,1]{\mp}$).
The are also three irreducible $\ZZ_2$-twisted modules given by the orbits of $\kac[0,1]{\pm}$, $\kac[0,3]{\pm}$ and $\kac[0,5]{\pm}$.
It would be very interesting to investigate whether the parafermionic coset of $\sltwoonemm[3,1]$ also has a $C_2$-cofinite \sce.

\subsubsection{$\sltwoonemm[1,2]$ $(\kk=-\frac{1}{2})$}

Moving away from integer levels, the simplest example is $\sltwoonemm[1,2]$ (because the corresponding $N=2$ superconformal \svoa\ $\ntwomm[1,2]$ is trivial).
Now, there are irreducible lower-bounded weight modules that are not \hw, for example the \rhwms\ $\datyp[{[h]},-2;1,0]{\pm}$ with $[h] \in \CC/2\ZZ$ but $[h] \ne [\pm\frac12]$.
This one-parameter family consists of irreducibles whose top spaces are irreducible $\sltwoone$-modules that are dense and atypical (they decompose into two irreducible dense $\gltwo$-modules).
The $G$-eigenvalues of these top spaces are $\pm\frac12$ and the conformal weights are always $0$.

This family degenerates at $[h]=[\pm\frac12]$, meaning that the members for these parameters are reducible.
Indeed, at $[h]=[\frac12]$, the irreducible subquotients are $\iatypu{-2;1,0}{\pm}$ and $\wref{\iatyp{-2;1,0}{\pm}}$, while at $[h]=[-\frac12]$, they are instead $\iatyp{-2;1,0}{\pm}$ and $\wref{\iatypu{-2;1,0}{\pm}}$.
The non-$\wrefsymb$-twisted modules $\iatyp{-2;1,0}{\pm}$ and $\iatypu{-2;1,0}{\pm}$ are the only \hw\ $\sltwoonemm[1,2]$-modules with \infdim\ top spaces.
Their top spaces have highest $\sltwoone$-weights $(-\frac12,\frac12)$ and $(-\frac32,\frac12)$, respectively, and the conformal weight in both cases is $0$.
The irreducible lower-bounded weight classification is completed by adding $\atyp{0;0}{\pm}$ and $\atypu{-1;0}{\pm}$, the former of which has top space with highest $\sltwoone$-weight $(0,0)$ and conformal weight $0$ while the corresponding data for the latter are $(0,1)$ and $\frac12$, respectively.

As $\uu=1$, the spectral flow functor $\sltwoonesfsymb{G}$ is periodic with period $\vv=2$.
Referring to \zcref{fig:sf-orbits-u=1}, we see that $\atypu{-1;0}{+}$ is thus a simple current of order $2$ ($\iatyp{-2;1,0}{+}$ and $\iatypu{-2;1,0}{-}$ are also simple currents, but their orders are both infinite).
Because this module has a typical top space, there are four fields of conformal weight $\frac12$ in the corresponding \sce\ and their $\sltwoone$-weights are $(\pm1,0)$ and $(0,\pm1)$.
These weights correspond to even and odd vectors, respectively, in $\atypu{-1;0}{+}$.
It is now easy to check that the extended algebra is the tensor product of the fermionic ghost \svoa\ $\fghosts$ ($\cc=1$) and the bosonic ghost \voa\ $\bghosts$ ($\cc=-1$).
This result is also well known, courtesy of the \sces\ of $\uaffvoa{}{\gloneone}$ analysed in \cite{CreRel11}.
We only mention that $\atyp{0;0}{\pm}$ and $\atypu{-1;0}{\pm}$ combine to form the vacuum module of $\bghosts \otimes \fghosts$, while $\iatyp{-2;1,0}{+} \oplus \iatypu{-2;1,0}{-}$ and $\datyp[{[h]},-2;1,0]{+} \oplus \datyp[{[h+1]},-2;1,0]{-}$ form $(\ZZ_2 \times \ZZ_2)$-twisted modules.
(These $(\bghosts \otimes \fghosts)$-modules also admit parity reversals.)

We compare our results for this level with another (very recent) classification of irreducible \emph{\hw} $\sltwoonemm[1,2]$-modules \cite{LiAff25}, proved using an explicit singular vector.
Unfortunately, their result is stated with respect to the (undistinguished) choice of Borel subalgebra of $\sltwoone$ (the first row in the table of \zcref{sec:sl21alg}), which changes the highest $\sltwoone$-weights.
In their conventions, the simple roots are thus $\srt{+}$ and $\srt{-}$, with highest root $\srt{} = \srt{+}+\srt{-}$, and highest weights are expressed with respect to the dual weights $\Lambda_1 = \srt{-}$ and $\Lambda_2 = \srt{+}$.

Noting that undistinguished highest $\sltwoone$-weights correspond to vectors that are annihilated by $e^+$ and $e^-$, we can easily find these vectors in the top spaces of $\atyp{0;0}{\pm}$, $\atypu{-1;0}{\pm}$, $\iatyp{-2;1,0}{\pm}$ and $\iatypu{-2;1,0}{\pm}$.
In this way, the undistinguished highest weights are $(0,0)$, $(1,0)$, $(-\frac12,\frac12)$ and $(-\frac12,-\frac12)$, respectively.
Rewriting this using dual weights, we arrive at $0$, $\frac12(\Lambda_1+\Lambda_2)$, $-\frac12\Lambda_2$ and $-\frac12\Lambda_1$, respectively, in perfect agreement with \cite[Prop.~3.6]{LiAff25}.

\subsubsection{$\sltwoonemm[1,4]$ $(\kk=-\frac{3}{4})$}

It is clear from \zcref{fig:sf-orbits-u=1} that when $\uu=1$, there is an interesting group of $\vv$ simple currents, namely the vacuum module $\atyp{0;0}{+}$ and the $\atypu{1-2n;0}{+}$ with $n=1,2,\dots,\vv-1$.
When $\vv$ is even, taking $n=\frac{\vv}{2}$ gives an order-$2$ simple current whose conformal weight is $\frac{\vv}{4}$.
The previous example corresponds to taking $\vv=2$, so we now consider the next interesting case: $\vv=4$.

There are four irreducible \hw\ $\sltwoonemm[1,4]$-modules with \fdim\ top spaces.
The highest $\sltwoone$- and conformal weights of their top spaces are as follows:
\begin{center}
	\begin{tabular}{C|CCC}
		\atyp{0;0}{\pm} & \atypu{-1;0}{\pm} & \atypu{-3;0}{\pm} & \atypu{-5;0}{\pm} \\
		\hline
		(0,0) & (0,\frac12) & (0,1) & (0,\frac32) \\
		0 & \frac34 & 1 & \frac34
	\end{tabular}
	.
\end{center}
In addition, there are $12$ irreducible \hwms\ with \infdim\ top spaces:
\begin{center}
	\begin{tabular}{C|CC|CCC}
		\iatyp{-2;1,0}{\pm} & \iatyp{-2;2,0}{\pm} & \iatyp{-4;2,0}{\pm} & \iatyp{-2;3,0}{\pm} & \iatyp{-4;3,0}{\pm} & \iatyp{-6;3,0}{\pm} \\
		\hline
		(-\frac14,\frac14) & (-\frac32,1) & (-\frac12,\frac12) & (-\frac74,\frac34) & (-\frac74,\frac54) & (-\frac34,\frac34) \\
		0 & \frac14 & 0 & \frac12 & \frac12 & 0
	\end{tabular}
	\phantom{.}
	\\
	\begin{tabular}{C|CC|CCC}
		\iatypu{-2;1,0}{\pm} & \iatypu{-2;2,0}{\pm} & \iatypu{-4;2,0}{\pm} & \iatypu{-2;3,0}{\pm} & \iatypu{-4;3,0}{\pm} & \iatypu{-6;3,0}{\pm} \\
		\hline
		(-\frac74,\frac14) & (-\frac12,1) & (-\frac32,\frac12) & (-\frac14,\frac34) & (-\frac14,\frac54) & (-\frac54,\frac34) \\
		0 & \frac14 & 0 & \frac12 & \frac12 & 0
	\end{tabular}
	.
\end{center}
Along with their $\wrefsymb$-twists, these are the irreducible subquotients of the degenerate members of $6$ one-parameter families of atypical dense \rhwms.
We list the $[h] \in \CC/2\ZZ$ for which they degenerate, along with the maximal $G_0$-eigenvalue and conformal weight of the top space:
\begin{center}
	\begin{tabular}{C|CC|CCC}
		\datyp[{[h]},-2;1,0]{\pm} & \datyp[{[h]},-2;2,0]{\pm} & \datyp[{[h]},-4;2,0]{\pm} & \datyp[{[h]},-2;3,0]{\pm} & \datyp[{[h]},-4;3,0]{\pm} & \datyp[{[h]},-6;3,0]{\pm} \\
		\hline
		[\pm\frac14] & \pm[\frac12] & [\pm\frac12] & [\pm\frac14] & [\pm\frac14] & [\pm\frac54] \\
		\frac14 & 1 & \frac12 & \frac34 & \frac54 & \frac34 \\
		0 & \frac14 & 0 & \frac12 & \frac12 & 0
	\end{tabular}
	.
\end{center}
The pattern of degeneration is clear.
For example, the family $\set[\big]{\datyp[{[h]},-2;1,0]{\pm} \st [h] \in \CC/2\ZZ}$ degenerates when $[h]=[\frac14]$ into a reducible module with composition factors $\wref{\iatyp{-2;1,0}{\pm}}$ and $\iatypu{-2;1,0}{\pm}$, while for $[h]=[-\frac14]$ the composition factors are $\iatyp{-2;1,0}{\pm}$ and $\wref{\iatypu{-2;1,0}{\pm}}$.

As noted above, $\atyp{-3;0}{+}$ is an order-$2$ simple current of conformal weight $1$, so the resulting \sce\ of $\sltwoonemm[1,4]$ will be another affine \svoa.
The weight-$1$ subspace of the extension is the root system of $\sltwoone$ augmented by the weights of $\fatyp{0,1}{+}$, see \zcref{fig:14extalg}.
We recognise this as the root system of $\SLSA{spo}{2}{3}$.
Because the embedding $\sltwoone \cong \SLSA{spo}{2}{2} \ira \SLSA{spo}{2}{3}$ preserves the supertrace form, this induces an embedding of \svoas\ that preserves the level $\kk=-\frac34$.
We therefore conclude that this \sce\ of $\sltwoonemm[1,4]$ is the simple affine \svoa\ $\saffvoa{-3/4}{\SLSA{spo}{2}{3}} = \VOA{B}_{1\vert1}(-1,4)$.
This is of course also well known, see for example \cite[\S4.7]{AdaCon19}.

\begin{figure}
	\begin{tikzpicture}[scale=1]
		\draw[gray,<->] (-3,0) -- node[pos=0.99,right,black] {$h$} (3,0);
		\draw[gray,<->] (0,-2) -- node[pos=0.99,above,black] {$g$} (0,2);
		\node[owt,label={above right:$\srt{+}$}] at (1,1) {};
		\node[owt] at (-1,1) {};
		\node[wt,label={above:$\srt{}$}] at (2,0) {};
		\node[wt] at (0,0) {};
		\node[wt] at (-2,0) {};
		\node[owt,label={below right:$\srt{-}$}] at (1,-1) {};
		\node[owt] at (-1,-1) {};
		\draw[red] (0,1) -- (1,0) -- (0,-1) -- (-1,0) -- cycle;
		\node[wt] at (0,1) {};
		\node[owt] at (1,0) {};
		\node[owt] at (-1,0) {};
		\node[wt] at (0,-1) {};
	\end{tikzpicture}
	\caption{%
		The $\sltwoone$-weights of the subspace of the \sce\ of $\sltwoonemm[1,4]$ whose conformal weight is $1$.
		Black dots correspond to even roots and white to odd ones.
		The weights of the simple current's top space are connected by the red diamond.
	} \label{fig:14extalg}
\end{figure}

We remark that the appearance of a \emph{negative} shifted level $\kk+\mathsf{h}^{\vee}_{2|3} = -\frac34+\frac12$ for $\SLSA{spo}{2}{3}$ is not at all concerning as the even subalgebra of $\SLSA{spo}{2}{3}$ is $\sltwo \oplus \sltwo$, with one copy positive-definite under the supertrace form and the other negative-definite.
In particular, $\SLSA{spo}{2}{3}$ has even roots of negative squared length.
As such, the levels $\kk$ for which the universal affine vertex superalgebra $\uaffvoa{\kk}{\SLSA{spo}{2}{3}}$ is simple are not confined to the positive rationals.
In fact, these levels coincide with the set of all rationals \cite{HoySim08}.

\begin{figure}
	\begin{tikzpicture}[scale=1]
		\draw[gray,<->] (-1,0) -- node[pos=0.99,right,black] {$h$} (1,0);
		\draw[gray,<->] (0,-1) -- node[pos=0.99,above,black] {$g$} (0,1);
		\node[wt] at (0,0) {};
		\node at (-1.5,1) {$\mathbb{A}:$};
		\begin{scope}[shift={(0,-4)}]
			\draw[gray,<->] (-1.5,0) -- node[pos=0.99,right,black] {$h$} (1.5,0);
			\draw[gray,<->] (0,-2) -- node[pos=0.99,above,black] {$g$} (0,2);
			\node[wt,label={above right:$(0,\frac32)$}] at (0,1.5) {};
			\node[wt] at (0,0.5) {};
			\node[wt] at (0,-0.5) {};
			\node[wt] at (0,-1.5) {};
			\node[owt,label={above right:$(1,\frac12)$}] at (1,0.5) {};
			\node[owt] at (1,-0.5) {};
			\node[owt] at (-1,0.5) {};
			\node[owt] at (-1,-0.5) {};
			\node at (-1.5,1) {$\mathbb{A}':$};
		\end{scope}
		\begin{scope}[shift={(6,0)}]
			\draw[gray,<->] (-3,0) -- node[pos=0.99,right,black] {$h$} (1,0);
			\draw[gray,<->] (0,-1.5) -- node[pos=0.99,above,black] {$g$} (0,1.5);
			\node[wt,label={above:$(-\frac12,1)$}] at (-0.5,1) {};
			\node[wt] at (-2.5,1) {};
			\node[wt] at (-0.5,0) {};
			\node[wt] at (-2.5,0) {};
			\node[wt] at (-0.5,-1) {};
			\node[wt] at (-2.5,-1) {};
			\node[owt] at (-1.5,1) {};
			\node[owt,label={above:$(0,\frac12)$}] at (0.5,0) {};
			\node[owt] at (-1.5,0) {};
			\node[owt] at (-1.5,-1) {};
			\node at (-3,1) {$\Dots$};
			\node at (-3,-1) {$\Dots$};
			\node at (-3,1.5) {$\mathbb{B}:$};
		\end{scope}
		\begin{scope}[shift={(6,-4)}]
			\draw[gray,<->] (-3,0) -- node[pos=0.99,right,black] {$h$} (1,0);
			\draw[gray,<->] (0,-1.5) -- node[pos=0.99,above,black] {$g$} (0,1.5);
			\node[wt,label={above:$(-\frac12,\frac12)$}] at (-0.5,0.5) {};
			\node[wt] at (-2.5,0.5) {};
			\node[wt] at (-0.5,-0.5) {};
			\node[wt] at (-2.5,-0.5) {};
			\node[owt] at (-1.5,0.5) {};
			\node[owt] at (-1.5,-0.5) {};
			\node at (-3,0.5) {$\Dots$};
			\node at (-3,-0.5) {$\Dots$};
			\node at (-3,1.5) {$\mathbb{B}':$};
		\end{scope}
		\begin{scope}[shift={(11,0)}]
			\draw[gray,<->] (-2.2,0) -- node[pos=0.99,right,black] {$h$} (1.8,0);
			\draw[gray,<->] (0,-1.5) -- node[pos=0.99,above,black] {$g$} (0,1.5);
			\node[wt,label={above:$(h,1)$}] at (-0.7,1) {};
			\node[wt] at (-0.7,0) {};
			\node[wt] at (-0.7,-1) {};
			\node[wt] at (1.3,1) {};
			\node[wt] at (1.3,0) {};
			\node[wt] at (1.3,-1) {};
			\node[owt] at (-1.7,1) {};
			\node[owt] at (-1.7,0) {};
			\node[owt] at (-1.7,-1) {};
			\node[owt] at (0.3,1) {};
			\node[owt] at (0.3,0) {};
			\node[owt] at (0.3,-1) {};
			\node at (-2.2,1) {$\Dots$};
			\node at (-2.2,-1) {$\Dots$};
			\node at (1.8,1) {$\Dots$};
			\node at (1.8,-1) {$\Dots$};
			\node at (-2.2,1.5) {$\mathbb{C}_{[h]}:$};
		\end{scope}
		\begin{scope}[shift={(11,-4)}]
			\draw[gray,<->] (-2,0) -- node[pos=0.99,right,black] {$h$} (2,0);
			\draw[gray,<->] (0,-1.5) -- node[pos=0.99,above,black] {$g$} (0,1.5);
			\node[wt,label={above:$(h,\frac12)$}] at (-0.7,0.5) {};
			\node[wt] at (1.3,0.5) {};
			\node[wt] at (-0.7,-0.5) {};
			\node[wt] at (1.3,-0.5) {};
			\node[owt] at (-1.7,0.5) {};
			\node[owt] at (-1.7,-0.5) {};
			\node[owt] at (0.3,0.5) {};
			\node[owt] at (0.3,-0.5) {};
			\node at (-2.2,0.5) {$\Dots$};
			\node at (-2.2,-0.5) {$\Dots$};
			\node at (1.8,0.5) {$\Dots$};
			\node at (1.8,-0.5) {$\Dots$};
			\node at (-2.2,1.5) {$\mathbb{C}'_{[h]}:$};
		\end{scope}
	\end{tikzpicture}
\caption{%
	Weight diagrams of the irreducible lower-bounded weight $\VOA{B}_{1\vert1}(-1,4)$-modules, pictured using the same conventions as \zcref{fig:14extalg}.
} \label{fig:14extmods}
\end{figure}
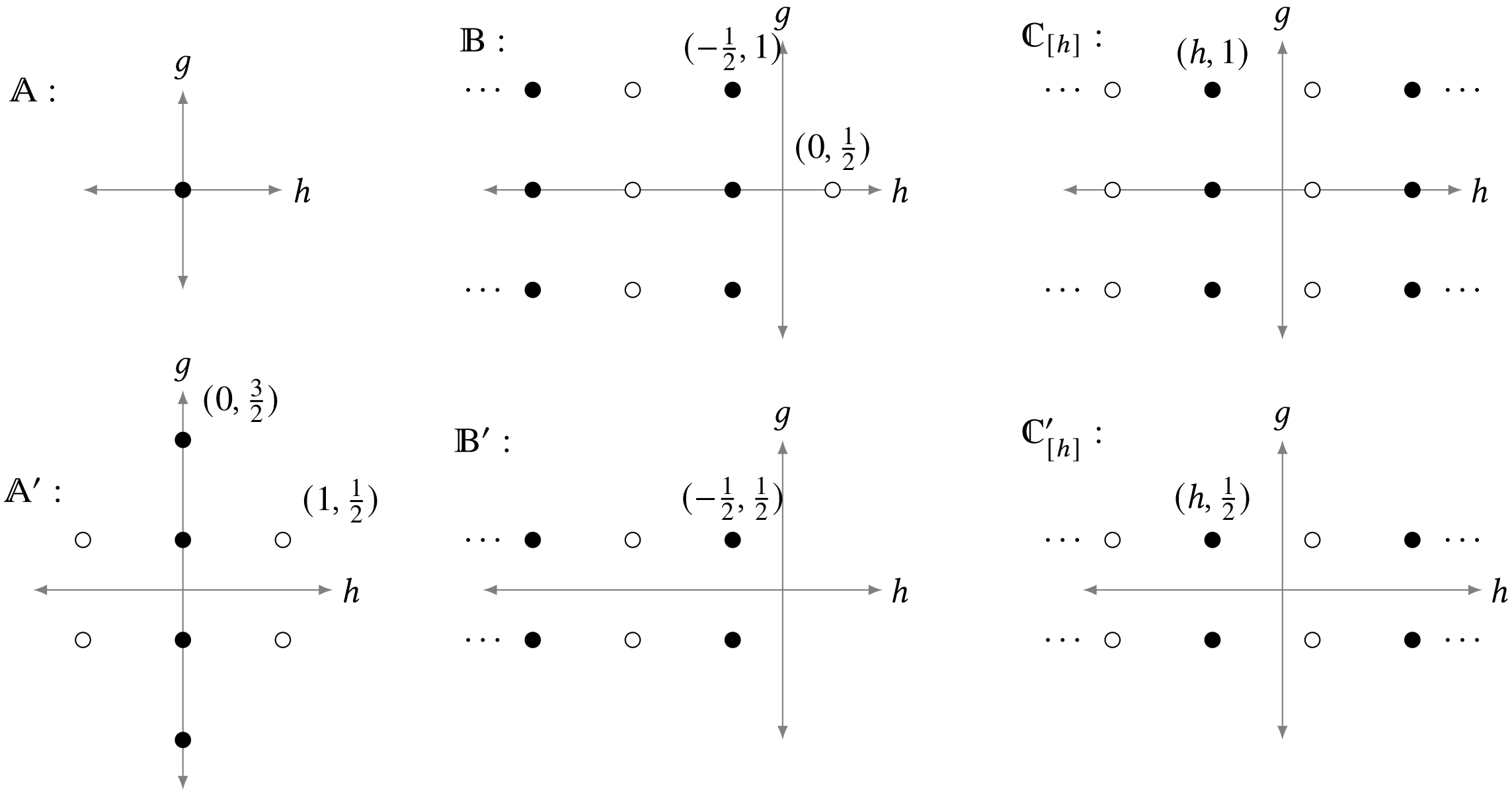

This non-simplicity is borne out by the following (up to parity) classification of all irreducible lower-bounded weight $\VOA{B}_{1\vert1}(-1,4)$-modules, a simple consequence of our $\sltwoonemm[1,4]$ classification:
\begin{itemize}
	\item There are two \hwms\ with \fdim\ top spaces, the vacuum module $\mathbb{A} = \atyp{0;0}{+} \oplus \atypu{-3;0}{+}$ and $\mathbb{A}' = \atypu{-1;0}{+} \oplus \atypu{-5;0}{+}$.
	The latter is a simple current, but its conformal weight is $\frac34$.
	\item There are two \hwms\ with \infdim\ top spaces, namely $\mathbb{B} = \iatyp{-2;2,0}{-} \oplus \iatypu{-2;2,0}{+}$ (with conformal weight $\frac14$) and $\mathbb{B}' = \iatyp{-4;2,0}{+} \oplus \iatypu{-4;2,0}{-}$ (with conformal weight $0$).
	We also have their $\wrefsymb$-twists.
	\item There are correspondingly two one-parameter families of \rhwms, whose members are the $\mathbb{C}_{[h]} = \datyp[{[h]},-2;2,0]{+} \oplus \datyp[{[h+1]},-2;2,0]{-}$ (conformal weight $\frac14$) and the $\mathbb{C}'_{[h]} = \datyp[{[h]},-4;2,0]{+} \oplus \datyp[{[h+1]},-4;2,0]{-}$ (conformal weight $0$), respectively.
	In both cases, the module is irreducible if and only if $h \notin \ZZ+\frac12$.
\end{itemize}
We picture the weights of their top spaces in \zcref{fig:14extmods}.
Note that the $\sltwo$-subalgebra of $\SLSA{spo}{2}{3}$ orthogonal to that of the embedded $\sltwoone$ has coroot $2G$.

Finally, we mention that the other $8$ irreducible \hw\ $\sltwoonemm$-modules with \infdim\ top spaces combine to form $4$ $\ZZ_2$-twisted (irreducible \hw) $\VOA{B}_{1\vert1}(-1,4)$-modules on which the fields corresponding to the top space of $\atypu{-3;0}{+}$ act with half-integer modes.
Similarly, the remaining $4$ families of irreducible \rhw\ $\sltwoonemm$-modules form $2$ $\ZZ_2$-twisted (irreducible \rhw) $\VOA{B}_{1\vert1}(-1,4)$-modules.
We leave their exploration as a fun exercise for the reader.

\subsubsection{$\sltwoonemm[3,2]$ $(\kk=\frac{1}{2})$}

In \cite{LiAff25}, an explicit singular vector computation was used to classify the irreducible \hw\ $\sltwoonemm[3,2]$-modules, the motivation being to show that there are infinitely many.
From our perspective, this is an obvious corollary of the fact that the $N=2$ superconformal \svoa\ $\ntwomm[3,2]$ admits infinitely many irreducible \hwms.
Nevertheless, it is useful to check the results against one another.

We start with the irreducible \rhw\ $\sltwoonemm[3,2]$-modules (which were not classified in \cite{LiAff25}).
There are $4$ families:
\begin{itemize}
  \item A $2$-parameter family consisting of the $\dkac[{[h]},\lambda;1,1]{\pm}$ (which coincides with $\dkac[{[h]},\lambda;1,2]{\pm}$) satisfying $[h] \ne [\pm\frac12]$ and $[\lambda] \notin [\pm\frac23]$.
  The top space is a typical (irreducible dense) $\sltwoone$-module with $H$-eigenvalues in $[h] \in \CC/2\ZZ$, maximal $G$-eigenvalue $g_{\lambda} = -\frac12(3\lambda-5)$ and conformal weight $\frac1{24}-\frac9{24}(\lambda-1)^2$.
  \item A $1$-parameter family consisting of the $\datyp[{[h]},2m;1,1]{\pm}$ satisfying $[h] \ne [\pm\frac12]$ and $m \in \ZZ$.
  For $m\ne0$, the top space is typical with maximal $G$-eigenvalue $-(3m-\frac12)$ and conformal weight $-\frac12m(3m+1)$.
  For $m=0$, the top space is atypical and the maximal $G$-eigenvalue changes to $-\frac12$.
  \item A $1$-parameter family consisting of the $\datyp[{[h]},2m;1,2]{\pm}$ satisfying $[h] \ne [\pm\frac12]$ and $m \in \ZZ$.
  For $m\ne0$, the top space is typical with maximal $G$-eigenvalue $-(3m-\frac32)$ and conformal weight $-\frac12m(3m-1)$.
  For $m=0$, the top space is atypical and the maximal $G$-eigenvalue is $+\frac12$.
  \item A $1$-parameter family consisting of the $\datyp[{[h]},-2;1,0]{\pm}$ satisfying $[h] \ne [\pm\frac12]$.
  This time, the top space is always atypical and the maximal $G$-eigenvalue is $\frac32$.
\end{itemize}

The gaps in the $2$-parameter family corresponding to $[\lambda] \in [\pm\frac23]$ are filled by the $1$-parameter families.
Specifically, for $m\ne0$, taking $\lambda=2m+\frac{4}{3}$ recovers the data of the $\datyp[{[h]},2m;1,1]{\pm}$ and taking $\lambda=2m+\frac{2}{3}$ recovers the data of the $\datyp[{[h]},2m;1,2]{\pm}$.
However, this is not the complete picture, as we see by considering $m=0$.
Indeed, the degeneration at $\lambda=\frac43$ corresponds to the top space of $\dkac[{[h]},4/3;1,1]{\pm}$ splitting into those of $\datyp[{[h]},0;1,2]{\pm}$ and $\datyp[{[h+1]},0;1,1]{\mp}$, while the degeneration at $\lambda=\frac23$ corresponds to the top space of $\dkac[{[h]},2/3;1,1]{\pm}$ splitting into those of $\datyp[{[h]},-2;1,0]{\pm}$ and $\datyp[{[h+1]},0;1,2]{\mp}$.
The fact is that the degenerations for $m\ne0$ also describe a splitting into two composition factors, the only difference being that this is not visible in the top space.

Consider now the irreducible \hw\ $\sltwoonemm[3,2]$-modules.
There are $4$ continuous families:
\begin{itemize}
  \item A $1$-parameter family consisting of the $\ikac[\lambda;1,1]{\pm}$ satisfying $[\lambda] \notin [\pm\frac23]$.
  The top space is a typical (irreducible \hw) $\sltwoone$-module with highest weight $\brac[\big]{-\frac32,-\frac12(3\lambda-5)}$ and conformal weight $-\frac1{24}(3\lambda-4)(3\lambda-2)$.
  \item A $1$-parameter family consisting of the $\ikac[\lambda;1,2]{\pm}$ satisfying $[\lambda] \notin [\pm\frac23]$.
  The top space is typical with highest weight $\brac[\big]{-\frac12,-\frac12(3\lambda-5)}$ and conformal weight $-\frac1{24}(3\lambda-4)(3\lambda-2)$.
  \item A $1$-parameter family consisting of the $\kac[\lambda;1]{\pm}$ satisfying $[\lambda] \notin [\pm\frac13]$.
  The top space is typical with highest weight $\brac[\big]{0,-\frac12(3\lambda-5)}$ and conformal weight $-\frac1{24}(3\lambda-5)(3\lambda-1)$.
  \item A $1$-parameter family consisting of the $\kac[\lambda;2]{\pm}$ satisfying $[\lambda] \notin [\pm\frac13]$.
  The top space is typical with highest weight $\brac[\big]{1,-\frac12(3\lambda-5)}$ and conformal weight $-\frac1{24}(3\lambda-7)(3\lambda+1)$.
\end{itemize}
These all have \infdim\ top spaces and partially fill the gaps in the above \rhw\ classification.
The remaining gaps are plugged by the other irreducible \hwms\ with \infdim\ top spaces:
\begin{itemize}
  \item A discrete family consisting of the $\iatyp{2m;1,1}{\pm}$ with $m \in \ZZ$.
  For $m\ne0$, the top space is typical with highest weight $(-\frac32,-3m+\frac12)$ and conformal weight $-\frac12m(3m+1)$.
  For $m=0$, the top space is atypical with highest weight $(-\frac52,-\frac12)$ and conformal weight $0$.
  \item A discrete family consisting of the $\iatyp{2m;1,2}{\pm}$ with $m \in \ZZ$.
  For $m\ne0$, the top space is typical with highest weight $(-\frac12,-3m+\frac32)$ and conformal weight $-\frac12m(3m-1)$.
  For $m=0$, the top space is atypical with highest weight $(-\frac32,\frac12)$ and conformal weight $0$.
  \item A discrete family consisting of the $\iatypu{2m;1,1}{\pm}$ with $m \in \ZZ$.
  For $m\ne0$, the top space is typical with highest weight $(-\frac32,-3m+\frac32)$ and conformal weight $-\frac12m(3m-1)$.
  For $m=0$, the top space is atypical with highest weight $(-\frac12,\frac12)$ and conformal weight $0$.
  \item A discrete family consisting of the $\iatypu{2m;1,2}{\pm}$ with $m \in \ZZ$.
  For $m\ne0$, the top space is typical with highest weight $(-\frac12,-3m+\frac12)$ and conformal weight $-\frac12m(3m+1)$.
  For $m=0$, the top space is atypical with highest weight $(\frac12,-\frac12)$ and conformal weight $0$.
  \item The module $\iatyp{-2;1,0}{\pm}$ whose top space is atypical with highest weight $(-\frac32,\frac32)$ and conformal weight $0$.
  \item The module $\iatypu{-2;1,0}{\pm}$ whose top space is atypical with highest weight $(-\frac12,\frac32)$ and conformal weight $0$.
\end{itemize}
Finally, there are also four discrete families of irreducibles with \fdim\ top spaces and two loners:
\begin{itemize}
  \item A discrete family consisting of the $\atyp{2m-1;1}{\pm}$ with $m \in \ZZ$.
  For $m\ne0$, the top space is typical with highest weight $(0,-3m+2)$ and conformal weight $-\frac12m(3m-2)$.
  For $m=0$, the top space is atypical with highest weight $(0,2)$ and conformal weight $0$.
  \item A discrete family consisting of the $\atyp{2m-1;2}{\pm}$ with $m \in \ZZ$.
  For $m\ne0$, the top space is typical with highest weight $(1,-3m+3)$ and conformal weight $-\frac12m(3m-4)$.
  For $m=0$, the top space is atypical with highest weight $(1,3)$ and conformal weight $0$.
  \item A discrete family consisting of the $\atypu{2m+1;1}{\pm}$ with $m \in \ZZ$.
  For $m\ne0$, the top space is typical with highest weight $(0,-3m)$ and conformal weight $-\frac12m(3m+2)$.
  For $m=0$, the top space is atypical with highest weight $(1,-1)$ and conformal weight $0$.
  \item A discrete family consisting of the $\atypu{2m+1;2}{\pm}$ with $m \in \ZZ$.
  For $m\ne0$, the top space is typical with highest weight $(1,-3m-1)$ and conformal weight $-\frac12m(3m+4)$.
  For $m=0$, the top space is atypical with highest weight $(2,-2)$ and conformal weight $0$.
  \item The module $\atypu{-1;0}{\pm}$ whose top space is typical with highest weight $(2,1)$ and conformal weight $\frac32$.
  \item The vacuum module (and its parity reversal) $\atyp{0;0}{\pm}$.
\end{itemize}
Converting the highest weights into the undistinguished convention of \cite{LiAff25} and writing them as $a\Lambda_1+b\Lambda_2$, we obtain four continuous families (corresponding to $a+b=-\frac12,\frac12,1,2$) and four loners: $0$, $-\frac32\Lambda_1$, $-\frac32\Lambda_2$ and $\frac32(\Lambda_1+\Lambda_2)$.
This matches \cite[Thm.~5.2]{LiAff25} precisely.

\flushleft
\bibliography{sl21}
\bibliographystyle{noc_plain}

\end{document}